\documentclass[10pt,reqno]{article}

\usepackage[b5paper,top=1.2in,left=0.9in]{geometry}
\usepackage{verbatim}
\usepackage{amssymb}
\usepackage{amsmath}
\usepackage{graphicx}
\usepackage{appendix}
\usepackage{color}
\usepackage{amsthm}
\usepackage{tikz}
\usepackage{ifthen}
\usepackage{float}
\usepackage{pdflscape}
\usepackage{rotating}
\usepackage{hyperref}
\usepackage{courier}
\usepackage{multirow}
\usepackage{mathrsfs}
\usepackage{microtype}

\usetikzlibrary{arrows,positioning,decorations.pathmorphing,  decorations.markings}

\renewcommand{\d}{\mathrm{d}}
\newcommand{\D}{\mathrm{D}}

\newcommand{\e}{\mathrm{e}}

\newtheorem{Thm}{Theorem}[section]
\newtheorem{Lem}[Thm]{Lemma}
\newtheorem{Prop}[Thm]{Proposition}
\newtheorem{Cor}[Thm]{Corollary}

\newtheorem{MainThm}{Main Theorem}

\theoremstyle{definition}
\newtheorem{Def}[Thm]{Definition}
\newtheorem{Rem}[Thm]{Remark}
\newtheorem{Nota}[Thm]{Notation}
\newtheorem{Ex}[Thm]{Example}

\newtheoremstyle{named}{}{}{\itshape}{}{\bfseries}{.}{.5em}{#1 #3}
\theoremstyle{named}

\def\R{\mathbb{R}}
\def\Q{\mathbb{Q}}

\def\C{\mathbb{C}}
\def\Z{\mathbb{Z}}

\def\fD{\mathfrak{D}}

\def\fM{\mathfrak{M}}
\def\fN{\mathfrak{N}}

\def\fb{\mathfrak{b}}
\def\sl{\mathfrak{sl}}
\def\g{\mathfrak{g}}

\def\cO{\mathcal{O}}
\def\cA{\mathcal{A}}
\def\cB{\mathcal{B}}
\def\cC{\mathcal{C}}
\def\cD{\mathcal{D}}
\def\cE{\mathcal{E}}

\def\cH{\mathcal{H}}
\def\cI{\mathcal{I}}

\def\cL{\mathcal{L}}

\def\cP{\mathcal{P}}
\def\cR{\mathcal{R}}
\def\cS{\mathcal{S}}

\def\cU{\mathcal{U}}

\def\cW{\mathcal{W}}
\def\cX{\mathcal{X}}
\def\cY{\mathcal{Y}}

\def\a{\alpha}
\def\b{\beta}
\def\e{\varepsilon}
\def\G{\Gamma}
\def\c{\gamma}
\def\D{\Delta}

\def\d{\delta}
\def\n{\eta}

\def\h{\theta}
\def\l{\lambda}
\def\L{\Lambda}
\def\S{\Sigma}
\def\s{\sigma}

\def\hh{\hbar}

\def\bA{\mathbf{A}}

\def\bb{\mathbf{b}}

\def\bC{\mathbf{C}}
\def\bD{\mathbf{D}}
\def\bu{\mathbf{u}}
\def\bv{\mathbf{v}}
\def\bw{\mathbf{w}}

\def\be{\mathbf{e}}
\def\bE{\mathbf{E}}
\def\bf{\mathbf{f}}
\def\bF{\mathbf{F}}
\def\bg{\mathbf{g}}

\def\bi{\mathbf{i}}

\def\bK{\mathbf{K}}

\def\bQ{\mathbf{Q}}

\def\bT{\mathbf{T}}

\def\bY{\mathbf{Y}}

\def\=>{\Longrightarrow}
\def\inj{\hookrightarrow}

\def\to{\longrightarrow}

\def\ox{\otimes}
\def\o+{\oplus}
\def\bo+{\bigoplus}
\def\x{\times}
\def\<{\langle}
\def\>{\rangle}
\def\oo{\infty}

\def\^{\wedge}
\def\+{\dagger}

\def\sub{\subset}
\def\inv{^{-1}}
\def\half{\frac12}
\def\dis{\displaystyle}
\def\dd[#1,#2]{\frac{d#1}{d#2}}
\def\del[#1,#2]{\frac{\partial #1}{\partial #2}}
\def\:{\;:\;}

\def\rank{\mathrm{rank}}
\def\Dom{\mathrm{Dom}\,}

\def\tab{\;\;\;\;\;\;}

\newcommand{\til}[1]{\widetilde{#1}}
\newcommand{\what}[1]{\widehat{#1}}
\newcommand{\xto}[1]{\xrightarrow{#1}}

\newcommand{\case}[2][ll]{\left\{\begin{array}{#1}#2 \\ \end{array}\right.}
\newcommand{\Eq}[1]{\begin{align}#1\end{align}}
\newcommand{\Eqn}[1]{\begin{align*}#1\end{align*}}
\renewcommand{\over}[1]{\overline{#1}}

\tikzset{>=latex}
\tikzstyle{vthick}=[line width=1.8pt]
\colorlet{eone}{red}
\colorlet{etwo}{orange}
\colorlet{ethree}{yellow!85!orange}
\colorlet{efour}{green!70!black}
\colorlet{efive}{cyan}
\colorlet{esix}{purple}

\newcommand\drawpath[2]{%
  \foreach \too [count=\c from 1] in {#1}
  {
  \ifthenelse{\c=1}
  {\xdef\from{\too}}
  {\path (\from) edge [->, #2] (\too);
    \xdef\from{\too}}
  };
}
\begin{document}
\title{On the strong irreducibility of positive representations}

\author{Ivan Chi-Ho Ip\footnote{
	  Department of Mathematics, Hong Kong University of Science and Technology\newline
	  Email: ivan.ip@ust.hk\newline
	  Email: htanai@connect.ust.hk
          }\tab Hongze Tan\footnotemark[1]
}
\maketitle

\numberwithin{equation}{section}

\begin{abstract}
We revisit the positive representations of the split real quantum group $U_q(\mathfrak{g}_{\mathbb{R}})$ for $\mathfrak{g}=\mathfrak{sl}_{n+1}$ in their realization by quantum cluster algebras, and give a complete and explicit proof of their strong irreducibility, in the sense that every bounded operator strongly commuting with the generators is a scalar. The same holds for the modular double and for the degenerate positive representations with zero Casimirs. The proof is carried out in the symmetric seed of Schrader--Shapiro. We express every non-symmetric cluster variable explicitly in terms of the generators of the Drinfeld double, and recover the symmetric variables up to permutation from the generalized Casimir elements. Combined with an analytic description of sums of $q$-commuting positive operators, this recovery yields strong irreducibility. Since the Goncharov--Shen action of the Weyl group permutes the symmetric variables, we obtain as a consequence an explicit inverse of Shen's isomorphism between the Drinfeld double and the Weyl group invariants of the quantum cluster algebra.
\end{abstract}
\vspace{3mm}

\vspace{3mm}


\tableofcontents
%==============================================================
\section{Introduction}\label{sec:intro}

\emph{Positive representations} were introduced in \cite{FI} to study the representation theory of the \emph{split real quantum groups} $\cU_{q}(\g_\R)$ associated to a semisimple Lie algebra $\g$, as well as their \emph{modular doubles} $\cU_{q\til{q}}(\g_\R)$ introduced in \cite{Fa1, Fa2}, in the regime $|q|=1$, where we assume $q=e^{\pi\bi b^2}$ with $0<b<1$. They generalize a special family of representations of $\cU_q(\sl(2,\R))$, classified in \cite{Sch} and studied in detail by Teschner \emph{et al.} \cite{BT, PT1, PT2} from the point of view of quantum Liouville theory. This family is characterized by the property that the Chevalley generators $\be, \bf, \bK$ act by \emph{positive self-adjoint operators} on the Hilbert space $L^2(\R)$.

This family of representations of $\cU_q(\g_\R)$, referred to as the \emph{standard positive representations}, has been constructed explicitly for all Lie types \cite{FI, Ip2, Ip3}. It has since been given a cluster realization \cite{Ip7, SS1}, as well as a geometric meaning in terms of the quantization of potential functions \cite{GS} on moduli spaces of framed $G$-local systems \cite{FG1}. The study of positive representations of $\cU_{q}(\g_\R)$ is expected to generalize the program of Teschner \emph{et al.} to quantum Toda field theories \cite{SS2}.

\subsection*{Cluster realization and strong irreducibility}
By \cite{Ip7, SS1}, the Drinfeld double $\fD_q(\g)$ embeds into the quantum torus algebra $\cX_q^{\bD(\bi_0)}$ of a basic seed $\bD(\bi_0)$ built from a reduced expression $\bi_0$ of the longest word $w_0\in W$ of the Weyl group, and its image consists of universally Laurent polynomials, so that $\fD_q(\g)\inj\cO_q(\cX)$. Hence for any seed $\bQ$ mutation equivalent to $\bD(\bi_0)$ we obtain an embedding $\iota^\bQ:\fD_q(\g)\inj\cX_q^\bQ$. The positive representation $\cP_\l$ is then the pullback of an irreducible polarization $\pi_\l$ of $\cX_q^\bQ$ on $\cH=L^2(\R^N)$, where $N=l(w_0)$, in which every cluster monomial acts by the exponential $e^{\pi b(2\ell+c)}$ of a linear form $\ell$ in the position and momentum operators plus a central scalar $c\in\R$. The polarizations of different seeds are related by unitary transformations given by the quantum dilogarithm $g_b$.

Irreducibility of the polarization $\pi_\l$ itself is classical. A bounded operator on $\cH$ which commutes with the unitaries $\pi_\l(X_k)^{\bi t}$ for every cluster variable $X_k$ and every $t\in\R$ commutes with all Weyl unitaries, hence is a scalar by the Stone--von Neumann theorem \cite{Hall}. However, this does not imply the strong irreducibility of $\cP_\l$ (Definition~\ref{def:strongirr}), where one only allows the unitary groups $\pi_\l(\bg)^{\bi t}$ of the generators $\bg=\be_i,\bf_i,\bK_i$. Except for $\bK_i$, the operator $\pi_\l(\bg)$ is a sum of non-commuting positive operators, and it is not the exponential of a single linear form. Its unitary group is not a product of Weyl unitaries, and it is not even clear a priori on which domain $\pi_\l(\bg)$ is self-adjoint. Moreover, the unitary transformations $g_b$ relating different seeds do not preserve the natural core $\cW$ of Gaussian functions (Lemma~\ref{lem:gauss}) of the monomial operators, so that algebraic identities in different seeds cannot be compared directly on a common dense subspace.

The question of whether the Weyl operators can be expressed in terms of the quantum group generators goes back to the study of the Casimir operators of positive representations \cite{Ip5} by the first author, where it arose naturally in connection with the irreducibility of $\cP_\l$. This works straightforwardly for $\cU_q(\sl(2,\R))$, and with some effort for $\cU_q(\sl(3,\R))$ (see below). The computations quickly become intractable in higher rank. The key step was the recent observation with the second author that the symmetric seed of \cite{SS2} provides a uniform cluster chart in type $A_n$ in which the recovery can be carried out. The computations have since been reorganized and simplified, and the symmetric seed remains the central idea of the approach.

On the analytic side, the framework for positive representations has been developed systematically in \cite{DSSV}, in the construction of $SL^+_\hbar(N,\R)$ as a locally compact quantum group, and extended to the Borel parts of all classical types in \cite{DCJM}. The careful treatment there of sums of $q$-commuting positive operators puts many of the operator-theoretic arguments behind the earlier constructions \cite{FI, Ip2, Ip3} on a firm footing, and allows us to give in this paper a fully rigorous treatment of the strong irreducibility of $\cP_\l$.

In particular, we borrow from \cite{DSSV} the careful description of the sum of two $q$-commuting positive operators (see also \cite{Rui}). For $0<b<1$ it is self-adjoint on the intersection of the domains, it coincides with the form sum, and it is unitarily equivalent to a single positive operator through the quantum dilogarithm (Theorem~\ref{thm:DSSV}). Such a description of the domains was not written down explicitly in the construction of $\cP_\l$, although we are aware of the form sum approach underlying it. It allows us to pin down the domains of most quantum group generators in the symmetric seed $\bQ_{sym}$, which is needed to study the von Neumann algebra generated by their unitary groups.

Our proof of the strong irreducibility of $\cP_\l$ has two components: an algebraic part, which works in the quantum torus algebra of the symmetric seed, and an analytic part, which transfers the algebraic statement to the von Neumann algebra of $\cP_\l$.

\subsection*{The algebraic part}
By the Stone--von Neumann theorem, a bounded operator on $L^2(\R^M)$ which strongly commutes with all $e^{2\pi b u_j}$ and $e^{2\pi b p_j}$, where $p_j=\frac{1}{2\pi\bi}\frac{\partial}{\partial u_j}$, is a scalar (Lemma~\ref{lem:schr}). Hence the basic question is whether the Weyl operators can be recovered from the generators of the quantum group by rational expressions.

Consider $\cU_q(\sl(2,\R))$ with $q=e^{\pi\bi b^2}$. As in Notation~\ref{ELnote}, we write \Eq{e(L):=e^{\pi bL}.} The positive representation $\cP_\l$, where $\l\geq0$, first described in \cite{PT1, BT} (after rescaling and a change of variables), is given on $L^2(\R)$ by the positive self-adjoint operators
\Eq{\label{intro:sl2std}
\pi_\l(\be)&=e(u-2\l-2p)+e(-u+2\l-2p),\nonumber\\
\pi_\l(\bf)&=e(u+2p)+e(-u+2p),\\
\pi_\l(\bK)&=e(-2u+2\l).\nonumber
}
The $\bK$ generator gives $e(-2u)=e^{-2\pi b\l}\pi_\l(\bK)$, and it is tempting to recover $e(2p)$, purely formally, by the rational expression
\Eq{e(2p)=\big(q^{\half}e^{-\pi b\l}\pi_\l(\bK)^{\half}+q^{-\half}e^{\pi b\l}\pi_\l(\bK)^{-\half}\big)\inv\pi_\l(\bf).}
The prefactor is not a positive function of $\pi_\l(\bK)$, and an identity of this kind involves the inverse of a sum of operators which is not positive. In this simple case the inverse is a bounded function of $\pi_\l(\bK)$, but it is unclear how to use such expressions in general, and already for $\cU_q(\sl(3,\R))$ (see below) no analogous formula in the standard representation recovering the Weyl operators from the generators is known.

It is therefore preferable to find a form of $\cP_\l$ in which the Weyl operators are recovered from the generators by expressions involving only positive operators. Such a form is obtained by a unitary transformation of $L^2(\R)$ built from the quantum dilogarithm $g_b(e^{2\pi bu})$ and a change of variables, which turns \eqref{intro:sl2std} into
\Eq{\label{intro:sl2sym}
\pi_\l(\be)&=e(2u-2p)+e(-2p+2\l)+e(-2p-2\l)+e(-2u-2p),\nonumber\\
\pi_\l(\bf)&=e(2p),\\
\pi_\l(\bK)&=e(-2u).\nonumber
}
Although $\pi_\l(\be)$ is more complicated, the Weyl operators $e(2p)$ and $e(-2u)$ are now obtained directly from $\pi_\l(\bf)$ and $\pi_\l(\bK)$. Hence any bounded operator strongly commuting with $\pi_\l(\bf)$ and $\pi_\l(\bK)$ is a scalar, so that the representation is strongly irreducible in this form, and hence also in the form \eqref{intro:sl2std} by unitary equivalence.

The question is whether this can be done in higher rank. For $\sl_3$, the standard positive representation $\cP_\l$ on $L^2(\R^3, du\,dv\,dw)$ is given by\footnote{In this paper we put the dependence on $\l_i$ in the generators $\be_i$ following the convention of \cite{IM}.}
\Eq{
\pi_\l(\be_1) &=[w-2\l_1]e(-2p_w),\nonumber\\
\pi_\l(\be_2) &= [u-2\l_2]e(-2p_u-2p_v+2p_w)+[v-w-2\l_2]e(-2p_v),\nonumber\\
\pi_\l(\bf_1)&=[u]e(2p_u)+[-2u+v-w]e(2p_w),\\
\pi_\l(\bf_2) &= [u-v]e(2p_v),\nonumber\\
\pi_\l(\bK_1)&=e(-2u+v-2w+2\l_1),\nonumber\\
\pi_\l(\bK_2)&=e(u-2v+w+2\l_2),\nonumber
}
where we use the shorthand $[L]e(P):=e(L+P)+e(-L+P)$. For a weight $\omega=a\a_1+b\a_2$ we write $\bK_\omega:=\bK_1^a\bK_2^b$, and let $\omega_1=\frac23\a_1+\frac13\a_2$, $\omega_2=\frac13\a_1+\frac23\a_2$ be the fundamental weights. The first observation is that the pairs $(\bK_{2\omega_1},\be_1)$ and $(\bf_2,\bK_{2\omega_2})$ form two mutually commuting copies of a quantum torus algebra: writing $(X_1,Y_1)$ and $(X_2,Y_2)$ for these pairs, we have $X_iY_i=q^2Y_iX_i$ for $i=1,2$, while $X_1,Y_1$ commute with $X_2,Y_2$. Starting from there, the first author simplified the expressions by successively applying unitary transformations given by $g_b$, until the Weyl operators could be recovered one by one from the transformed generators. This procedure is ad hoc, and the attempts to carry it out in rank $3$ were soon abandoned.

\begin{figure}[H]
\centering
\begin{tikzpicture}[every node/.style={inner sep=0, minimum size=0.3cm, thick}, baseline=(1), x=1.5cm, y=1cm]
\node (1) at (0,0)[draw]{1};
\node (2) at (1,-1)[draw,circle]{2};
\node (3) at (2,0)[draw]{3};
\node (4) at (1,1)[draw,circle]{4};
\drawpath{1,2,3,4,1}{thick}
\end{tikzpicture}
$\xto{\mu_2}$
\begin{tikzpicture}[every node/.style={inner sep=0, minimum size=0.3cm, thick}, baseline=(2), x=1.5cm, y=1cm]
\node (1) at (0,-1)[draw]{1};
\node (2) at (1,0)[draw,circle]{2};
\node (3) at (2,-1)[draw]{3};
\node (4) at (1,1)[draw,circle]{4};
\drawpath{1,3}{thick}
\drawpath{3,4,1}{thick}
\drawpath{3,2,1}{thick}
\end{tikzpicture}
\caption{\label{sl2qq}Mutation of the standard quiver in rank $n=1$.}
\end{figure}
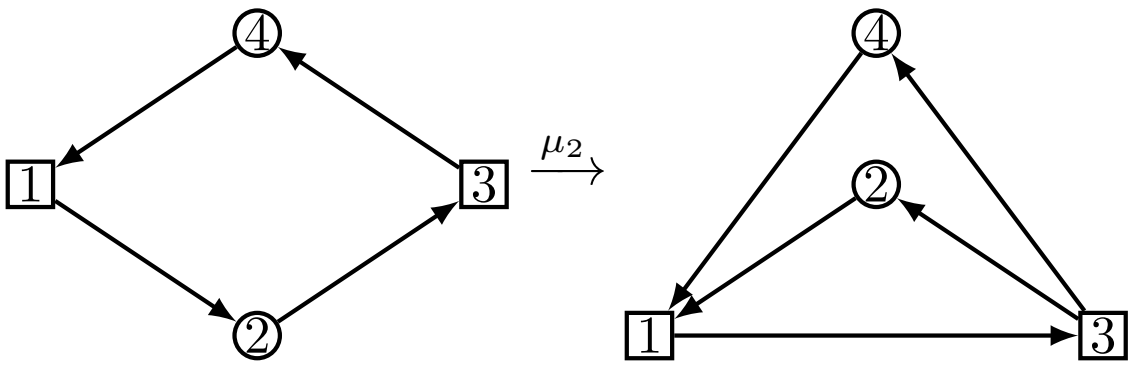

In hindsight, with the cluster realization of $\cU_q(\g)$ in \cite{Ip7, SS1}, these transformations can be rephrased algebraically. The standard positive representation of $\cU_q(\sl(2,\R))$ is the pullback of a polarization of the quantum torus algebra associated to the first seed below, and the realization \eqref{intro:sl2sym} corresponds to the seed obtained by mutation at the vertex $2$ (see Figure~\ref{sl2qq}).
Using Notation~\ref{xik}, the embedding in the first seed is given by
\Eq{
\be\mapsto X_3+X_{3,4},\tab \bf\mapsto X_1+X_{1,2},\tab \bK\mapsto X_{3,4,1},}
and after the mutation at $2$ it becomes
\Eq{\be\mapsto X_3+X_{3,2}+X_{3,4}+X_{3,2,4},\tab \bf\mapsto X_1,\tab \bK\mapsto X_{1,2,3,4}.}
This explains why $\bf$ and $\bK$ become monomials. To realize the Weyl operators, we may then choose any irreducible polarization of the new seed, since all of them are unitarily equivalent once the central parameters are fixed. The important observation is that the vertices $2$ and $4$ of the new seed are \emph{symmetric}, in the sense that they have the same arrows to the rest of the quiver.

The same happens for $\sl_3$. Each of the transformations by $g_b$ used above turns out to correspond to a cluster mutation, and the resulting quiver has $3$ symmetric vertices. This quiver is not the symmetric seed described below, although it is of course mutation equivalent to it. This suggests looking for a uniform way to mutate the basic quiver to a quiver with symmetric vertices. Fortunately, in type $A_n$, such a quiver is provided by the \emph{symmetric seed} $\bQ_{sym}$, described systematically by Schrader and Shapiro \cite{SS2} (see Figure~\ref{fig-sym}). It has exactly $n+1$ vertices $c_0,\dots,c_n$ which are symmetric with respect to the rest of the quiver, and all the generators $\be_i,\bf_i,\bK_i$, except $\be_n$, embed as telescopic sums along paths of $\bQ_{sym}$ (Notation~\ref{path}).

The technical heart of the paper is the following explicit recovery of the cluster variables in the symmetric seed. See Theorem~\ref{Thm:main:alg}, Proposition~\ref{prop:twins}, and Theorem~\ref{thm:Weyl}.

\begin{MainThm}\label{thmA}
Let $\g=\sl_{n+1}$ and $\iota:=\iota^{\bQ_{sym}}$ be the embedding of the Drinfeld double $\fD_q(\g)$.
\begin{enumerate}
\item Every non-symmetric cluster variable of $\bQ_{sym}$ is an explicit rational expression in the images under $\iota$ of the generators of $\fD_q(\g)$ other than $\be_n$.
\item The elementary symmetric polynomials of $X_{c_0},\dots,X_{c_n}$ are explicit rational expressions in elements of $\fD_q(\g)$ involving the generalized Casimir elements.
\item The Weyl group action of Goncharov--Shen by quasi-cluster transformations coincides with the action of $S_{n+1}$ permuting $c_0,\dots,c_n$.
\end{enumerate}
\end{MainThm}

The recovery in (1) is carried out one cluster variable at a time, using subtractions of known monomials, at most one $q$-commutator, and one division by a monomial in the variables already recovered. The lower triangle of $\bQ_{sym}$ is recovered row by row from the generators $\bf_i$ in a uniform way (Proposition~\ref{prop:stage1}), while the recovery of the upper triangle from the generators $\be_i$, $i<n$, is where most of the work lies (Proposition~\ref{prop:stage2}). The symmetric cluster variables $X_{c_i}$ cannot be recovered individually, since they are permuted by $W$, and (2) recovers their symmetric polynomials instead.

\subsection*{Shen's isomorphism}
The symmetric vertices are not a coincidence. Shen \cite{Shen} proved that the cluster embedding induces isomorphisms
\Eq{\fD_q(\g)\simeq\cO_q(\cX)^W,\tab \cU_q(\g)\simeq\cO_q(\cX)^W/\cI,}
where $\cX=\mathscr{P}_{G,\odot}$ is the moduli space of framed $G$-local systems with pinnings on the once-punctured disk $\odot$ with two marked points on its boundary \cite{GS}, the group $W$ acts on $\cO_q(\cX)$ by quasi-cluster transformations, and $\cI$ is the ideal generated by $K_iK_i'-1$. For $\g=\sl_{n+1}$ we have $W\simeq S_{n+1}$, which also acts naturally on the symmetric seed by permuting $c_0,\dots,c_n$, and by Main Theorem~\ref{thmA}(3) the two actions coincide. As a first consequence, the elements of $\cO_q(\cX)^W$ can be described explicitly in the symmetric seed, and hence the algebraic recovery gives the inverse of Shen's isomorphism (see Corollary~\ref{cor:Sheninv}):

\begin{MainThm}\label{thmB}
Any $f\in\cO_q(\cX)^W$ is a Laurent polynomial in the non-symmetric cluster variables of $\bQ_{sym}$, with coefficients polynomial in the elementary symmetric polynomials of $X_{c_0},\dots,X_{c_n}$ (and the inverse of their product). Substituting the expressions of Main Theorem~\ref{thmA} gives $\iota\inv(f)\in\fD_q(\g)$ explicitly, and hence an explicit inverse of Shen's isomorphism.
\end{MainThm}

An algebraic recovery can also be extracted from \cite{SS1}. In the standard seed, the triangular reduction in the proof of injectivity of the cluster embedding recovers the PBW form of an element from its image, provided that this image is a Laurent polynomial in $\cO_q(\cX)^W$. This condition is not clear a priori, and the reduction has to be carried out case by case. In the symmetric seed, the form of the elements of $\cO_q(\cX)^W$ is known in advance, and the PBW form of $\iota\inv(f)$ could be obtained by solving a finite linear system (see Example~\ref{ex:A6sink}).

\subsection*{The analytic part}
The algebraic recovery has a special form: the cluster variables of $\bQ_{sym}$ are recovered one by one, and only inverses of monomials in the recovered variables are involved. Moreover, all the generators except $\be_n$ are \emph{adapted} to the mutation sequence from $\bD(\bi_0)$ to $\bQ_{sym}$ (Definition~\ref{adapted}, Proposition~\ref{prop:symadapted}). This technical condition guarantees, through Theorem~\ref{thm:DSSV}, that the transported operator $\pi_\l(\bg)$ for such generators $\bg$ of $\cU_q(\g)$ coincides with the operator sum of the polarizations of the terms of $\iota^{\bQ_{sym}}(\bg)$ on their natural domain (Corollary~\ref{cor:posrepQ}). In particular, these operators act on the core $\cW$ of Gaussian functions.

Let $\fM_\l$ be the von Neumann algebra generated by the unitary groups of $\pi_\l(\bg)$. We call $\cP_\l$ \emph{strongly irreducible} if $\fM_\l'=\C\cdot 1$, equivalently $\fM_\l=\cB(\cH)$. Using Main Theorem~\ref{thmA}(1) together with the analytic description of sums of $q$-commuting positive operators from \cite{DSSV}, we show in Section~\ref{sec:analytic} that the self-adjoint operators $\pi_\l(X_k)$ for the non-symmetric vertices $k$ are affiliated with $\fM_\l$. Since these monomials span the lattice modulo the central sublattice, every Weyl unitary $e^{\bi tu_j}, e^{\bi tp_j}$ lies in $\fM_\l$. The modular double generators $\til{\be}_i,\til{\bf}_i,\til{\bK}_i$ act by $\pi_\l(\bg)^{\frac{1}{b^2}}$, so they generate the same von Neumann algebra. This gives our main analytic result (Theorem~\ref{thm:main}):

\begin{MainThm}\label{thmC}
The positive representation $\cP_\l$ of $\cU_q(\sl(n+1,\R))$ is strongly irreducible. It is also strongly irreducible as a representation of the modular double $\cU_{q\til{q}}(\sl(n+1,\R))$.
\end{MainThm}

We remark that the Borel part has been studied in detail in the literature. In type $A$, the simple root operators generate the von Neumann algebra of the unipotent chart, and adjoining the Cartan operators gives the Borel algebra \cite[Props.~4.18--4.19]{DSSV}. The generation result for the Feigin variables has also recently been extended to all classical types \cite{DCJM}. In our realization, the Feigin chart for the standard reduced word $\bi_0$ is the quantum torus of the lower triangle of $\bQ_{sym}$. Its $N+n$ variables are recovered from $\bf_i$ and $\bK_i'$. The realizations for different reduced words are related by cluster mutations.

However, these generation results alone do not imply strong irreducibility of $\cP_\l$. For $n>1$, the $N+n$ lower vertices span a proper subspace of the $2N$-dimensional phase space. Any nonzero direction in its symplectic orthogonal gives a non-scalar Weyl unitary commuting with the lower torus. Recovering the upper triangle from the generators $\be_i$, $i<n$, supplies the remaining Weyl directions (Proposition~\ref{prop:stage2}).

\begin{Rem}
The proof of Main Theorem~\ref{thmC} never uses the symmetric cluster variables $X_{c_i}$ individually, nor the generator $\be_n$. In \cite{IM}, the \emph{degenerate positive representations} $\cP^0$, in which all generalized Casimirs act by zero, are obtained by folding the symmetric vertices of $\bQ_{sym}$ into a single vertex, which gives a skew-symmetrizable seed, and their modular double counterparts $\til{\cP}^0$ differ from $\cP^0$ only in $\be_n$. The non-symmetric part of the seed and the images of the generators used in the recovery are unchanged, and the non-symmetric vertices still span the lattice modulo its radical. Hence the same argument shows that the degenerate representations $\cP^0$ and $\til{\cP}^0$ in type $A_n$ are also strongly irreducible (Corollary~\ref{cor:zeroCas}).
\end{Rem}

\subsection*{Type $B_2$ and beyond}
In preliminary computations in type $B_2$, we found by brute force a sequence of 17 unitary transformations, not necessarily cluster mutations, which allows an algebraic recovery of the Weyl operators under $\pi_\l$. This is somewhat surprising, since the symmetric seed is only known in type $A_n$, where it plays an important role in the tensor product decomposition of positive representations \cite{SS2}. We may therefore expect unitary transformations beyond cluster mutations to give new insight into the tensor product decomposition of positive representations in other Lie types, which remains open beyond type $A_n$. We leave the algebraic recovery and the analytic aspects in other Lie types to future work.

\subsection*{Outline}
In Section~\ref{sec:pre} we recall the definition and the cluster realization of the quantum groups $\cU_q(\g)$ and their Drinfeld doubles $\fD_q(\g)$. In Section~\ref{sec:preana} we collect the analytic background on unbounded operators, von Neumann algebras, and the operator sums of \cite{DSSV}, and define strong irreducibility of $\cP_\l$. In Section~\ref{sec:symseed} we describe the mutation sequence from $\bD(\bi_0)$ through the self-folded seed $\bQ_{sf}$ to the symmetric seed $\bQ_{sym}$ of \cite{SS2}, with additional details on the embedding of $\fD_q(\g)$ in $\cX_q^{\bQ_{sym}}$, and recall Shen's isomorphism. Section~\ref{sec:algrec} contains the algebraic recovery of the cluster variables, the application to the Weyl group action, and the explicit inverse of Shen's isomorphism, with examples in low rank. In Section~\ref{sec:analytic} we prove the affiliation of the Weyl operators and hence the strong irreducibility of $\cP_\l$. Appendix~\ref{App:unbdd} contains auxiliary results and proofs on unbounded operators from Section~\ref{sec:preana}.

\subsection*{Use of AI tools}
LLMs were used as assistants in exploratory computations along the approach via the symmetric seed, and for typesetting, locating and checking references, verifying notation, computations and the analytic arguments, and correcting typos and grammar. The authors have verified and fully understand all arguments in the paper.

\subsection*{Acknowledgments} The first author is supported by the Hong Kong RGC General Research Fund GRF\#16304926. We thank the authors of \cite{DCJM} for sharing an early preprint with us.
%==============================================================

\section{Algebraic preliminaries}\label{sec:pre}
In this section we fix notation and recall the algebraic background: quantum groups, quantum torus algebras and their mutations, the cluster realization of $\fD_q(\g)$, and the Casimir elements.
%==============================================================
\subsection*{Notation}
Throughout this paper, $\g=\sl_{n+1}(\C)$ is the simple Lie algebra of type $A_n$, with root index set $I=\{1,\dots,n\}$ and \emph{Cartan matrix} $A=(a_{ij})_{i,j\in I}$,
\Eq{
a_{ij}=\case{2&\mbox{if $i=j$,}\\-1&\mbox{if $|i-j|=1$,}\\0&\mbox{otherwise.}}
}
The Weyl group $W\simeq S_{n+1}$ is generated by the simple reflections $s_i$, $i\in I$, and we write
\Eq{
N:=l(w_0)=\frac{n(n+1)}{2}}
for the length of its longest element $w_0$.

Let $\{\a_i\}_{i\in I}$ be the simple roots of $\g=\sl_{n+1}$, equipped with the symmetric bilinear form $(\a_i,\a_j):=a_{ij}$. We denote by $\Phi_+$ the set of positive roots. For $\mu,\nu\in\bigoplus_{i\in I}\Q\a_i$, we write $\mu\leq\nu$ if $\nu-\mu\in\sum_{i\in I}\Z_{\geq0}\a_i$. The fundamental weights $\omega_k\in\bigoplus_{i\in I}\Q\a_i$, $k\in I$, are defined by $(\omega_k,\a_j)=\d_{kj}$ for any $j\in I$, or more explicitly
\Eq{
\omega_k=\sum_{j\in I}(A\inv)_{kj}\a_j.}
Finally, let $\rho:=\frac12\sum_{\a\in\Phi_+}\a$.
%==============================================================
\subsection{Quantum groups $\cU_q(\g)$ and $\fD_q(\g)$}\label{sec:pre:Uq}
For any finite-dimensional complex semisimple Lie algebra $\g$, Drinfeld \cite{Dr1, Dr2} and Jimbo \cite{Ji1} associated to it a remarkable Hopf algebra $\cU_q(\g)$ known as the \emph{quantum group}, which is a certain deformation of the universal enveloping algebra. We follow the notation of \cite{Ip7} for $\cU_q(\g)$ as well as for the Drinfeld double $\fD_q(\g)$ of its Borel part. As before, we restrict the definitions below to the case $\g=\sl_{n+1}$.

\begin{Def} We define $\fD_q(\g)$ to be the $\C(q^{\half})$-algebra generated by the elements
\Eq{\{\bE_i, \bF_i,\bK_i^{\pm1}, \bK_i'^{\pm1}\}_{i\in I}}
subject to the following relations (we will omit the obvious relations involving $\bK_i^{-1}$ and $\bK_i'^{-1}$ below for simplicity):
\Eq{
\bK_i\bE_j&=q^{a_{ij}}\bE_j\bK_i, &\bK_i\bF_j&=q^{-a_{ij}}\bF_j\bK_i,\label{KK1}\\
\bK_i'\bE_j&=q^{-a_{ij}}\bE_j\bK_i', &\bK_i'\bF_j&=q^{a_{ij}}\bF_j\bK_i',\label{KK2}\\
\bK_i\bK_j&=\bK_j\bK_i, &\bK_i'\bK_j'&=\bK_j'\bK_i', &\bK_i\bK_j' = \bK_j'\bK_i,\label{KK3}\\
&&[\bE_i,\bF_j]&= \d_{ij}\frac{\bK_i-\bK_i'}{q-q\inv},\label{EFFE}
}
together with the \emph{Serre relations}
\Eq{
\case[l@{\qquad}l]{
\begin{aligned}\bE_i^2\bE_j-[2]_q\bE_i\bE_j\bE_i+\bE_j\bE_i^2&=0\\ \bF_i^2\bF_j-[2]_q\bF_i\bF_j\bF_i+\bF_j\bF_i^2&=0\end{aligned} & |i-j|=1,\\[1em]
\begin{aligned}\bE_i\bE_j&=\bE_j\bE_i\\ \bF_i\bF_j&=\bF_j\bF_i\end{aligned} & |i-j|>1,}\label{Serre}
}
where $\dis [k]_q:=\frac{q^k-q^{-k}}{q-q\inv}$ is the \emph{$q$-number}.
\end{Def}

The algebra $\fD_q(\g)$ is a Hopf algebra with coproduct
\Eq{
\D(\bE_i)&=1\ox \bE_i+\bE_i\ox \bK_i,&\D(\bK_i)&=\bK_i\ox \bK_i,\nonumber\\
\D(\bF_i)&=\bF_i\ox 1+\bK_i'\ox \bF_i,&\D(\bK_i')&=\bK_i'\ox \bK_i'.
}
We will not need the counit and antipode in this paper.

\begin{Def}
The \emph{quantum group} $\cU_q(\g)$ is defined as the quotient
\Eq{
\cU_q(\g):=\fD_q(\g)/\<\bK_i\bK_i'=1\>_{i\in I},
}
and it inherits a well-defined Hopf algebra structure from $\fD_q(\g)$.
\end{Def}
\begin{Rem} $\fD_q(\g)$ is the \emph{Drinfeld double} of the quantum Borel subalgebra $\cU_q(\fb)$ generated by $\bE_i$ and $\bK_i$.
\end{Rem}

\begin{Nota}\label{notbi}
In the split real case with $q\in \C$, we require $|q|=1$ and write
\Eq{q:=e^{\pi \bi  b^2},}
where $\bi=\sqrt{-1}$ and $0<b<1$.
\end{Nota}

\begin{Def}We define the rescaled generators by
\Eq{
\be_i &:=\left(\frac{\bi }{q-q\inv}\right)\inv \bE_i,&\bf_i &:=\left(\frac{\bi }{q-q\inv}\right)\inv \bF_i.\label{rescaleFF}
}
We also denote by $\fD_q(\g)$ the $\C(q^{\half})$-algebra generated by
\Eq{\{\be_i, \bf_i, \bK_i, \bK_i'\}_{i\in I}
} and the corresponding quotient by $\cU_q(\g)$. The generators satisfy all the defining relations above except \eqref{EFFE}, which is modified to
\Eq{\label{EFFE2}
[\be_i, \bf_j]=\d_{ij} (q-q\inv)(\bK_i'-\bK_i).
}
\end{Def}
\begin{Def}
We define $\cU_q(\g_\R)$ to be the real form of $\cU_q(\g)$ induced by the star structure
\Eq{\be_i^*=\be_i,\tab \bf_i^*=\bf_i,\tab \bK_i^*=\bK_i,}
with $q^*=\over{q}=q\inv$, making it a Hopf $*$-algebra.
\end{Def}

%==============================================================
\subsection{Quantum torus algebras and cluster mutations}\label{sec:pre:qtorus}
We only consider skew-symmetric cluster algebras in this paper, so we omit the discussion of multipliers.
\begin{Def} A \emph{cluster seed} is a datum
\Eq{
\bQ=(Q, Q_0, B),
} where $Q$ is a finite set, $Q_0\subset Q$ is a subset called the \emph{frozen subset}, and $B=(\e_{ij})_{i,j\in Q}$ is a skew-symmetric $\frac12\Z$-valued matrix called the \emph{exchange matrix}, such that $\e_{ij}\in\Z$ unless $i,j\in Q_0$. The rank of $\bQ$ is defined to be the rank of the matrix $B$.
\end{Def}
Let $\L_\bQ$ be a $\Z$-lattice with basis $\{\vec{e}_i\}_{i\in Q}$. We define a skew-symmetric $\frac12\Z$-valued form $(-,-)$ on $\L_\bQ$ by
\Eq{\label{LQform}
(\vec{e}_i, \vec{e}_j):=\e_{ij}.
}
The \emph{central sublattice} of $\L_\bQ$ is the radical of $(-,-)$,
\Eq{\label{rad}\L_\bQ^0:=\{\mu\in\L_\bQ:(\mu,\nu)=0\ \mbox{for all }\nu\in\L_\bQ\}.}
It has rank $|Q|-\rank(\bQ)$, and $\L_\bQ^0\ox\R$ is the radical of the $\R$-bilinear extension of $(-,-)$ to $\L_\bQ\ox\R$.

\begin{Def} Let $q$ be a formal parameter. We define the \emph{quantum torus algebra}\footnote{We abuse the notation here for convenience. More precisely it should be written as $\cO_q(\cX^\bQ)$ where $\cX^\bQ$ denotes the cluster Poisson torus associated to the seed $\bQ$. See also Definition~\ref{regOq}.} $\cX_q^\bQ$ associated to a cluster seed $\bQ$ to be the associative algebra over $\C(q^{\half})$ generated by $\{X_i^{\pm 1}\}_{i\in Q}$ subject to the relations
\Eq{\label{XiXj}
X_iX_j=q^{-2\e_{ij}}X_jX_i,\tab i,j\in Q.
}
The generators $X_i\in \cX_q^\bQ$ are called the \emph{quantum cluster variables}, and they are called \emph{frozen} if $i\in Q_0$.

Alternatively, $\cX_q^\bQ$ is generated by $\{X_{\mu}\}_{\mu\in \L_\bQ}$ with $X_0:=1$ subject to the relations
\Eq{\label{XlXm}q^{(\mu,\nu)}X_{\mu}X_{\nu} = X_{\mu+\nu},\tab \mu,\nu\in\L_\bQ.}

Finally, we define $\bT_q^\bQ$ to be the \emph{fraction field} of the quantum torus algebra $\cX_q^\bQ$, which is well defined since $\cX_q^\bQ$ is an Ore domain \cite[Appendix]{BZ}.
\end{Def}

\begin{Nota}\label{xik}
Under this realization, we shall write
\Eq{
X_i=X_{\vec{e}_i},
} and define the monomials (allowing the indices to repeat)
\Eq{X_{i_1,\dots,i_k}:=X_{\vec{e}_{i_1}+\cdots+\vec{e}_{i_k}},}
or more generally for any $n_1,\dots,n_k\in \Z$,
\Eq{X_{i_1^{n_1},\dots,i_k^{n_k}}:=X_{n_1\vec{e}_{i_1}+\cdots+n_k\vec{e}_{i_k}}.}
A collection of monomials is said to be \emph{independent} if the underlying vectors of the indices are linearly independent over $\R$.
\end{Nota}

\begin{Def}\label{quiver}
We associate to each cluster seed $\bQ=(Q,Q_0,B)$ a quiver, denoted again by $\bQ$, with vertices labeled by $Q$ and adjacency matrix $B$. By \eqref{XiXj}, a single arrow $i\to j$ represents the algebraic relation
\Eq{
X_iX_j=q^{-2}X_jX_i,\tab i,j\in Q.}
\end{Def}
\begin{Nota}\label{thick}
We will use squares to denote frozen vertices $i\in Q_0$ and circles otherwise. We will also use dashed arrows if $|\e_{ij}|=\half$, which only occur between frozen vertices.
\end{Nota}

\begin{Nota}\label{path}
A \emph{path} on the quiver $\bQ$ is a sequence of vertices
\Eq{\bv=(v_1,v_2,\dots,v_S),\tab v_1\to v_2\to\cdots\to v_S,}
connected by arrows, allowing multiple arrows, where a vertex may appear more than once. For any $1\leq k\leq S$ let
\Eq{\label{vk}\vec{v}_k:=\vec{e}_{v_1}+\vec{e}_{v_2}+\cdots+\vec{e}_{v_k}\in\L_\bQ,}
so that $X_{\vec{v}_k}=X_{v_1,\dots,v_k}$ in Notation~\ref{xik}. The coefficient of $\vec{e}_v$ in $\vec{v}_k$ is the number of indices $j\leq k$ with $v_j=v$, which can be greater than $1$. We define the \emph{telescopic sum} and the \emph{full monomial} of $\bv$ by
\Eq{\label{Xpath}
X(\bv)&:=\sum_{k=1}^{S-1}X_{\vec{v}_k}=X_{v_1}+X_{v_1,v_2}+\cdots+X_{v_1,\dots,v_{S-1}},\\
X_\bv&:=X_{\vec{v}_S}=X_{v_1,\dots,v_S}.\label{Xfull}
}
The terms of $X(\bv)$ are ordered by increasing $k$ along the path, and are pairwise distinct monomials.
\end{Nota}

\begin{Def}\label{def:central} A Laurent monomial $C\in \cX_q^\bQ$ is called a \emph{central monomial} if it commutes with every cluster variable $X_i$, $i\in Q$. Equivalently $C=X_\mu$ with $\mu\in\L_\bQ^0$, see \eqref{rad}. The center of $\cX_q^\bQ$ is generated by $|Q|-\rank(\bQ)$ independent central monomials.
\end{Def}

\begin{Def}\label{qmut} Given a cluster seed $\bQ=(Q,Q_0,B)$ and an element $k\in Q\setminus Q_0$, a \emph{cluster mutation in direction $k$} is another seed $\mu_k^q(\bQ):=\bQ'=(Q', Q_0', B')$ with $Q':=Q$, $Q_0':=Q_0$ and
\Eq{
\e'_{ij} &:= \case{-\e_{ij}&\mbox{if $i=k$ or $j=k$},\\ \e_{ij}+\frac{\e_{ik}|\e_{kj}|+|\e_{ik}|\e_{kj}}{2}&\mbox{otherwise}.}
}
The cluster mutation in direction $k$ induces an isomorphism $\mu_k^q:\bT_q^{\bQ'}\to\bT_q^{\bQ}$ called the \emph{quantum cluster mutation}, defined by
\Eq{\label{eq:qmut}
\mu_k^q(X_i'):=\case{X_k\inv&\mbox{if $i=k$},\\ \dis X_i\prod_{r=1}^{|\e_{ki}|}(1+q^{2r-1}X_k)&\mbox{if $i\neq k$ and $\e_{ki}\leq 0$},\\\dis X_i\prod_{r=1}^{\e_{ki}}(1+q^{2r-1}X_k\inv)\inv&\mbox{if $i\neq k$ and $\e_{ki}\geq 0$},}
}
where we denote by $X_i'$ the quantum cluster variables of $\bT_q^{\bQ'}$.
\end{Def}
\begin{Def}\label{regOq} We denote by $\cO_q(\cX)$ the quantum algebra of regular functions of the cluster variety $\cX$. More precisely, $\cO_q(\cX)$ consists of all elements $f\in \cX_q^\bQ$ which remain Laurent polynomials under all quantum cluster mutations. Equivalently, $\cO_q(\cX)$ is the quantum upper cluster algebra of $\cX$.

We will also refer to elements of $\cO_q(\cX)$ as \emph{universally Laurent polynomials}\footnote{This terminology usually refers to the classical $q=1$ setting.}.
\end{Def}

A useful criterion is the following lemma.
\begin{Lem}\cite{Shen}\label{stdmon} A cluster monomial $X_\mu \in \cX_q^\bQ$ with $\mu\in\L_\bQ$ is called a \emph{standard monomial} if it is a sink\footnote{In \cite{Shen}, the exchange matrix is the negative of ours.} with respect to mutable vertices, in the sense that
\Eq{
(\mu,\vec{e}_j)\leq 0,\tab \forall j\in Q\setminus Q_0.
}
An element $f\in \cX_q^\bQ$ belongs to $\cO_q(\cX)$, i.e.\ is a universally Laurent polynomial, if it can be cluster mutated to a standard monomial in some cluster seed.
\end{Lem}

%==============================================================
\subsection{Cluster realization of $\fD_q(\g)$}\label{sec:pre:cluster}
The Drinfeld double embeds in the quantum upper cluster algebra $\cO_q(\cX)$, where $\cX=\mathscr{P}_{G,\odot}$ is the moduli space of framed $G$-local systems with pinnings on the once-punctured disk $\odot$ with two marked points on its boundary \cite{GS}. A natural initial seed $\bQ=\bD(\bi_0)$ can be constructed from a reduced expression of the longest element $w_0$ of the Weyl group. Explicitly:
\begin{Thm}\cite{Ip7, IYe}\label{thm:Ip7} Given a reduced word $\bi_0$ of the longest element of the Weyl group, one can construct the \emph{basic quiver} $\bD(\bi_0)$ with $2N+2n$ vertices and its associated quantum torus algebra $\cX_q^{\bD(\bi_0)}$ such that
\begin{itemize}
\item There exists an embedding of the Drinfeld double\footnote{Throughout this paper, we use bold letters to denote the generators of $\fD_q(\g)$ or $\cU_q(\g)$, while unbolded Roman letters denote their images in a quantum torus algebra.}
\Eq{\iota: \fD_q(\g)&\inj \cX_q^{\bD(\bi_0)}\nonumber\\
(\be_i, \bf_i, \bK_i, \bK_i') &\mapsto (e_i, f_i, K_i, K_i'),\label{dqxq}
}
where $K_i$ and $K_i'$ are cluster monomials, such that the $K_iK_i'$, $i\in I$, are $n$ independent central monomials of $\cX_q^{\bD(\bi_0)}$.
\item In particular we have an embedding
\Eq{\iota: \cU_q(\g)&\inj \cX_q^{\bD(\bi_0)}/\<K_iK_i'=1\>_{i\in I}. \label{uqxq}}
\item The images $e_i,f_i,K_i,K_i'$ are \emph{universally polynomial} \cite{IYe}: in every seed mutation equivalent to $\bD(\bi_0)$, they are polynomials in the quantum cluster variables. In particular $\iota(\fD_q(\g))\sub\cO_q(\cX)$.
\item The basic quivers $\bD(\bi_0')$ associated to different reduced words $\bi_0'$ are mutation equivalent.
\end{itemize}
\end{Thm}
We omit the detailed construction of the basic quiver and refer to \cite{GS,Ip8} for details and examples. We refer to the seed $\bD(\bi_0)$ where $\bi_0=(1\;21\;321\;\dots\;n\;n-1\;\dots321)$ as the \emph{standard seed}.

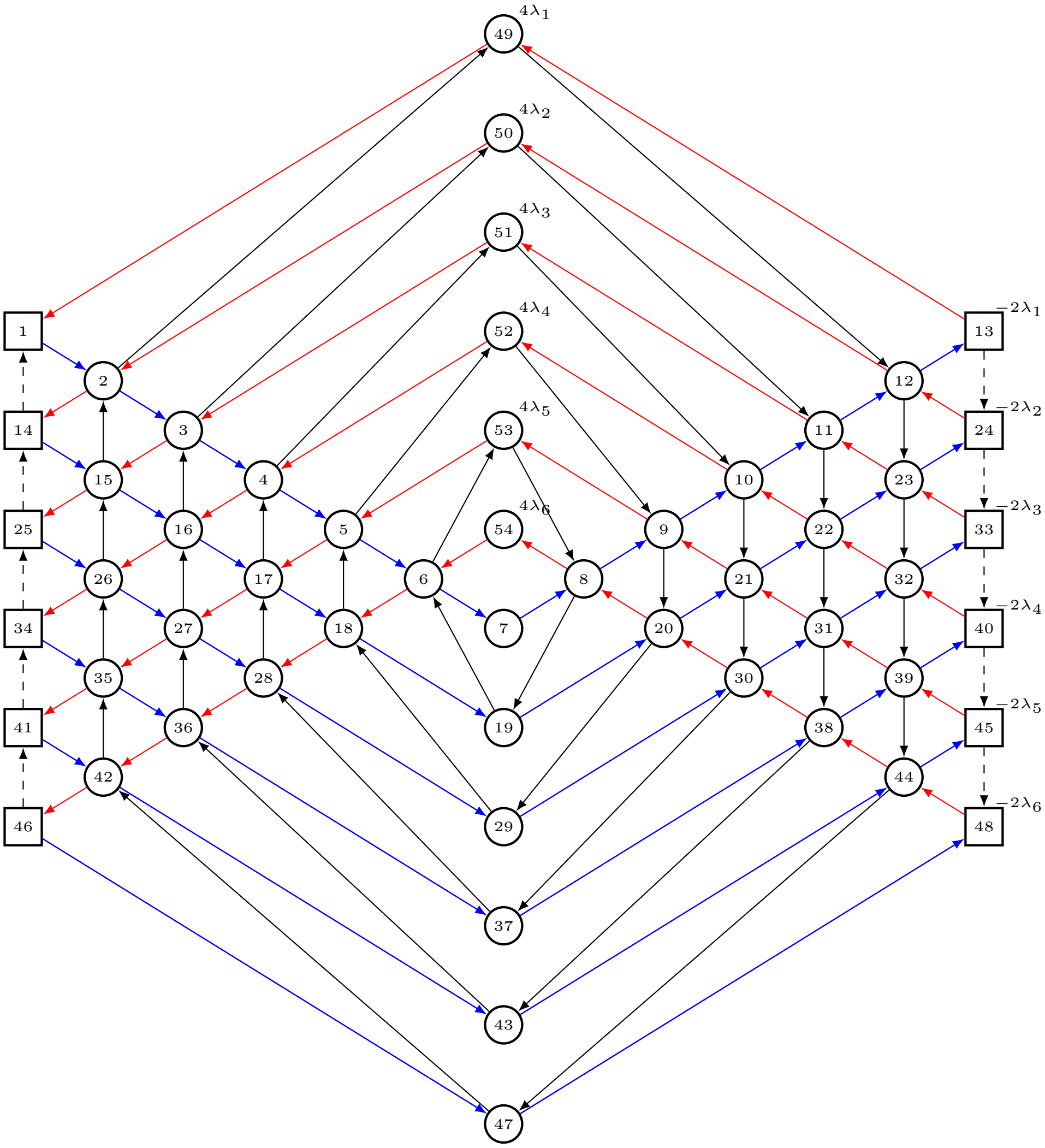
\begin{figure}[htb!]
\centering
\begin{tikzpicture}[every node/.style={inner sep=0, minimum size=0.45cm, thick, font=\tiny}, x=0.97cm, y=0.6cm]
\foreach \y [count=\c from 1] in{46,41,34,25,14,1}
\foreach \x in{1,...,\c}{
	\pgfmathtruncatemacro{\ind}{\x+\y-1}
	\pgfmathtruncatemacro{\indop}{\y+2*\c-\x+1}
	\pgfmathtruncatemacro{\r}{7-\c}
	\ifthenelse{\x=1}{
		\node(\ind) at (\x-1,2*\c-1-\x)[draw] {\ind};
		\node [label={[xshift=1.2em, yshift=-0.6em] \tiny $-2\l_\r$}](\indop) at (13-\x,2*\c-1-\x)[draw] {\indop};
	}{
		\node(\ind) at (\x-1,2*\c-1-\x)[draw, circle]{\ind};
		\node(\indop) at (13-\x,2*\c-1-\x)[draw, circle]{\indop};
	}
}
\foreach \x[count=\c from 1] in{7,19,29,37,43,47}{
\node (\x) at (6, 6-\c*2)[draw, circle]{\x};
}
\foreach \x[count=\c from 1] in{49,50,51,52,53,54}{
\node[label={[xshift=1.1em, yshift=-0.6em] \tiny $4\l_\c$}](\x) at (6, 18-\c*2)[draw, circle]{\x};
}
\foreach \x[count=\c from 1]in{46,41,34,25,14,1}{
\pgfmathtruncatemacro{\ee}{\x+2*\c}{
	\drawpath{\x,...,\ee}{blue}
}
}
\drawpath{46,47,48}{blue}
\drawpath{41,42,43,44,45}{blue}
\drawpath{34,35,36,37,38,39,40}{blue}
\drawpath{25,26,27,28,29,30,31,32,33}{blue}
\drawpath{14,15,16,17,18,19,20,21,22,23,24}{blue}
\drawpath{1,2,3,4,5,6,7,8,9,10,11,12,13}{blue}
\drawpath{13,49,1}{, red}
\drawpath{24,12,50,2,14}{, red}
\drawpath{33,23,11,51,3,15,25}{, red}
\drawpath{40,32,22,10,52,4,16,26,34}{, red}
\drawpath{45,39,31,21,9,53,5,17,27,35,41}{, red}
\drawpath{48,44,38,30,20,8,54,6,18,28,36,42,46}{, red}
\drawpath{6,53,8,19,6}{}
\drawpath{5,52,9,20,29,18,5}{}
\drawpath{4,51,10,21,30,37,28,17,4}{}
\drawpath{3,50,11,22,31,38,43,36,27,16,3}{}
\drawpath{2,49,12,23,32,39,44,47,42,35,26,15,2}{}
\drawpath{46,41,34,25,14,1}{dashed, }
\drawpath{13,24,33,40,45,48}{dashed, }
\end{tikzpicture}
\caption{The standard quiver $\bD(\bi_0)$ of type $A_6$, with the labeling of the vertices used in Section~\ref{sec:algrec}. The paths $\bv(\be_i)$ are drawn in red and $\bv(\bf_i)$ in blue. Labels outside the vertices indicate the central parameters of the polarization $\pi_\l$.}
\label{fig-A6}
\end{figure}

In the standard seed, each $\bg\in\{\be_i,\bf_i\}_{i\in I}$ is given by a path $\bv(\bg)$ on $\bD(\bi_0)$ \cite{Ip7}, such that
\Eq{\label{patheq}
\iota(\bg)=X(\bv(\bg)),\tab K_i=X_{\bv(\be_i)},\tab K_i'=X_{\bv(\bf_i)}.
}
See Figure~\ref{fig-A6} for the case of type $A_6$.

%==============================================================
\subsection{Casimir operators}\label{sec:pre:cas}
For the following definitions, we require an extension $\what{\cU}_q(\g):=\cU_q(\g)[\bK_i^{\pm\frac{1}{n+1}}]$ of the quantum group, where $n+1$ is the Coxeter number of $\g=\sl_{n+1}$, in order to allow fractional powers of the Cartan generators $\bK_i$. For any $\mu=\sum_{i\in I}m_i\a_i$ with $m_i\in\frac{1}{n+1}\Z$, we write
\Eq{\bK_\mu:=\prod_{i\in I}\bK_i^{m_i},\tab \bK'_\mu:=\prod_{i\in I}\bK_i'^{m_i}.}

\begin{Thm}\cite{Ip5} The center of $\what{\cU}_q(\g)$ is generated by the $n$ generalized Casimir elements
\Eq{\bC_k:=(1\ox \mathrm{Tr}|_{V_k}^q)(RR_{21}),\label{caseq}}
where
\begin{itemize}
\item $V_k=\L^k V_1$ is the $k$-th fundamental representation of $\cU_q(\g)$, $k=1,\dots,n$, where $V_1$ is the standard representation.
\item the quantum trace $\mathrm{Tr}|_V^q$ of $x\in \cU_q(\g)$ is given by
\Eq{\mathrm{Tr}|_V^q(x):=\mathrm{Tr}|_V(xu\inv),}
where
\Eq{\label{ueq} u:=\bK_{2\rho}\til{\bK}_{2\rho},\tab \bK_{2\rho}:=\prod_{j\in I}\bK_j^{j(n+1-j)},\tab \til{\bK}_{2\rho}:=\prod_{j\in I}\til{\bK}_j^{j(n+1-j)}.}
Here $2\rho=\sum_{j\in I}j(n+1-j)\a_j$, and $\til{\bK}_j:=\bK_j^{\frac{1}{b^2}}$ is the Cartan generator of the modular double, which is well defined in the positive representations by functional calculus, see Theorem~\ref{thm:stone}.
\item $R\in \cU_q(\g) \what{\ox} \cU_q(\g)$ is the universal $R$-matrix.
\end{itemize}
\end{Thm}

\begin{Rem} In fact $\bC_V:=(1\ox \mathrm{Tr}|_V^q)(RR_{21})$ also lies in the center of $\what{\cU}_q(\g)$ for any finite-dimensional representation $V$ of $\cU_q(\g)$. Hence one may refer to $\bC_k$ defined above as the generalized Casimirs with respect to the fundamental representations.
\end{Rem}

\begin{Ex} For $\cU_q(\sl_2)$, the Casimir element is given by
\Eq{
\bC&=\be\bf  - q\inv\bK - q \bK\inv\\
&=\bf\be-q\bK-q\inv \bK\inv\nonumber.
}
For $\cU_q(\sl_3)$, the two generalized Casimir elements are given by
{\small\Eq{
\bC_1=&\bK(q^{-2} \bK_1\bK_2+\bK_1\inv \bK_2 + q^2 \bK_1\inv \bK_2\inv -q\inv \bK_2 \be_1\bf_1-q\bK_1\inv \be_2\bf_2 + \be_{21}\bf_{12}),\label{Cas3a}\\
\bC_2=&\bK\inv(q^{2} \bK_1\inv \bK_2\inv+\bK_1 \bK_2\inv + q^{-2} \bK_1 \bK_2 -q \bK_2\inv \be_1\bf_1-q\inv \bK_1 \be_2\bf_2 + \be_{12}\bf_{21}),\label{Cas3b}
}}
where $\bK=\bK_1^{\frac{1}{3}}\bK_2^{-\frac{1}{3}}$, and
\Eq{\be_{ij}:=\frac{q^{\half}\be_j\be_i - q^{-\half}\be_i\be_j}{q-q\inv},\tab \bf_{ij}:=\frac{q^{\half}\bf_j\bf_i - q^{-\half}\bf_i\bf_j}{q-q\inv}} are the images of Lusztig's isomorphism extended to the positive generators \cite{Ip4}.
\end{Ex}

We now describe the corresponding central elements of the Drinfeld double. Let $\what{\fD}_q(\g):=\fD_q(\g)[\bK_i^{\pm\frac{1}{n+1}},\bK_i'^{\pm\frac{1}{n+1}}]$. Write formally $\bK_i=q^{H_i}$ and $\bK_i'=q^{H_i'}$, so that the Cartan factor of $R$ is a power of $q$ in the elements $H_i\ox H_j$. We define $R^{\fD}$ to be the element obtained from $R$ by replacing $H_j$ by $-H_j'$ in the second tensor factor of its Cartan factor, and we let $R^{\fD}_{21}$ be its flip. Any finite-dimensional representation $V$ of $\cU_q(\g)$ is a representation of $\fD_q(\g)$ by letting $\bK_i'$ act as $\bK_i\inv$, so that $R^{\fD}$ is given on $\what{\fD}_q(\g)\ox V$ by the same formula as $R$ on $\what{\cU}_q(\g)\ox V$.

\begin{Def}\label{def:CasD} For any $k=1,\dots,n$, the generalized Casimir element of $\fD_q(\g)$ is
\Eq{\bC_k^{\fD}:=(1\ox \mathrm{Tr}|_{V_k}^q)(R^{\fD}R^{\fD}_{21})\in\what{\fD}_q(\g).}
\end{Def}

The proof of \cite{Ip5} applies verbatim and shows that $\bC_k^{\fD}$ lies in the center of $\what{\fD}_q(\g)$. Moreover, $\bC_k^{\fD}$ reduces to $\bC_k$ under $\bK_i'\mapsto\bK_i\inv$. To simplify notation, we will also write $\bC_k$ for $\bC_k^{\fD}$.

For any $\b\geq0$, we denote by $\cU_q^+(\g)_\b$ (resp.\ $\cU_q^-(\g)_{-\b}$) the span of the products of the $\be_i$ (resp.\ $\bf_i$) of weight $\b$ (resp.\ $-\b$).

\begin{Lem}\label{lem:CasCartan} Every term of $\bC_k$ is of the form $\bK_\nu\,x\,\bK'_{-\nu-\b}$, where $\b\geq0$, $x\in\cU_q^+(\g)_\b\,\cU_q^-(\g)_{-\b}$, and $\nu,\nu+\b$ are weights of $V_k$. In particular, since every weight $\mu$ of $V_k$ satisfies $\mu\leq\omega_k$,
\Eq{
\label{CasCartaneq}\bK_{-\omega_k}\bK'_{\omega_k}\,\bC_k\in\fD_q(\g),}
where all exponents of the $\bK_i$ are non-positive and all exponents of the $\bK_i'$ are non-negative.
\end{Lem}
\begin{proof}
The non-Cartan parts of $R^{\fD}$ and $R^{\fD}_{21}$ are sums of products of root vectors, with the $\be_i$ in one tensor factor and the $\bf_i$ of the opposite weight in the other. The quantum trace over $V_k$ only picks the terms whose second tensor factor preserves each weight space of $V_k$. Hence the root vectors in the first tensor factor of each such term form an element $x\in\cU_q^+(\g)_\b\,\cU_q^-(\g)_{-\b}$ for some $\b\geq0$.

On a weight vector of $V_k$, the Cartan factors of $R^{\fD}$ and $R^{\fD}_{21}$ produce $\bK_\nu$ and $\bK'_{-\nu-\b}$ respectively in the first tensor factor, where $\nu$ and $\nu+\b$ are the weights of $V_k$ before and after the action of the root vectors of weight $\pm\b$ in the second factor. Since $x$ has weight $0$, it commutes with all $\bK_i$ and $\bK_i'$, so the order of the factors is irrelevant. Multiplying by $\bK_{-\omega_k}\bK'_{\omega_k}$ gives the Cartan factor $\bK_{\nu-\omega_k}\bK'_{\omega_k-\nu-\b}$, whose exponents are integral, non-positive in the $\bK_i$ and non-negative in the $\bK_i'$, since $\nu\leq\omega_k$ and $\nu+\b\leq\omega_k$.
\end{proof}

\begin{Ex}\label{CasimirRem} For $\fD_q(\sl_3)$, the two generalized Casimir elements of Definition~\ref{def:CasD} are given by
{\small\Eq{
\bC_1=&\bK_{-\omega_2}\bK'_{-\omega_1}\left(q^{-2} \bK_1\bK_2+\bK_1' \bK_2 + q^2 \bK_1' \bK_2' -q\inv \bK_2 \be_1\bf_1-q\bK_1' \be_2\bf_2 + \be_{21}\bf_{12}\right),\nonumber\\
\bC_2=&\bK_{-\omega_1}\bK'_{-\omega_2}\left(q^{2} \bK_1' \bK_2'+\bK_1 \bK_2' + q^{-2} \bK_1 \bK_2 -q \bK_2' \be_1\bf_1-q\inv \bK_1 \be_2\bf_2 + \be_{12}\bf_{21}\right),
}}
where $\bK_{\omega_1}=\bK_1^{\frac23}\bK_2^{\frac13}$ and $\bK_{\omega_2}=\bK_1^{\frac13}\bK_2^{\frac23}$, and similarly for $\bK'$. Under $\bK_i'\mapsto\bK_i\inv$ these reduce to \eqref{Cas3a} and \eqref{Cas3b}. The diagonal terms of $\bC_1$ are $\bK_\nu\bK'_{-\nu}$ for the weights $\nu=\omega_1,\ \omega_1-\a_1,\ -\omega_2$ of $V_1$, in agreement with Lemma~\ref{lem:CasCartan}. Moreover, since $\omega_1+\omega_2=\a_1+\a_2$, we have $\bK_{-\omega_k}\bK'_{\omega_k}\bC_k=\bK_1\inv\bK_2\inv(\cdots)$ for both $k=1,2$, where $(\cdots)$ denotes the corresponding bracket above, so that all the powers of $\bK_i$ and $\bK_i'$ are integral, as in \eqref{CasCartaneq}.
\end{Ex}

%==============================================================
\section{Analytic preliminaries}\label{sec:preana}
%==============================================================
In this section we recall the analytic background: unbounded operators and von Neumann algebras, polarizations of quantum torus algebras, and the precise definition of the positive representations together with the notion of strong irreducibility.

%==============================================================
\subsection{Unbounded operators and von Neumann algebras}\label{sec:pre:vN}
We collect the minimal terminology from functional analysis needed in this paper. Standard references are \cite{RS, Kato}. Proofs of the less standard statements are given in Appendix~\ref{App:unbdd}. Throughout, $\cH$ is a separable Hilbert space with inner product $\<-,-\>$, and $\cB(\cH)$ is the algebra of bounded operators on $\cH$.

\begin{Def}\label{def:ops}
An \emph{operator} on $\cH$ is a linear map $T:\Dom T\to\cH$ defined on a linear subspace $\Dom T\sub\cH$, called its \emph{domain}, and $T$ is \emph{densely defined} if $\Dom T$ is dense. We write $S\sub T$ if $\Dom S\sub\Dom T$ and $T|_{\Dom S}=S$. For operators $S,T$, the sum $S+T$ and product $ST$ are always taken on their \emph{natural domains}
\Eq{\label{STdom}\Dom(S+T):=\Dom S\cap\Dom T,\tab \Dom(ST):=\{\xi\in\Dom T: T\xi\in\Dom S\}.}
$T$ is \emph{closed} if its graph $\{(\xi,T\xi):\xi\in\Dom T\}$ is closed in $\cH\o+\cH$, and \emph{closable} if the closure of its graph is the graph of an operator $\over T$, the \emph{closure} of $T$. A subspace $\cD\sub\Dom T$ is a \emph{core} of a closed operator $T$ if $\over{T|_\cD}=T$.
\end{Def}

\begin{Def}\label{def:adjoint}
Let $T$ be a densely defined operator on $\cH$. Its \emph{adjoint} $T^*$ has domain the set of $\n\in\cH$ such that $\xi\mapsto\<T\xi,\n\>$ is bounded on $\Dom T$, and $\<T\xi,\n\>=\<\xi,T^*\n\>$. Then $T$ is
\begin{itemize}
\item \emph{symmetric} if $T\sub T^*$;
\item \emph{self-adjoint} if $T=T^*$, domains included;
\item \emph{essentially self-adjoint} if it is symmetric and $\over T$ is self-adjoint;
\item \emph{positive} if it is self-adjoint and $\<T\xi,\xi\>\geq0$ for any $\xi\in\Dom T$, and \emph{strictly positive} if moreover $\ker T=0$.
\end{itemize}
If $U\in\cB(\cH)$ is unitary, $UTU^*$ is defined on $U\Dom T$, and it is self-adjoint (resp.\ strictly positive) if $T$ is.
\end{Def}

\begin{Thm}[Functional calculus and Stone's theorem]\label{thm:stone}\cite[Thm.~VIII.4, VIII.8]{RS}
Let $T$ be a self-adjoint operator on $\cH$. For every Borel function $f:\R\to\C$ there is an operator $f(T)$, which is self-adjoint if $f$ is real, and bounded with $\|f(T)\|\leq\sup|f|$ if $f$ is bounded. In particular $t\mapsto e^{\bi tT}$ is a strongly continuous one-parameter group of unitaries, and every such group is of this form for a unique self-adjoint $T$. For a unitary $U\in\cB(\cH)$, $Ue^{\bi tT}U^*=e^{\bi tUTU^*}$. If $T$ is strictly positive, then $\log T$, $T\inv$, $T^s$ ($s\in\R$) are self-adjoint, and
\Eq{T^{\bi t}:=e^{\bi t\log T},\tab t\in\R,}
are unitary.
\end{Thm}

\begin{Def}\label{def:strong}
A bounded operator $\Phi\in\cB(\cH)$ \emph{strongly commutes} with a self-adjoint operator $T$ on $\cH$ if
\Eq{\Phi\, e^{\bi tT}=e^{\bi tT}\,\Phi,\tab t\in\R.}
If $T$ is strictly positive, this is equivalent to $\Phi T^{\bi t}=T^{\bi t}\Phi$ for all $t\in\R$. Indeed, $T^{\bi t}=e^{\bi t\log T}$ by Theorem~\ref{thm:stone}, and $T=e^{\log T}$, $\log T$ are Borel functions of each other, so by Lemma~\ref{lem:App:spec} commutation with all $e^{\bi tT}$ and commutation with all $e^{\bi t\log T}$ are both equivalent to commutation with all bounded Borel functions of $T$.
\end{Def}
By Lemma~\ref{lem:App:spec}, equivalently $\Phi$ commutes with all spectral projections of $T$, which is the notion used in \cite{FI, Ip2}. Note that commutation on a common dense invariant subspace does not imply strong commutation, as shown by the modular double in Example~\ref{ex:App:modular}.

\begin{Def}\label{def:vN}
For a subset $\cS\sub\cB(\cH)$, its \emph{commutant} is
\Eq{\cS':=\{\Phi\in\cB(\cH):\Phi S=S\Phi\ \mbox{for all } S\in\cS\},}
and $\cS'':=(\cS')'$. A \emph{von Neumann algebra} is a $*$-subalgebra $\fM\sub\cB(\cH)$ with $\fM=\fM''$. If $\cS=\cS^*$, then $\cS''$ is the smallest von Neumann algebra containing $\cS$, called the von Neumann algebra \emph{generated} by $\cS$, and $(\cS'')'=\cS'$.
\end{Def}
By von Neumann's bicommutant theorem, $\cS''$ is the strong operator closure of the unital $*$-algebra generated by $\cS$. In particular, $\fM'=\C\cdot1$ if and only if $\fM=\cB(\cH)$: if $\fM'=\C\cdot1$, then $\fM=\fM''=(\C\cdot1)'=\cB(\cH)$, and conversely $\cB(\cH)'=\C\cdot1$.

\begin{Def}\label{def:affil}
A self-adjoint operator $Z$ on $\cH$ is \emph{affiliated} with a von Neumann algebra $\fM\sub\cB(\cH)$ if $e^{\bi tZ}\in\fM$ for all $t\in\R$.
\end{Def}
\begin{Lem}\label{lem:affil}
Let $\fM\sub\cB(\cH)$ be a von Neumann algebra and $Z$ a self-adjoint operator on $\cH$.
\begin{enumerate}
\item $Z$ is affiliated with $\fM$ if and only if $U ZU^*=Z$, domains included, for every unitary $U\in\fM'$.
\item If $Z$ is strictly positive, then $Z$, $\log Z$, $Z\inv$ and $Z^s$ $(s\neq0)$ are simultaneously affiliated with $\fM$ or not, and $Z$ is affiliated with $\fM$ if and only if $Z^{\bi t}\in\fM$ for all $t\in\R$.
\end{enumerate}
\end{Lem}
\begin{proof} We include the proof in Appendix~\ref{App:unbdd}.\end{proof}

Finally, we recall the key result of \cite{DSSV} on sums of $q$-commuting positive operators. We use the quantum dilogarithm $g_b:\R_{>0}\to\C$ in the normalization of \cite{Ip7}:
\Eq{\label{gb}g_b(x):=\exp\left(\frac14\int_{\R+\bi0}\frac{x^{\frac{t}{\bi b}}}{\sinh(\pi bt)\sinh(\pi b\inv t)}\frac{dt}{t}\right),\tab x>0.}
It satisfies $|g_b(x)|=1$ for any $x>0$, so $g_b(C)\in\cB(\cH)$ is unitary for every strictly positive operator $C$ on $\cH$ by Theorem~\ref{thm:stone}. It also satisfies the inversion relation \cite{FG3, Ip7}
\Eq{\label{gbinv}g_b(x)\,g_b(x\inv)=c_b\,e^{\bi\a_b(\log x)^2},\tab x>0,}
for constants $c_b\in\C$ with $|c_b|=1$ and $\a_b\in\R$ depending only on $b$.
\begin{Def}\label{def:qcomm}
Two strictly positive operators $A,B$ on $\cH$ are \emph{$q$-commuting} if
\Eq{\label{qcomm}A^{\bi t}B^{\bi s}=e^{2\pi\bi b^2 st}B^{\bi s}A^{\bi t},\tab s,t\in\R.}
\end{Def}
Formally, \eqref{qcomm} is the relation $AB=q^{-2}BA$ of an arrow in Definition~\ref{quiver}, written in terms of the unitary groups.\footnote{In \cite[Def.~1.12]{DSSV}, $A$ and $B$ are called $\hh$-commuting with $\hh=b^2$.}

\begin{Def}\label{def:quot}
Let $A,B$ be strictly positive operators on $\cH$ such that $(A,B)$ is $q$-commuting. The \emph{Weyl normalized quotient} of $A$ by $B$ is the strictly positive operator $C$ on $\cH$ determined by
\Eq{\label{quot}C^{\bi t}:=e^{\pi\bi b^2t^2}A^{\bi t}B^{-\bi t},\tab t\in\R.}
\end{Def}
This is well defined: by \eqref{qcomm}, $B^{-\bi t}A^{\bi s}=e^{2\pi\bi b^2ts}A^{\bi s}B^{-\bi t}$, hence
\Eq{e^{\pi\bi b^2t^2}A^{\bi t}B^{-\bi t}\,e^{\pi\bi b^2s^2}A^{\bi s}B^{-\bi s}=e^{\pi\bi b^2(t+s)^2}A^{\bi(t+s)}B^{-\bi(t+s)},}
so \eqref{quot} is a strongly continuous one-parameter group of unitaries in $\cB(\cH)$. By Theorem~\ref{thm:stone} it is $e^{\bi tL}$ for a unique self-adjoint operator $L$ on $\cH$, and $C:=e^{L}$. For $A=\pi(X_{\mu+\nu})$, $B=\pi(X_\nu)$ with $(\mu,\nu)=1$ as in Lemma~\ref{lem:hpolar}, \eqref{weylrel} gives $C=\pi(X_\mu)$.

\begin{Thm}\label{thm:DSSV}\cite[Prop.~1.14, Rem.~1.15]{DSSV}, \cite{Rui}
Let $0<b<1$, and let $A,B$ be strictly positive operators on $\cH$ such that $(A,B)$ is $q$-commuting. Then the operator sum $A+B$ on its natural domain $\Dom A\cap\Dom B$ is strictly positive and self-adjoint. In particular no closure is needed, and $A+B$ coincides with the form sum of $A$ and $B$. Moreover, $A+B$ is unitarily equivalent to $B$ by the quantum dilogarithm:
\Eq{\label{eq:DSSV}
A+B=g_b(C)\,B\,g_b(C)^*,
}
where $C$ is the Weyl normalized quotient of $A$ by $B$ given in Definition~\ref{def:quot}.
\end{Thm}
If instead $(B,A)$ is $q$-commuting, the theorem applies with the roles of $A$ and $B$ exchanged. In particular, $A+B$ is again strictly positive and self-adjoint on $\Dom A\cap\Dom B$.
\begin{Rem}\label{rem:DSSVformal}
For monomials $u=X_\mu$, $v=X_\nu$ in a quantum torus algebra $\cX_q^\bQ$ with $(\mu,\nu)=1$ we have $uv=q^{-2}vu$ by \eqref{XlXm}, and $q\inv vu=X_{\mu+\nu}$. Hence formally
\Eq{g_b(X_\mu)\,X_\nu\,g_b(X_\mu)^*=X_\nu+X_{\mu+\nu},}
which is \eqref{eq:DSSV} with $A=X_{\mu+\nu}$, $B=X_\nu$ and $C=X_\mu$. By Lemma~\ref{lem:hpolar}, for a polarization $\pi$ of $\cX_q^\bQ$ the pair $(\pi(X_{\mu+\nu}),\pi(X_\nu))$ is $q$-commuting, as required in Theorem~\ref{thm:DSSV}.
\end{Rem}
\begin{Rem}
The assumption $0<b<1$ is essential. If \eqref{qcomm} holds with $b^2$ replaced by a real number of absolute value greater than $1$, the operator sum on $\Dom A\cap\Dom B$ is not essentially self-adjoint, and the \emph{form sum} is one of its self-adjoint extensions \cite[Rem.~1.15]{DSSV}.
\end{Rem}

%==============================================================
\subsection{Polarizations of quantum torus algebras}\label{sec:pre:polar}
Let $\cH=L^2(\R^M)$ and let $\cS(\R^M)$ be the Schwartz space. Let $u_j$ be multiplication by the $j$-th coordinate and $p_j=\frac{1}{2\pi\bi}\partial_{u_j}$, satisfying the Heisenberg relations
\Eq{[p_j, u_k]=\frac{\d_{jk}}{2\pi\bi }}
on $\cS(\R^M)$. For a real linear combination $\ell=\sum_j(\a_ju_j+\b_jp_j)$, the operator $\ell$ is essentially self-adjoint on $\cS(\R^M)$, and we denote its closure by the same symbol. We call $\ell$ a \emph{linear form}, and the unitaries $e^{\bi\ell}$ \emph{Weyl unitaries}.

For linear forms $\ell,\ell'$ with $[\ell,\ell']=\bi\s$ on $\cS(\R^M)$ for some $\s\in\R$, and $c,c'\in\R$, the corresponding unitaries in $\cB(\cH)$ satisfy the \emph{Weyl relations} \cite[Sec.~VIII.5]{RS}
\Eq{\label{weylrel}e^{\bi(\ell+c)}e^{\bi(\ell'+c')}=e^{-\bi\s}\,e^{\bi(\ell'+c')}e^{\bi(\ell+c)}.}

\begin{Lem}[Schr\"odinger irreducibility, see also {\cite[Prop.~14.7]{Hall}}]\label{lem:schr}
The von Neumann algebra generated by the Weyl unitaries $e^{2\pi\bi s u_j}$, $e^{2\pi\bi t p_j}$, $s,t\in\R$, $j=1,\dots,M$, is $\cB(\cH)$.
\end{Lem}

\begin{Def}\label{posrepX} A \emph{polarization} $\pi$ of the quantum torus algebra $\cX_q^\bQ$ on $\cH=L^2(\R^M)$ is an assignment
\Eq{
\pi(X_\mu)= e^{\pi b(2\ell_\mu+\h_\mu)},\tab \mu\in\L_\bQ,
}
where $\ell_\mu$ is a linear form, called the \emph{Weyl part}, and $\h_\mu\in\R$, called the \emph{central parameter}, both depending linearly on $\mu$, such that
\Eq{\label{LL}[\ell_\mu,\ell_\nu]=\frac{(\mu,\nu)}{2\pi\bi },\tab \mu,\nu\in\L_\bQ.}
\end{Def}
Each $2\ell_\mu+\h_\mu$ is self-adjoint, being the closure of a linear form plus a real constant, so by Theorem~\ref{thm:stone} each $\pi(X_\mu)$ is a strictly positive self-adjoint operator.
\begin{Def}
A polarization is \emph{irreducible} if every central monomial acts as multiplication by a scalar, i.e.\ its Weyl part is trivial. In this case $\pi(X_\mu)\in\R_{>0}$ for every $\mu\in\L_\bQ^0$ in the central sublattice, and we call the group homomorphism
\Eq{\chi_\pi:\L_\bQ^0\to\R_{>0},\tab \mu\mapsto\pi(X_\mu),}
the \emph{central character} of $\pi$.
\end{Def}

\begin{Nota}\label{ELnote}To simplify notation, we write
\Eq{\label{EL}
e(L):=e^{\pi b L}
}
for any linear combination $L$ of position and momentum operators and scalars as above, so that $\pi(X_\mu)=e(2\ell_\mu+\h_\mu)$. In particular, a central monomial $X_\mu$ of an irreducible polarization acts by $e(\h_\mu)$ for some central parameter $\h_\mu\in\R$.
\end{Nota}

\begin{Lem}\label{polaru} Assume the rank of $\bQ$ is $2M$. Then there exists an irreducible polarization $\pi_\l$ of $\cX_q^\bQ$ on $\cH=L^2(\R^M)$ parametrized by the central characters, i.e.\ the central parameters $\l$ of the independent central monomials. In this case the Weyl parts $\ell_{\vec{e}_i}$, $i\in Q$, span the space of all linear forms.
\end{Lem}
\begin{proof}
Extend $\mu\mapsto\ell_\mu$ linearly to $\L_\bQ\ox\R$. If $\ell_\mu=0$, then $(\mu,\nu)=0$ for all $\nu$ by \eqref{LL}, so $\mu\in\L_\bQ^0\ox\R$. Conversely, $\L_\bQ^0$ is spanned by the exponents of central monomials by Definition~\ref{def:central}, and their Weyl parts vanish since $\pi_\l$ is irreducible. Hence the kernel of $\mu\mapsto\ell_\mu$ on $\L_\bQ\ox\R$ is $\L_\bQ^0\ox\R$, its image has dimension $\rank(\bQ)=2M$, and this is the dimension of the space of linear forms.
\end{proof}
\begin{Rem}\label{Rem:Weil}Any polarization of $\cX_q^\bQ$ on $\cH$ with the same central character is unitarily equivalent to $\pi_\l$ by an $Sp(2M)$ action on the lattice $\L_\bQ$ (known as the \emph{Weil representation} \cite{GS}).
\end{Rem}
\begin{Lem}\label{lem:hpolar}
Let $\bQ$ be a cluster seed, $\pi$ a polarization of $\cX_q^\bQ$ on $\cH=L^2(\R^M)$, and $\mu,\nu\in\L_\bQ$. Then
\Eq{\pi(X_\mu)^{\bi t}\pi(X_\nu)^{\bi s}=e^{2\pi\bi b^2(\mu,\nu)st}\pi(X_\nu)^{\bi s}\pi(X_\mu)^{\bi t},\tab s,t\in\R.}
In particular, if $(\mu,\nu)=1$, then $\pi(X_\mu)$ and $\pi(X_\nu)$ are $q$-commuting.
\end{Lem}
\begin{proof}
By Theorem~\ref{thm:stone}, $\pi(X_\mu)^{\bi t}=e^{\bi\pi bt\h_\mu}e^{\bi\,2\pi bt\,\ell_\mu}$ and $\pi(X_\nu)^{\bi s}=e^{\bi\pi bs\h_\nu}e^{\bi\,2\pi bs\,\ell_\nu}$. By \eqref{LL},
$$[2\pi bt\,\ell_\mu,2\pi bs\,\ell_\nu]=(2\pi b)^2st\,\frac{(\mu,\nu)}{2\pi\bi}=\bi\,\big(-2\pi b^2(\mu,\nu)st\big),$$
so \eqref{weylrel} with $\s=-2\pi b^2(\mu,\nu)st$ gives the claim, the scalar phases being irrelevant.
\end{proof}
Hence Theorem~\ref{thm:DSSV} applies to every pair of monomials with $(\mu,\nu)=\pm1$.

\begin{Lem}\label{lem:gauss}\cite{FG3, Ip1}
Let $\cW\sub\cH$ be the span of the functions $P(\bu)e^{-\bu^T\bA\bu+\bb\cdot\bu}$, where $P$ is a polynomial in $\bu=(u_1,\dots,u_M)$, $\bA$ is an $M\x M$ complex symmetric matrix with positive definite real part, and $\bb\in\C^M$. Then $\cW$ is dense, $\cW\sub\Dom\pi(X_\mu)$ and $\pi(X_\mu)\cW\sub\cW$ for every $\mu\in\L_\bQ$, and $\cW$ is a core for each $\pi(X_\mu)$. On $\cW$ the operators $\pi(X_\mu)$ satisfy the relations \eqref{XlXm}, so that $\pi$ defines a representation on $\cW$ of the Laurent polynomials in $\cX_q^\bQ$ with coefficients regular at $q=e^{\pi\bi b^2}$, by evaluating the coefficients there. We call the elements of $\cW$ \emph{Gaussian functions}.
\end{Lem}

Finally, the monomial part of the quantum cluster mutation induces a change in polarization as follows.
\begin{Prop}\label{monopolar} Let $k\in Q\setminus Q_0$ and $\bQ':=\mu_k^q(\bQ)$. If $\pi$ is a polarization of $\cX_q^\bQ$, then
\Eq{\pi'(X_i'):=\case{\pi(X_k)\inv&\mbox{if $i=k$,}\\
\pi(X_i)&\mbox{if $i\neq k$ and $\e_{ki}\leq 0$,}\\
\pi(X_{\vec{e}_i+\e_{ki}\vec{e}_k})&\mbox{if $i\neq k$ and $\e_{ki}\geq 0$}
}}
gives a polarization of $\cX_q^{\bQ'}$.
\end{Prop}
The full quantum mutation $\mu_k^q$ given in \eqref{eq:qmut} is then realized on $\cH$ by the monomial change of polarization above, followed by conjugation with the unitary $g_b(\pi(X_k))\in\cB(\cH)$ \cite{FG3, Ka1}: formally,
\Eq{\label{mutconj}\pi\big(\mu_k^q(X_i')\big)=g_b(\pi(X_k))^*\,\pi'(X_i')\,g_b(\pi(X_k)),\tab i\in Q.}
Here the unitary $g_b(\pi(X_k))$ acts on the same Hilbert space $\cH$ on which both $\pi$ and $\pi'$ are defined. The monomial change of Proposition~\ref{monopolar} identifies $\L_{\bQ'}$ with $\L_\bQ$ and maps $\L_{\bQ'}^0$ onto $\L_\bQ^0$, so $\pi'$ is irreducible if $\pi$ is, with the same central character.
%==============================================================
\subsection{Positive representations and strong irreducibility}\label{sec:pre:pos}
The family of the standard \emph{positive representations} $\cP_\l$ of $\cU_q(\g_\R)$ is constructed in \cite{FI, Ip2}, where the Chevalley generators of the quantum group are represented by positive self-adjoint operators on the Hilbert space $L^2(\R^N)$, $N=l(w_0)$. The representations are parametrized by $\l\in\R_{\geq 0}^n$. In \cite{Ip7}, they are realized by the embedding of Theorem~\ref{thm:Ip7} and a polarization of $\cX_q^{\bD(\bi_0)}$.

\begin{Def} A polarization $\pi$ of $\cX_q^{\bD(\bi_0)}$ is \emph{group-like} if $\pi(K_iK_i')=1$ for all $i\in I$.
\end{Def}

\begin{Prop}\cite{Ip7}\label{prop:pilambda}
There exists an irreducible group-like polarization $\pi_\l$ of $\cX_q^{\bD(\bi_0)}$ on $L^2(\R^N)$ such that besides the Cartan monomials, there are $n$ additional independent central monomials (associated to the monodromy cycles) acting by $e(4\l_i)\in\R_{>0}$.
\end{Prop}
By the explicit expressions of $\cP_\l$ given in \cite{FI, Ip2}, the central parameters of $\pi_\l$ can be chosen as in Figure~\ref{fig-A6}, in such a way that the frozen variables on one side carry $-2\l_i$, while the variables along one half of the middle column carry $4\l_i$, following the convention of \cite{IM}. All the remaining variables have trivial central parameters.

\begin{Def}\label{def:posrepop}
For a polarization $\pi$ of $\cX_q^{\bD(\bi_0)}$ and a path $\bv=(v_1,\dots,v_S)$, we define the operator
\Eq{\label{piXpath}\pi(X(\bv)):=\sum_{k=1}^{S-1}\pi(X_{\vec{v}_k})\tab\mbox{on its natural domain}\tab\bigcap_{k=1}^{S-1}\Dom\pi(X_{\vec{v}_k}).}
The \emph{positive representation} $\cP_\l$ is the assignment of operators
\Eq{\pi_\l(\bg):=\pi_\l(X(\bv(\bg))),\tab \bg\in\{\be_i,\bf_i\}_{i\in I},}
with the paths $\bv(\bg)$ of \eqref{patheq},
together with the polarization of monomials
\Eq{
\pi_\l(\bK_i):=\pi_\l(K_i)\tab\mbox{ and }\tab\pi_\l(\bK_i'):=\pi_\l(K_i').}
\end{Def}

\begin{Prop}\label{prop:posrepsa}\cite{Ip2}
For every $\bg\in\{\be_i,\bf_i\}_{i\in I}$, the operator $\pi_\l(\bg)$ of Definition~\ref{def:posrepop} is strictly positive and self-adjoint on its natural domain. Moreover it is unitarily equivalent, by a product of quantum dilogarithms, to a single monomial operator $\pi'(X_\nu)$ in a mutated seed.
\end{Prop}
In the construction of \cite{Ip2}, the quantum mutations relating the basic quivers of different reduced expressions of $w_0$, which are mutation equivalent by Theorem~\ref{thm:Ip7}, reduce each generator to a single monomial, removing the terms $\pi_\l(X_{\vec{v}_k})$ of the telescopic sum one at a time. Each step is an instance of Theorem~\ref{thm:DSSV} for a pair of monomials which are $q$-commuting by Lemma~\ref{lem:hpolar}, and in terms of Lemma~\ref{lem:onestep} below, each such step is an instance of case (3). In particular, the generators of $\cP_\l$ act by the operator sums of their path monomials on the natural domain, with no closure or form sum required. The images $\iota(\be_i),\iota(\bf_i),\iota(\bK_i),\iota(\bK_i')$ satisfy the defining relations of $\fD_q(\g)$ in $\cX_q^{\bD(\bi_0)}$ by Theorem~\ref{thm:Ip7}, and $\pi_\l(K_iK_i')=1$ by Proposition~\ref{prop:pilambda}. Hence by Lemma~\ref{lem:gauss}, on the dense subspace $\cW$ the operators $\pi_\l(\be_i),\pi_\l(\bf_i),\pi_\l(\bK_i)$ satisfy the defining relations of $\cU_q(\g)$.

We now define the positive representations in any seed mutation equivalent to $\bD(\bi_0)$. The basic step is the following lemma, which is the operator version of \eqref{mutconj} for sums of cluster monomials.

\begin{Lem}\label{lem:onestep}
Let $\bQ'=\mu_k^q(\bQ)$, let $\pi$ be a polarization of $\cX_q^\bQ$ on $\cH$, let $\pi'$ be the polarization of $\cX_q^{\bQ'}$ given by Proposition~\ref{monopolar}, and let $G:=g_b(\pi(X_k))$. Let $F=\sum_s F_s\in\cX_q^\bQ$ and $Z=\sum_s Z_s\in\cX_q^{\bQ'}$ with $\mu_k^q(Z_s)=F_s$, where for each $s$ one of the following holds:
\begin{enumerate}
\item $F_s$ and $Z_s$ are single cluster monomials;
\item $F_s$ is a single cluster monomial and $Z_s$ is a sum of two cluster monomials;
\item $F_s$ is a sum of two cluster monomials and $Z_s$ is a single cluster monomial.
\end{enumerate}
Then
\Eq{\label{onestep}G\,\pi(F)\,G^*=\pi'(Z),}
where $\pi(F)$ and $\pi'(Z)$ denote the operator sums of their cluster monomials on their natural domains.
\end{Lem}
The proof is a rephrasing of \cite{DSSV} and is given in Appendix~\ref{App:unbdd}.

Now fix a seed $\bQ_0$, a sequence $(k_1,\dots,k_r)$ of mutable vertices, and the seeds
\Eq{\bQ_t:=\mu_{k_t}^q(\bQ_{t-1}),\tab t=1,\dots,r,}
and write $\bQ:=\bQ_r$. Composing the quantum cluster mutations \eqref{eq:qmut} gives an isomorphism of skew fields
\Eq{\mu_\bQ^q:=\mu_{k_1}^q\circ\cdots\circ\mu_{k_r}^q:\bT_q^{\bQ}\to\bT_q^{\bQ_0}.}
For any $\S\in\bT_q^{\bQ_0}$ we write $\S_t:=(\mu_{k_1}^q\circ\cdots\circ\mu_{k_t}^q)\inv(\S)\in\bT_q^{\bQ_t}$, so that $\S_0=\S$.

\begin{Def}\label{adapted}
Let $\S\in\cX_q^{\bQ_0}$ be such that for every $t=0,\dots,r$, $\S_t$ is a sum of distinct cluster monomials of $\cX_q^{\bQ_t}$. We say that $\S$ is \emph{adapted} to the sequence $(k_1,\dots,k_r)$ if for every $t=1,\dots,r$ there are decompositions $\S_{t-1}=\sum_s F_s$ and $\S_t=\sum_s Z_s$ into sums of their terms, with $\mu^q_{k_t}(Z_s)=F_s$, such that each pair $(F_s,Z_s)$ satisfies one of the cases of Lemma~\ref{lem:onestep}.
\end{Def}
Every cluster monomial of $\cX_q^{\bQ_0}$ whose images $\S_t$ are cluster monomials is adapted, by case (1). Directly from the definition, if $\S$ is adapted to $(k_1,\dots,k_r)$ and $\S_r\in\cX_q^{\bQ_r}$ is adapted to a sequence $(k_{r+1},\dots,k_{r'})$ starting from $\bQ_r$, then $\S$ is adapted to the concatenation $(k_1,\dots,k_{r'})$.

For telescopic sums, adaptedness can be checked by counting terms. Recall from Notation~\ref{path} that a path may visit a vertex more than once and its arrows may be multiple. Since the quiver has no self-loops, consecutive vertices $v_j\neq v_{j+1}$ are distinct.

\begin{Lem}\label{lem:pathadapt}
Let $\bQ'=\mu_k^q(\bQ)$, and let $F\in\cX_q^\bQ$ and $Z\in\cX_q^{\bQ'}$ with $\mu_k^q(Z)=F$. Assume that each of $F$ and $Z$ is either a cluster monomial or a telescopic sum along a path. Then $F$ and $Z$ satisfy the hypothesis of Lemma~\ref{lem:onestep}.
\end{Lem}
\begin{proof}
Group the terms of $F$ and of $Z$ according to the cosets $\mu+\Z\vec{e}_k$ of their exponents. Two terms $X_{\vec{v}_s}$ and $X_{\vec{v}_{s'}}$, $s<s'$, of a telescopic sum lie in the same coset only if $\vec{e}_{v_{s+1}}+\cdots+\vec{e}_{v_{s'}}\in\Z\vec{e}_k$. Since the left-hand side is a sum of basis vectors, this forces $v_{s+1}=\cdots=v_{s'}=k$, and since consecutive vertices are distinct, $s'=s+1$. Hence each coset contains at most two terms, of the form $X_\mu$ or $X_\mu+X_{\mu+\vec{e}_k}$. By \eqref{eq:qmut}, $\mu_k^q$ maps cosets to cosets, so $\mu_k^q(Z_L)=F_L$ for the corresponding groups $Z_L$ and $F_L$.

Fix such a pair. By \eqref{eq:qmut}, up to a monomial factor, $F_L$ is the product of the Weyl ordered polynomial $Z_L$ in $X_k\inv$, of degree at most $1$, with $\prod_{r=1}^{m}(1+q^{2r-1}X_k)^{\pm1}$, where $m=|(\vec{e}_k,\mu)|$ for any exponent $\mu$ of $F_L$. If the sign is $+$, all polynomials involved have positive coefficients and no gaps in degree, so $F_L$ has $m+1+\deg Z_L$ terms. Since $F_L$ has at most two terms, either $m=0$, which is case (1) for each term, or $m=1$ and $Z_L$ is a single monomial, which is case (3). If the sign is $-$, the same argument applied to $Z_L$ in terms of $F_L$ gives $m=0$, or $m=1$ and $F_L$ a single monomial, which is case (2).
\end{proof}
The proof only uses the cosets of the exponents, so it applies equally to the terms of a telescopic sum lying in cosets which contain no other terms of $F$ or $Z$. Arrow multiplicities play no role: a pairing $|(\vec{e}_k,\mu)|\geq2$ is excluded by counting terms, and in cases (2) and (3) the two monomials differ by $\vec{e}_k$, hence are $q$-commuting by Lemma~\ref{lem:hpolar}.

We now specialize to $\bQ_0:=\bD(\bi_0)$, where the positive representations are defined, and let $\iota^{\bQ_t}:=(\mu_{k_1}^q\circ\cdots\circ\mu_{k_t}^q)\inv\circ\iota$, so that $\iota^{\bQ_0}=\iota$. By Theorem~\ref{thm:Ip7}, $\iota^{\bQ_t}(\bg)\in\cX_q^{\bQ_t}$ is a polynomial in the quantum cluster variables for every $\bg\in\{\be_i,\bf_i,\bK_i,\bK_i'\}_{i\in I}$. We say that $\bg\in\fD_q(\g)$ is \emph{adapted} to $(k_1,\dots,k_r)$ if $\iota(\bg)\in\cX_q^{\bD(\bi_0)}$ is adapted to the same sequence in the sense of Definition~\ref{adapted}. In particular every $\bK_i,\bK_i'$ is adapted to every sequence, since its images remain cluster monomials \cite{IYe}.

Starting from $\pi_\l^{\bQ_0}:=\pi_\l$ of Proposition~\ref{prop:pilambda}, let $\pi_\l^{\bQ_t}:=(\pi_\l^{\bQ_{t-1}})'$ be the polarization of $\cX_q^{\bQ_t}$ on $\cH=L^2(\R^N)$ given by Proposition~\ref{monopolar}, and define the unitaries
\Eq{\label{UQ}G_t:=g_b\big(\pi_\l^{\bQ_{t-1}}(X_{k_t})\big),\tab U_\bQ:=G_r\cdots G_1\in\cB(\cH).}
Each $\pi_\l^{\bQ_t}$ is an irreducible group-like polarization with the same central character as $\pi_\l$.

\begin{Def}\label{def:posrepQ}
The \emph{positive representation $\cP_\l$ in the seed $\bQ$} is the assignment
\Eq{\pi_\l^\bQ(\bg):=U_\bQ\,\pi_\l(\bg)\,U_\bQ^*,\tab \bg\in\{\be_i,\bf_i,\bK_i,\bK_i'\}_{i\in I}.}
More generally, for any sum of cluster monomials $\S\in\cX_q^{\bD(\bi_0)}$, we put $\pi_\l^\bQ(\S_r):=U_\bQ\,\pi_\l(\S)\,U_\bQ^*$, where $\pi_\l(\S)$ is the operator sum of its cluster monomials on its natural domain.
\end{Def}
By construction $\pi_\l^\bQ(\bg)$ is strictly positive and self-adjoint, with $\Dom\pi_\l^\bQ(\bg)=U_\bQ\Dom\pi_\l(\bg)$, and $\pi_\l^\bQ$ is unitarily equivalent to $\pi_\l$.

\begin{Cor}\label{cor:posrepQ}
Let $\S\in\cX_q^{\bD(\bi_0)}$ be adapted to $(k_1,\dots,k_r)$, and write $\S_r=\sum_{s}X_{\nu_s}$ with cluster monomials $X_{\nu_s}$ of $\cX_q^\bQ$. Then
\Eq{\label{posrepQ}\pi_\l^\bQ(\S_r)=\sum_s\pi_\l^\bQ(X_{\nu_s})\tab\mbox{on its natural domain}\tab\bigcap_s\Dom\pi_\l^\bQ(X_{\nu_s}).}
In particular $\cW\sub\Dom\pi_\l^\bQ(\S_r)$, $\pi_\l^\bQ(\S_r)\cW\sub\cW$, and $\pi_\l^\bQ(\S_r)|_\cW$ is the action of $\S_r$ in the representation of $\cX_q^\bQ$ on $\cW$ given by Lemma~\ref{lem:gauss}. This applies to $\S=\iota(\bg)$ for every adapted $\bg\in\{\be_i,\bf_i,\bK_i,\bK_i'\}_{i\in I}$, with $\S_r=\iota^\bQ(\bg)$, so that $\pi_\l^\bQ(\bg)=\sum_s\pi_\l^\bQ(X_{\nu_s})$.
\end{Cor}
\begin{proof}
The base case $t=0$ follows from the definition of $\pi_\l(\S)$ as an operator sum. Applying Lemma~\ref{lem:onestep} with $G=G_t$ for any $t=1,\dots,r$ gives \eqref{posrepQ}. By Lemma~\ref{lem:gauss}, $\cW$ lies in the domain of every monomial operator and is invariant under it, hence the remaining statements follow.
\end{proof}

\begin{Rem}
Since the generalized Casimirs of Section~\ref{sec:pre:cas} involve only fractional powers of the Cartan generators, their actions in the positive representations are well defined. They act on $\cP_\l$ as multiplication by positive scalars \cite{Ip5}, with $\pi_\l(\bC_k)\geq\dim V_k$, due to the choice of the element $u$ in \eqref{ueq} compatible with the modular double.
\end{Rem}

\begin{Def}\label{def:strongirr}
Let $\fM_\l$ be the von Neumann algebra generated by the unitaries
\Eq{\pi_\l(\bg)^{\bi t},\tab \bg\in\{\be_i,\bf_i,\bK_i\}_{i\in I},\ t\in\R.}
The positive representation $\cP_\l$ is \emph{strongly irreducible} if $\fM_\l'=\C\cdot1$, i.e.\ every bounded operator strongly commuting with all $\pi_\l(\be_i),\pi_\l(\bf_i),\pi_\l(\bK_i)$ is a scalar.
\end{Def}

\begin{Prop}\label{prop:criterion}
If the position and momentum operators $u_j$ and $p_j$, $j=1,\dots,N$, are affiliated with $\fM_\l$, then $\cP_\l$ is strongly irreducible.
\end{Prop}
\begin{proof}
By Definition~\ref{def:affil}, the Weyl unitaries $e^{\bi t u_j}, e^{\bi t p_j}$ lie in $\fM_\l$, so $\fM_\l=\cB(\cH)$ by Lemma~\ref{lem:schr}, hence $\fM_\l'=\C\cdot1$.
\end{proof}
%==============================================================
\section{The symmetric seed}\label{sec:symseed}
Our algebraic strategy works in the quiver $\bQ_{sym}$ of Schrader--Shapiro's \emph{symmetric seed} for type $A_n$ \cite{SS2} (up to a change of coordinates). The quiver can be obtained by a sequence of mutations from the standard seed $\bD(\bi_0)$, in which the Drinfeld double initially embeds. The quiver of type $A_6$ is shown in Figure~\ref{fig-sym}.

In this section, we review the mutation sequence from $\bD(\bi_0)$ to $\bQ_{sym}$, and the corresponding embedding of $\fD_q(\g)$ into $\cX_q^{\bQ_{sym}}$, and we set up the indexing conventions for the next section.

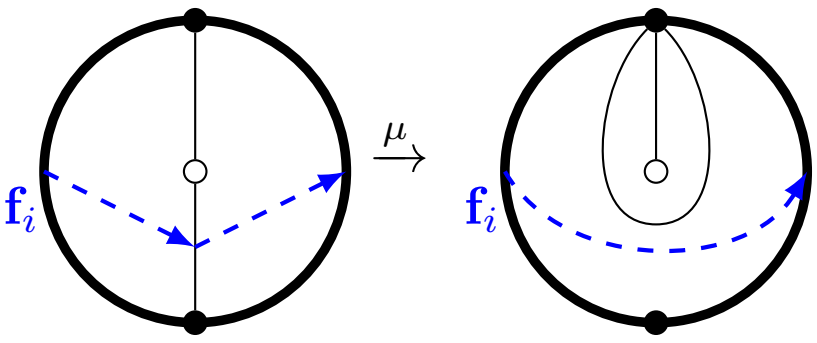
\begin{figure}[H]
\centering
\begin{tikzpicture}[baseline=(a),x=0.5cm,y=0.5cm]
\draw [vthick] (0,0) circle (2);
\node (a) at (0,0) [draw, circle, minimum size=0.2, inner sep=1.5]{};
\node (b) at (0,2) [draw, circle, minimum size=0.2, inner sep=1.5, fill=black]{};
\node (c) at (0,-2) [draw, circle, minimum size=0.2, inner sep=1.5, fill=black]{};
\path (a) edge[-, thin] (b);
\path (a) edge[-, thin] (c);
\node at (-2.3,-0.5)[blue]{$\bf_i$};
\draw[->,dashed,blue, thick] (-2,0)--(0,-1);
\draw[->,dashed,blue, thick] (0,-1)--(2,0);
\end{tikzpicture}
$\xto{\mu}$
\begin{tikzpicture}[baseline=(a),x=0.5cm,y=0.5cm]
\draw [vthick] (0,0) circle (2);
\node (a) at (0,0) [draw, circle, minimum size=0.2, inner sep=1.5]{};
\node (b) at (0,2) [draw, circle, minimum size=0.2, inner sep=1.5, fill=black]{};
\node (c) at (0,-2) [draw, circle, minimum size=0.2, inner sep=1.5, fill=black]{};
\path (a) edge[-, thin] (b);
\node at (-2.3,-0.5)[blue]{$\bf_i$};
\draw [thin](b) to [out=225, in=180](0,-0.7) to [out=0,in=-45](b);
\path (-2,0)edge[->, dashed,blue, thick, bend right=60](2,0);
\end{tikzpicture}
\caption{\label{pic-selffold} Flip of a diagonal to create a self-folded triangle, with the path of $\bf_i$ shown heuristically.}
\end{figure}

The mutation sequence from $\bD(\bi_0)$ to $\bQ_{sym}$ consists of two parts. The first part is well known, from $\bD(\bi_0)$ to the self-folded seed $\bQ_{sf}$ corresponding to the change of diagonal creating a self-folded triangle (see Figure~\ref{pic-selffold}). The second part, from $\bQ_{sf}$ to $\bQ_{sym}$, is described explicitly in \cite{SS2} as a sequence of waves, and results in $n+1$ symmetric vertices within the quiver.

Before we explain the mutation and quantum group embedding, we describe a technical aspect needed for the functional analytic part of the proof of strong irreducibility, which requires that the generators be \emph{adapted} to the mutation sequence, in the sense of Definition~\ref{adapted}.

Consider the telescopic sums (Notation~\ref{path}) of the quantum group generators. A mutation at a vertex $d$ along our mutation sequence may replace two consecutive terms $X_\mu+X_{\mu+\vec{e}_c}$ of a telescopic sum by
\Eq{\label{block}X_\mu+X_{\mu+\vec{e}_c}+X_{\mu+\vec{e}_d}+X_{\mu+\vec{e}_c+\vec{e}_d},}
and a later mutation at $c$ may merge $\{X_\mu,X_{\mu+\vec{e}_c}\}$ and $\{X_{\mu+\vec{e}_d},X_{\mu+\vec{e}_c+\vec{e}_d}\}$. The result is again a telescopic sum, in which the step $\vec{e}_c$ of the path is replaced by $\vec{e}_d$. We call \eqref{block} a \emph{split block}, and say that it is created at $d$ and merged at $c$. For brevity, we speak of a split block of $\be_i$ when it occurs in $\iota^{\bQ}(\be_i)$.
\subsection{From $\bD(\bi_0)$ to $\bQ_{sf}$}
\begin{figure}[H]
\centering
\begin{tikzpicture}[scale=0.7, every node/.style={inner sep=0, minimum size=0.2cm, thick}, x=1cm, y=1.3cm]
\node (54) at (7,12)  [draw, circle, minimum size=0.32cm, label={[xshift=0em, yshift=0em]  \tiny $4\l_6$}]{\tiny 54};
\node (7) at (6,11) [draw, circle, minimum size=0.32cm]{\tiny 7};
\node (53) at (8,11) [draw, circle, minimum size=0.32cm, label={[xshift=0em, yshift=0em] \tiny $4\l_5$}]{\tiny 53};
\node (6) at (5,10) [draw, circle]{};
\node (8) at (7,10) [draw, circle]{};
\node (52) at (9,10) [draw, circle, minimum size=0.32cm, label={[xshift=0em, yshift=0em] \tiny $4\l_4$}]{\tiny 52};
\node (5) at (4,9) [draw, circle]{};
\node (19) at (6,9) [draw, circle]{};
\node (9) at (8,9) [draw, circle]{};
\node (51) at (10,9) [draw, circle, minimum size=0.32cm, label={[xshift=0em, yshift=0em] \tiny $4\l_3$}]{\tiny 51};
\node (4) at (3,8) [draw, circle]{};
\node (18) at (5,8) [draw, circle]{};
\node (20) at (7,8) [draw, circle]{};
\node (10) at (9,8) [draw, circle]{};
\node (50) at (11,8) [draw, circle, minimum size=0.32cm, label={[xshift=0em, yshift=0em] \tiny $4\l_2$}]{\tiny 50};
\node (3) at (2,7) [draw, circle]{};
\node (17) at (4,7) [draw, circle]{};
\node (29) at (6,7) [draw, circle]{};
\node (21) at (8,7) [draw, circle]{};
\node (11) at (10,7) [draw, circle]{};
\node (49) at (12,7) [draw, circle, minimum size=0.32cm, label={[xshift=0em, yshift=0em] \tiny $4\l_1$}]{\tiny 49};
\node (2) at (1,6) [draw, circle]{};
\node (16) at (3,6) [draw, circle]{};
\node (28) at (5,6) [draw, circle]{};
\node (30) at (7,6) [draw, circle]{};
\node (22) at (9,6) [draw, circle]{};
\node (12) at (11,6) [draw, circle]{};
\node (1) at (0,5) [draw]{};
\node (15) at (2,5) [draw, circle]{};
\node (27) at (4,5) [draw, circle]{};
\node (37) at (6,5) [draw, circle]{};
\node (31) at (8,5) [draw, circle]{};
\node (23) at (10,5) [draw, circle]{};
\node (13) at (12,5) [draw, label={[xshift=1.3em, yshift=-0.7em] \tiny $-2\l_1$}]{};
\node (14) at (1,4) [draw]{};
\node (26) at (3,4) [draw, circle]{};
\node (36) at (5,4) [draw, circle]{};
\node (38) at (7,4) [draw, circle]{};
\node (32) at (9,4) [draw, circle]{};
\node (24) at (11,4) [draw, label={[xshift=1.3em, yshift=-0.7em] \tiny $-2\l_2$}]{};
\node (25) at (2,3) [draw]{};
\node (35) at (4,3) [draw, circle]{};
\node (43) at (6,3) [draw, circle]{};
\node (39) at (8,3) [draw, circle]{};
\node (33) at (10,3) [draw, label={[xshift=1.3em, yshift=-0.7em] \tiny $-2\l_3$}]{};
\node (34) at (3,2) [draw]{};
\node (42) at (5,2) [draw, circle]{};
\node (44) at (7,2) [draw, circle]{};
\node (40) at (9,2) [draw, label={[xshift=1.3em, yshift=-0.7em] \tiny $-2\l_4$}]{};
\node (41) at (4,1) [draw]{};
\node (47) at (6,1) [draw, circle]{};
\node (45) at (8,1) [draw, label={[xshift=1.3em, yshift=-0.7em] \tiny $-2\l_5$}]{};
\node (46) at (5,0) [draw]{};
\node (48) at (7,0) [draw, label={[xshift=1.3em, yshift=-0.7em] \tiny $-2\l_6$}]{};
\drawpath{48,47,45,44,40,39,33,32,24,23,13,12,23,22,31,23,32,31,30,37,31,38,32,39,38,37,28,27,37,36,38,43,39,44,43,36,27,16,15,27,26,36,35,43,42,44,47,42,35,26,15,2,1,15,14,26,25,35,34,42,41,47,46}{black!45}
\drawpath{49,11,50,10,51,9,52,8,53,6,7,8,9,10,11,12,49,2,3,4,5,6,19,8,6}{black!45}
\drawpath{50,3,16,17,18,19,20,9,19,5,18,29,20,21,10,20,18,4,17,28,29,30,21,22,11,21,29,17,3}{black!45}
\drawpath{51,4}{black!45}
\drawpath{52,5}{black!45}
\drawpath{54,8}{esix}
\drawpath{46,41,34,25,14,1}{dashed, black!45}
\drawpath{13,24,33,40,45,48}{dashed, black!45}
\drawpath{3,49}{bend left=10, black!45}
\drawpath{4,50}{bend left=10, black!45}
\drawpath{5,51}{bend left=10, black!45}
\drawpath{6,52}{bend left=10, black!45}
\drawpath{6,54}{bend left, esix}
\drawpath{46,48}{blue}
\drawpath{41,47,45}{blue}
\drawpath{34,42,44,40}{blue}
\drawpath{25,35,43,39,33}{blue}
\drawpath{14,26,36,38,32,24}{blue}
\drawpath{1,15,27,37,31,23,13}{blue}
\drawpath{13, 12,49,2,1}{eone}
\drawpath{24,23,22,11,50,3,16,15,14}{etwo}
\drawpath{33,32,31,30,21,10,51,4,17,28,27,26,25}{ethree}
\drawpath{40,39,38,37,28,29,20,9,52,5,18,29,30,37,36,35,34}{efour}
\drawpath{45,44,43,36,27,16,17,18,19,8,53,6,19,20,21,22,31,38,43,42,41}{efive}
\drawpath{48,47,42,35,26,15,2,3,4,5,6,7,8,9,10,11,12,23,32,39,44,47,46}{esix}
\end{tikzpicture}
\caption{The quiver $\bQ_{sf}$ in type $A_6$. The paths of $\bf_i$ are drawn in blue in the bottom half, and the paths of $\be_1,\dots,\be_6$ in red, orange, yellow, green, cyan and violet respectively. The path of $\be_6$ splits at vertices $7$ and $54$. The remaining indices are not important anymore and are not shown.\label{fig-sf}}
\end{figure}
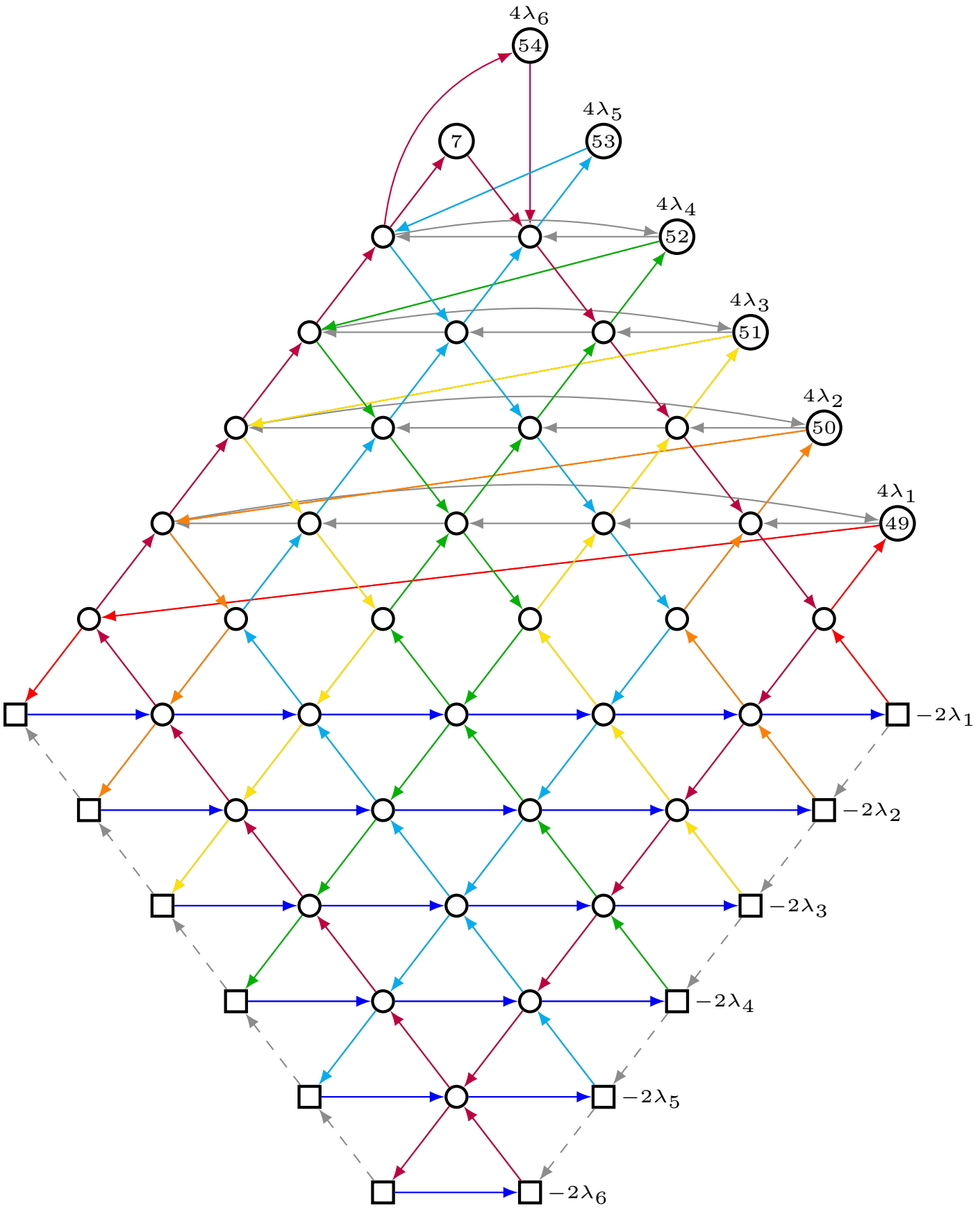

The mutation sequence is given by the flipping mutation sequence of \cite[Prop.~10.1]{FG1} (see also \cite{SS1}). The mutation sequence consists of $n$ stages. The $s$-th stage is a concatenation
\Eq{\vec{S}_s=\vec{S}_{s,1}\,\vec{S}_{s,2}\cdots\vec{S}_{s,n+1-s},\tab s=1,\dots,n,}
of $n+1-s$ mutation sequences $\vec{S}_{s,m}$, each consisting of $s$ vertices. The mutations within each stage commute with each other \cite[Lem.~10.1]{FG1}, but the order within each $\vec{S}_{s,m}$ is the one which makes the splitting of the generators transparent, see Proposition~\ref{prop:splitting1}. If we rearrange the quiver to match the standard $n$-triangulation, then the sequences $\{\vec{S}_{s,m}\}_{m=1}^{n+1-s}$ form the rows of a rectangle of size $(n+1-s)\x s$. The resulting quiver $\bQ_{sf}$ is illustrated in Figure~\ref{fig-sf} for type $A_6$.

\begin{Ex}
For $n=6$, with the labeling of the vertices of $\bD(\bi_0)$ in Figure~\ref{fig-A6}, the first part of the mutation sequence, from $\bD(\bi_0)$ to $\bQ_{sf}$, is given by
\Eq{
&(7)\,(19)\,(29)\,(37)\,(43)\,(47),\nonumber\\
&(6,8)\,(18,20)\,(28,30)\,(36,38)\,(42,44),\nonumber\\
&(5,19,9)\,(17,29,21)\,(27,37,31)\,(35,43,39),\\
&(4,18,20,10)\,(16,28,30,22)\,(26,36,38,32),\nonumber\\
&(3,17,29,21,11)\,(15,27,37,31,23),\nonumber\\
&(2,16,28,30,22,12).\nonumber
}
\end{Ex}

We now describe the expressions of the generators along this sequence of mutations.

By \cite{IYe}, each $\iota^{\bQ}(\bK_i)$ remains a monomial in every seed $\bQ$ mutation equivalent to $\bD(\bi_0)$. By direct computation with the explicit mutation sequence, where the pattern is uniform in $n$, we obtain the following description.
\begin{Prop}\label{prop:splitting1}
Along the mutation sequence from $\bD(\bi_0)$ to $\bQ_{sf}$, let $\bQ_t$ denote the intermediate quivers. Then
\begin{itemize}
\item Each $\iota^{\bQ_t}(\bf_i)$, $i=1,\dots,n$, as well as $\iota^{\bQ_t}(\be_1)$, is a telescopic sum along a path.
\item Each $\iota^{\bQ_t}(\be_i)$, $i=2,\dots,n$, is a telescopic sum along a path, except for split blocks \eqref{block} created and merged as follows. Let $j=n+1-i$. At the $s$-th stage where $s\geq j+1$, a split block of $\be_i$ is created at the $j$-th and merged at the $(j+1)$-th vertices of $\vec{S}_{s,m}$ for each $m=1,\dots,n+1-s$.
\end{itemize}
In addition, the mutation at the only vertex $d$ of $\vec{S}_{1,1}$ creates a split block of $\be_n$ with the other vertex $c$ being the vertex of $\bD(\bi_0)$ with central parameter $4\l_n$. This block is not merged, and its four terms are fixed by the remaining mutations.
\end{Prop}
\begin{Ex}
For instance, for $n=6$ and $i=5$, so $j=2$, the split blocks of $\be_5$ are created at the second vertices $19,29,37,43$ of the sequences of the third stage and merged at the third vertices $9,21,31,39$, then similarly in the fourth stage and so on. For $i=6$, the additional split block is created at $d=7$, with $c=54$.
\end{Ex}
The resulting embedding of the generators of the Drinfeld double into the quantum torus algebra of $\bQ_{sf}$ is shown in colors in Figure~\ref{fig-sf}. The monomials describing $\iota^{\bQ_{sf}}(\bK_i)$ and $\iota^{\bQ_{sf}}(\bK_i')$ follow the same rule as in \eqref{patheq}. Note that the path of $\iota^{\bQ_{sf}}(\be_n)$ splits at the pair of symmetric vertices $7,54$, which appear together in the monomial $\iota^{\bQ_{sf}}(\bK_n)$.

\subsection{From $\bQ_{sf}$ to $\bQ_{sym}$}\label{sec:Qsfsym}

The second part of our mutation sequence, from the self-folded seed $\bQ_{sf}$ to the symmetric seed $\bQ_{sym}$, begins with the preliminary wave, which mutates at $u_1,\dots,u_{n-1}$ in this order. Here $u_1,\dots,u_{n-1}$ are the original vertices of $\bD(\bi_0)$ lying on the edge which glues the two triangles of the punctured disk, with central parameters $4\l_1,\dots,4\l_{n-1}$. For example, when $n=6$, these are the vertices $(49,50,51,52,53)$ on the upper-right outer edge in Figure~\ref{fig-sf}.

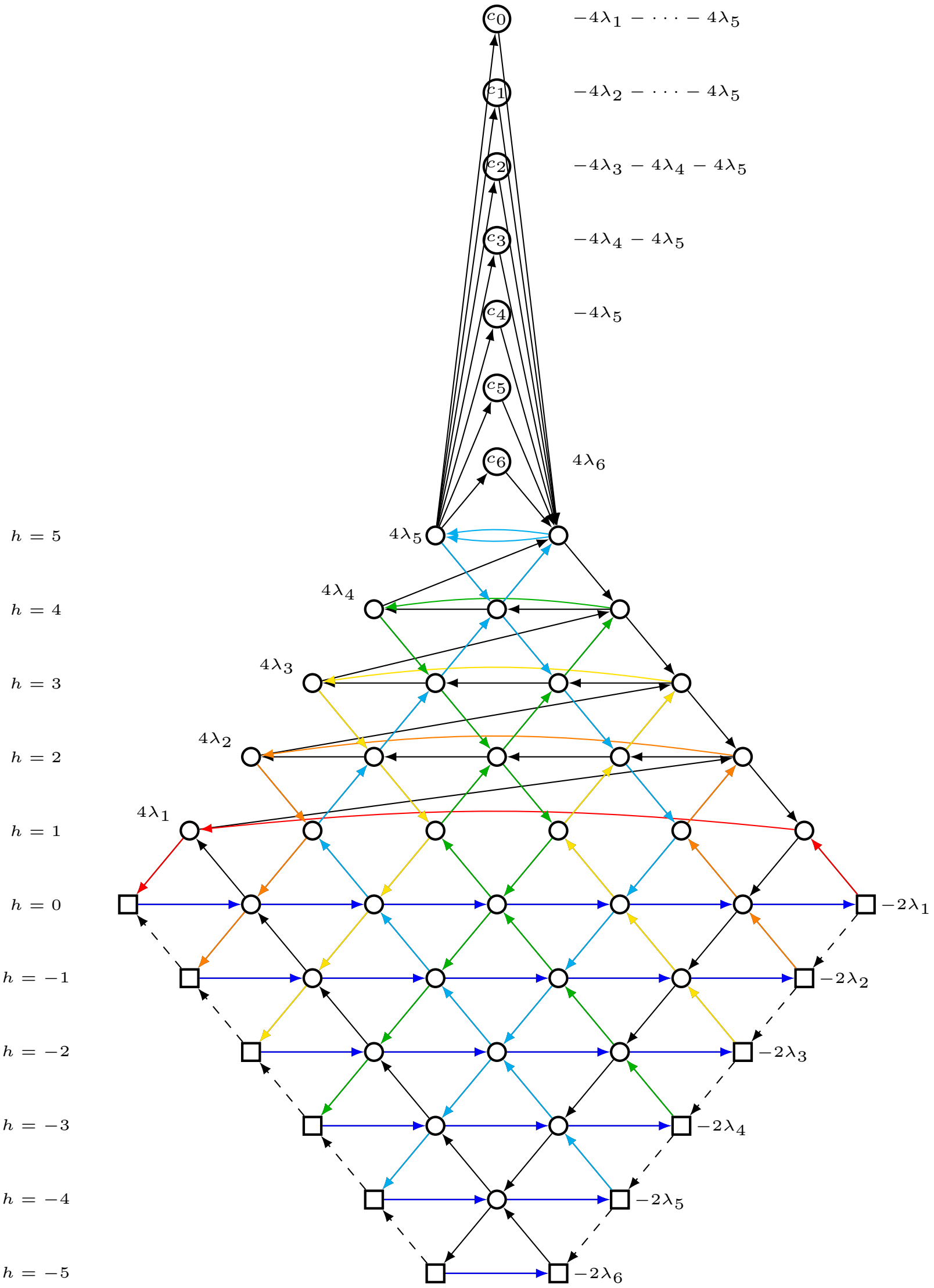
\begin{figure}[htb!]
\centering
\begin{tikzpicture}[scale=0.7, every node/.style={inner sep=0, minimum size=0.2cm, thick}, x=1cm, y=1.2cm]
\node (5) at (6,17) [draw, circle, minimum size=0.3cm]{\tiny $c_0$};
\node (52) at (6,16) [draw, circle, minimum size=0.3cm]{\tiny $c_1$};
\node (8) at (6,15) [draw, circle, minimum size=0.3cm]{\tiny $c_2$};
\node (6) at (6,14) [draw, circle, minimum size=0.3cm]{\tiny $c_3$};
\node (53) at (6,13) [draw, circle, minimum size=0.3cm]{\tiny $c_4$};
\node (7) at (6,12) [draw, circle, minimum size=0.3cm]{\tiny $c_5$};
\node (54) at (6,11) [draw, circle, minimum size=0.3cm]{\tiny $c_6$};
\node (19) at (5,10) [draw, circle, label={[xshift=0em, yshift=0em]left: \tiny $4\l_5$}]{};
\node (9) at (7,10) [draw, circle]{};
\node (51) at (4,9) [draw, circle, label={[xshift=-0.3em, yshift=0em]above left: \tiny $4\l_4$}]{};
\node (4) at (6,9) [draw, circle]{};
\node (18) at (8,9) [draw, circle]{};
\node (20) at (3,8) [draw, circle, label={[xshift=-0.3em, yshift=0em]above left: \tiny $4\l_3$}]{};
\node (10) at (5,8) [draw, circle]{};
\node (50) at (7,8) [draw, circle]{};
\node (3) at (9,8) [draw, circle]{};
\node (17) at (2,7) [draw, circle, label={[xshift=-0.3em, yshift=0em]above left: \tiny $4\l_2$}]{};
\node (29) at (4,7) [draw, circle]{};
\node (21) at (6,7) [draw, circle]{};
\node (11) at (8,7) [draw, circle]{};
\node (49) at (10,7) [draw, circle]{};
\node (2) at (1,6) [draw, circle, label={[xshift=-0.3em, yshift=0em]above left: \tiny $4\l_1$}]{};
\node (16) at (3,6) [draw, circle]{};
\node (28) at (5,6) [draw, circle]{};
\node (30) at (7,6) [draw, circle]{};
\node (22) at (9,6) [draw, circle]{};
\node (12) at (11,6) [draw, circle]{};
\node (1) at (0,5) [draw]{};
\node (15) at (2,5) [draw, circle]{};
\node (27) at (4,5) [draw, circle]{};
\node (37) at (6,5) [draw, circle]{};
\node (31) at (8,5) [draw, circle]{};
\node (23) at (10,5) [draw, circle]{};
\node (13) at (12,5) [draw, label={[xshift=1.3em, yshift=-0.7em] \tiny $-2\l_1$}]{};
\node (14) at (1,4) [draw]{};
\node (26) at (3,4) [draw, circle]{};
\node (36) at (5,4) [draw, circle]{};
\node (38) at (7,4) [draw, circle]{};
\node (32) at (9,4) [draw, circle]{};
\node (24) at (11,4) [draw, label={[xshift=1.3em, yshift=-0.7em] \tiny $-2\l_2$}]{};
\node (25) at (2,3) [draw]{};
\node (35) at (4,3) [draw, circle]{};
\node (43) at (6,3) [draw, circle]{};
\node (39) at (8,3) [draw, circle]{};
\node (33) at (10,3) [draw, label={[xshift=1.3em, yshift=-0.7em] \tiny $-2\l_3$}]{};
\node (34) at (3,2) [draw]{};
\node (42) at (5,2) [draw, circle]{};
\node (44) at (7,2) [draw, circle]{};
\node (40) at (9,2) [draw, label={[xshift=1.3em, yshift=-0.7em] \tiny $-2\l_4$}]{};
\node (41) at (4,1) [draw]{};
\node (47) at (6,1) [draw, circle]{};
\node (45) at (8,1) [draw, label={[xshift=1.3em, yshift=-0.7em] \tiny $-2\l_5$}]{};
\node (46) at (5,0) [draw]{};
\node (48) at (7,0) [draw, label={[xshift=1.3em, yshift=-0.7em] \tiny $-2\l_6$}]{};
\node at (-1.5,0) {\tiny $h=-5$};
\node at (-1.5,1) {\tiny $h=-4$};
\node at (-1.5,2) {\tiny $h=-3$};
\node at (-1.5,3) {\tiny $h=-2$};
\node at (-1.5,4) {\tiny $h=-1$};
\node at (-1.5,5) {\tiny $h=0$};
\node at (-1.5,6) {\tiny $h=1$};
\node at (-1.5,7) {\tiny $h=2$};
\node at (-1.5,8) {\tiny $h=3$};
\node at (-1.5,9) {\tiny $h=4$};
\node at (-1.5,10) {\tiny $h=5$};
\drawpath{19,4,9,18,3,49,11,3,50,10,4,50,11,21,29,10,20,18,4,51,9}{}
\drawpath{19,5,9}{}
\drawpath{19,6,9}{}
\drawpath{19,7,9}{}
\drawpath{19,8,9}{}
\drawpath{19,52,9}{}
\drawpath{19,53,9}{}
\drawpath{2,1,15,2,49,12,23,13,12}{}
\drawpath{17,3}{}
\drawpath{19,54,9}{}
\drawpath{20,29,17,16,15,14,26,15,27,16,29,28,21,30,11,22,31,23,22,49}{}
\drawpath{51,10,21,50,18}{}
\drawpath{23,32,24,23}{}
\drawpath{25,35,26,25}{}
\drawpath{26,36,27,26}{}
\drawpath{27,37,28,27}{}
\drawpath{30,37,31,30}{}
\drawpath{31,38,32,31}{}
\drawpath{32,39,33,32}{}
\drawpath{34,42,35,34}{}
\drawpath{35,43,36,35}{}
\drawpath{36,38,37,36}{}
\drawpath{38,43,39,38}{}
\drawpath{39,44,40,39}{}
\drawpath{41,47,42,41}{}
\drawpath{42,44,43,42}{}
\drawpath{44,47,45,44}{}
\drawpath{46,48,47,46}{}
\drawpath{13,24,33,40,45,48}{dashed}
\drawpath{46,41,34,25,14,1}{dashed}
\drawpath{12,2}{bend right=6, eone}
\drawpath{49,17}{bend right=8, etwo}
\drawpath{3,20}{bend right=8, ethree}
\drawpath{18,51}{bend right=8, efour}
\drawpath{9,19}{bend left=8, efive}
\drawpath{9,19}{bend right=8, efive}
\drawpath{46,48}{blue}
\drawpath{41,47,45}{blue}
\drawpath{34,42,44,40}{blue}
\drawpath{25,35,43,39,33}{blue}
\drawpath{14,26,36,38,32,24}{blue}
\drawpath{1,15,27,37,31,23,13}{blue}
\drawpath{13,12}{eone}
\drawpath{2,1}{eone}
\drawpath{24,23,22,49}{etwo}
\drawpath{17,16,15,14}{etwo}
\drawpath{33,32,31,30,11,3}{ethree}
\drawpath{20,29,28,27,26,25}{ethree}
\drawpath{40,39,38,37,28,21,50,18}{efour}
\drawpath{51,10,21,30,37,36,35,34}{efour}
\drawpath{45,44,43,36,27,16,29,10,4,9}{efive}
\drawpath{19,4,50,11,22,31,38,43,42,41}{efive}
\node[anchor=west] at (7.2,17) {\tiny $-4\l_1-\cdots-4\l_5$};
\node[anchor=west] at (7.2,16) {\tiny $-4\l_2-\cdots-4\l_5$};
\node[anchor=west] at (7.2,15) {\tiny $-4\l_3-4\l_4-4\l_5$};
\node[anchor=west] at (7.2,14) {\tiny $-4\l_4-4\l_5$};
\node[anchor=west] at (7.2,13) {\tiny $-4\l_5$};
\node[anchor=west] at (7.2,11) {\tiny $4\l_6$};
\end{tikzpicture}
\caption{The quiver $\bQ_{sym}$ of type $A_6$ with the central parameters of $\pi_\l^{\bQ_{sym}}$ and the same coloring scheme as in Figure~\ref{fig-sf}. The symmetric vertices $c_0,\dots,c_6$ form the middle column, and the rows $h=-5,\dots,5$ are indicated on the left.}\label{fig-sym}
\end{figure}

The remaining mutation sequence is then given in $n-2$ waves of mutations, where the $k$-th wave consists of $\frac12k(k+3)$ mutations. Each wave (including the preliminary wave) creates one extra symmetric vertex. We refer to \cite{SS2} for details. The resulting quiver has $n+1$ symmetric vertices, as shown in Figure~\ref{fig-sym} for type $A_6$. See also the Appendix of \cite{IM} for an explicit ``animation'' of this mutation sequence from $\bQ_{sf}$ to $\bQ_{sym}$.

Again by \cite{IYe}, each $\iota^{\bQ_t}(\bK_i)$ remains a monomial in every seed $\bQ_t$ along the mutation sequence. Furthermore, the mutated vertices are never adjacent to the bottom triangle, which contains the paths of $\bf_i$, so the $\iota^{\bQ_t}(\bf_i)$ remain unchanged. By direct computation with the explicit mutation sequence, where the pattern is again uniform in $n$, we obtain the following description, this time ignoring the generator $\be_n$.
\begin{Prop}\label{prop:splitting2}
Along the mutation sequence from $\bQ_{sf}$ to $\bQ_{sym}$ and for any $1\leq i\leq n-1$, $\iota^{\bQ_t}(\be_i)$ is a telescopic sum along a path, except that in the preliminary wave, for any $2\leq i\leq n-1$ the mutation at $u_{i-1}$ creates a split block \eqref{block} of $\be_i$ with $d=u_{i-1}$, $c=u_i$, which is merged at the next mutation at $u_i$. In particular, $\be_1$ never splits.
\end{Prop}
For instance, for $n=6$ and $i=5$, the split block of $\be_5$ is created at $u_4=52$ and merged at $u_5=53$.

We can now state the technical conditions needed for the analytic part.
\begin{Prop}\label{prop:symadapted}
Every $\bg\in\{\be_i\}_{i=1}^{n-1}\cup\{\bf_i,\bK_i, \bK_i'\}_{i=1}^n$ is adapted to the mutation sequence from $\bD(\bi_0)$ to $\bQ_{sym}$, in the sense of Definition~\ref{adapted}.
\end{Prop}
\begin{proof}
For $\bK_i,\bK_i'$ this holds for every sequence, see the remark after Definition~\ref{adapted}. By the concatenation property following Definition~\ref{adapted}, it suffices to show that $\iota(\bg)$ is adapted to the first part, from $\bD(\bi_0)$ to $\bQ_{sf}$, and that $\iota^{\bQ_{sf}}(\bg)$ is adapted to the second part, from $\bQ_{sf}$ to $\bQ_{sym}$. By Propositions~\ref{prop:splitting1} and \ref{prop:splitting2}, at every step of both parts the expressions of $\bf_i$ and of $\be_i$, $i<n$, consist of terms of telescopic sums and of split blocks \eqref{block}. The terms of telescopic sums satisfy the hypothesis of Lemma~\ref{lem:onestep} by Lemma~\ref{lem:pathadapt} and the remark following it. At the creation of a block, case (2) of Lemma~\ref{lem:onestep} applies to each of the two terms $X_\mu$ and $X_{\mu+\vec{e}_c}$, and at its merging, which is the next mutation, case (3) applies to each of the pairs $\{X_\mu,X_{\mu+\vec{e}_c}\}$ and $\{X_{\mu+\vec{e}_d},X_{\mu+\vec{e}_c+\vec{e}_d}\}$.
\end{proof}

\begin{Rem}\label{rem:en}
By Proposition~\ref{prop:splitting1}, the same argument shows that $\be_n$ is adapted to the first part of the sequence, after which $\iota^{\bQ_{sf}}(\be_n)$ is a telescopic sum together with the single split block created at $k_1$. However, $\iota^{\bQ_{sf}}(\be_n)$ is not adapted to the second part. Terms with $q$-binomial coefficients appear, which are not covered by the cases of Lemma~\ref{lem:onestep}, so the steps are not instances of Theorem~\ref{thm:DSSV}. Although $\pi_\l^{\bQ_{sym}}(\be_n)$ is still positive and self-adjoint by Definition~\ref{def:posrepQ}, we do not know whether it coincides with the operator sum of the terms of $\iota^{\bQ_{sym}}(\be_n)$, nor whether $\cW$ lies in its domain. It turns out that we do not need it for the proof of strong irreducibility. For these reasons we exclude $\be_n$ from the generating set $\cE$ of Section~\ref{sec:analytic}.
\end{Rem}

We now describe explicitly the resulting quiver $\bQ_{sym}$, and the paths for the quantum group embedding (see Figure~\ref{fig-sym} for type $A_6$). It has $n+1$ \emph{symmetric vertices} $c_0,\dots,c_n$, ordered so that the central monomial $X_{c_i}X_{c_{i-1}}\inv$ has central parameter $4\l_i$ under $\pi_\l^{\bQ_{sym}}$, for any $i=1,\dots,n$. The remaining $2N+n-1$ vertices are arranged in rows $h=-(n-1),\dots,n-1$, where row $h$ consists of $n+1-|h|$ vertices. We denote by $(h,m)$, $m=0,\dots,n-|h|$, the $m$-th vertex of row $h$ counted from the left. The rows $h\leq0$ form the lower triangle (which corresponds to the standard quiver associated to the bottom triangle of the self-folded triangulation), whose leftmost and rightmost vertices $(h,0)$ and $(h,n+h)$ are frozen, and the row $h=0$ is the longest row.

\begin{Prop}\label{prop:esym}
For any $1\leq i\leq n$, on the lower triangle we have
\Eq{\label{fsym}\iota^{\bQ_{sym}}(\bf_i)&=X(\bv^{sym}(\bf_i)),\tab \iota^{\bQ_{sym}}(\bK_i')=X_{\bv^{sym}(\bf_i)},}
where $\bv^{sym}(\bf_i)$ is the path
\Eq{
\bv^{sym}(\bf_i)&=\big((1-i,0),(1-i,1),\dots,(1-i,n+1-i)\big),}
which runs through the row $h=1-i$ from left to right.

On the other hand, for any $1\leq i\leq n-1$, we have
\Eq{
\iota^{\bQ_{sym}}(\be_i)=X(\bv^{sym}(\be_i)),\tab \iota^{\bQ_{sym}}(\bK_i)=X_{\bv^{sym}(\be_i)},} where $\bv^{sym}(\be_i)$ is the path with $4i$ vertices on $\bQ_{sym}$ given by
\Eq{\label{esym}
\bv^{sym}(\be_i)=\big(&(1-i,n+1-i),\,(2-i,n+1-i),\,\dots,\,(0,n+1-i),\nonumber\\
&(1,n-i),\,(2,n-i),\,\dots,\,(i,n-i),\,(i,0),\nonumber\\
&(i-1,1),\,(i-2,2),\,\dots,\,(1,i-1),\nonumber\\
&(0,i-1),\,(-1,i-2),\,\dots,\,(1-i,0)\big).}
\end{Prop}
Visually (see Figure~\ref{fig-sym}), for any $1\leq i\leq n-1$, the path of $\be_i$ starts at the frozen vertex $(1-i,n+1-i)$ and ascends the right part of the quiver to the rightmost vertex $(i,n-i)$ of row $i$, moves to the leftmost vertex $(i,0)$ of the same row, and descends the left part to the frozen vertex $(1-i,0)$. For $i=n-1$, the step from $(n-1,1)$ to $(n-1,0)$ runs along the double arrow of $\bQ_{sym}$. The path may visit a vertex twice, as allowed in Notation~\ref{path}. As in Proposition~\ref{prop:splitting2}, the expression follows from a direct computation along the mutation sequence, uniform in $n$. The explicit expression of $\iota^{\bQ_{sym}}(\be_n)$ is also known, but it is quite complicated and not required for the later arguments, so we do not describe it here.

\subsection{Weyl group actions}\label{sec:Weyl}
We recall the Weyl group action on the cluster structure and Shen's isomorphism \cite{Shen}. Let $W\simeq S_{n+1}$ be the Weyl group of $\g=\sl_{n+1}$, generated by the simple reflections $s_1,\dots,s_n$.

In the standard seed $\bD(\bi_0)$, the vertices around the puncture form $n$ oriented cycles $\cC_1,\dots,\cC_n$, where each $\cC_i$ passes through the vertex with central parameter $4\l_i$. The innermost cycle $\cC_n$ is degenerate, and only consists of two isolated vertices in the middle whose arrows cancel. For a cycle
\Eq{\cC_i:\ v_1\to v_2\to\cdots\to v_m\to v_1,}
let $\sigma_{(v_{m-1}\,v_m)}$ denote the seed isomorphism exchanging the labels $v_{m-1}$ and $v_m$, and consider the sequence
\Eq{\label{Weylmut}\mu_{v_1}\circ\mu_{v_2}\circ\dots\circ\mu_{v_{m-2}}\circ \sigma_{(v_{m-1}\,v_m)}\circ\mu_{v_m}\circ\dots\circ\mu_{v_2}\circ\mu_{v_1}}
of quiver mutations and relabeling, reading from the right. The resulting seed is again $\bD(\bi_0)$, so the quasi-cluster transformation \eqref{Weylmut} defines an automorphism $s_i\in W$ of $\bT_q^{\bD(\bi_0)}$, and it is independent of the choice of starting point of the cycle. By cluster mutation, we can carry over this action to other seeds, thereby defining an action of $s_i\in W$ on $\cO_q(\cX)$.

\begin{Ex}
For $n=6$, the cycles $\cC_1,\dots,\cC_5$ are drawn in black in Figure~\ref{fig-A6}, while the innermost cycle $\cC_6$ consists of the two vertices $7$ and $54$ with their arrows canceled:
\Eq{
\cC_1&:2\to49\to12\to23\to\cdots\to15\to2,\nonumber\\
\cC_2&:3\to 50\to11\to22\to\cdots\to16\to 3,\nonumber\\&\dots\\
\cC_5&:6\to53\to8\to19\to6,\nonumber\\
\cC_6&: 7,\quad 54.\nonumber}
\end{Ex}
\begin{Thm}\cite{GS,Shen}\label{thm:ShenW} The quasi-cluster transformations \eqref{Weylmut} generate an action of $W$ on $\cO_q(\cX)$ by quasi-cluster automorphisms, and hence on the fraction field $\bT_q^{\bD(\bi_0)}$.
\end{Thm}
\begin{Rem}
The sequence \eqref{Weylmut} is the mutation sequence $R_{s,i}$ of \cite[(3.3)]{IIO}, which preserves the quiver \cite[Prop.~3.9]{IIO} and is independent of the starting point of the cycle. The $R_s$ satisfy the Coxeter relations of $W$ \cite[Thm.~3.10]{IIO}. In type $A_n$, it coincides with the corresponding sequence on the basic quiver $\bD(\bi_0)$ of \cite{Ip7} by \cite[Prop.~6.7]{IIO}, and the resulting action agrees with that of \cite{GS} by \cite[Thm.~5.44]{IIO}.
\end{Rem}

On the other hand, the symmetric vertices $c_0,\dots,c_n$ of $\bQ_{sym}$ have the same row in the exchange matrix, so every permutation of $c_0,\dots,c_n$ is an automorphism of the seed $\bQ_{sym}$. This gives a second action of $S_{n+1}$ on $\bT_q^{\bQ_{sym}}$, which we transport to $\bT_q^{\bD(\bi_0)}$ by the quantum mutation $\mu_{\bQ_{sym}}^q$.

The embedding $\iota$ of Theorem~\ref{thm:Ip7} is the embedding of \cite{GS} used in \cite{Shen}, where the Drinfeld double $\fD_q(\g)$ is denoted by $\cD_q(\fb)$, and the central elements $K_iK_i'$ are the outer monodromies $\mathbb{O}_i$.
\begin{Thm}[Shen's isomorphism {\cite[Thms.~5.13 and 5.15]{Shen}}]\label{thm:Shen} The embedding $\iota$ induces isomorphisms
\Eq{\fD_q(\g)\simeq\cO_q(\cX)^W,\tab \cU_q(\g)\simeq\cO_q(\cX)^W/\cI,}
where $\cI$ is the ideal generated by $K_iK_i'-1$, $i\in I$.
\end{Thm}
In \cite{Shen} the isomorphisms are stated for the $\Z[q^{\pm\half}]$-forms spanned by the PBW bases in the rescaled generators. Extending scalars to $\C(q^{\half})$ commutes with taking $W$-invariants, and also with taking universally Laurent elements by Gauss's lemma, since the denominators of the quantum mutations \eqref{eq:qmut} are products of factors $1+q^aX_\mu$ with constant term $1$.

We will show in Theorem~\ref{thm:Weyl}, as an application of the recovery of the cluster variables in Section~\ref{sec:algrec}, that the two actions of $W\simeq S_{n+1}$ above coincide.

\begin{Ex}\label{ex:sn}
Consider the action on $\bT_q^{\bQ_{sym}}$ by permuting the two symmetric vertices $c_{n-1}$ and $c_n$. (For $n=6$, these are labeled $c_5=7$, $c_6=54$.) In the mutation sequence from $\bD(\bi_0)$ to $\bQ_{sym}$, after the first mutation at $c_{n-1}\in \vec{S}_{1,1}$, these two vertices are never mutated again, and they are symmetric in the exchange matrix of every subsequent seed. Hence the transposition $\s=(c_{n-1}\,c_n)$ is a seed automorphism that commutes with every later mutation. Therefore, carrying the action of $\s$ from $\bQ_{sym}$ back to the standard quiver $\bD(\bi_0)$ by conjugation with the cluster mutation, we obtain
\Eq{\mu_{\bQ_{sym}}^q\circ (c_{n-1}\,c_n)\circ  (\mu_{\bQ_{sym}}^q)\inv &= \mu_{c_{n-1}}^q \circ (c_{n-1}\,c_n)\circ \mu_{c_{n-1}}^q\nonumber\\
&= (c_{n-1}\,c_n)\circ\mu_{c_n}^q\circ\mu_{c_{n-1}}^q,}
which is exactly Shen's action of $s_n\in W$.
\end{Ex}

\section{Algebraic recovery of cluster variables}\label{sec:algrec}
Our recovery is motivated by Shen's isomorphism $\fD_q(\g)\simeq\cO_q(\cX)^W$. If the Weyl group action on the symmetric seed $\bQ_{sym}$ only permutes the symmetric vertices $c_i$, then each non-symmetric cluster variable is itself $W$-invariant, and so it should be recoverable from the images of the quantum group generators. In this section we give an explicit construction of such a recovery. Together with the identification of the elementary symmetric polynomials of the $X_{c_i}$ with the (Cartan-normalized) generalized Casimirs, this gives an explicit inverse of Shen's isomorphism.

Throughout this section we write $\bQ:=\bQ_{sym}$, $\iota:=\iota^{\bQ}$, and $X_{(h,m)}$ for the cluster variable at the vertex $(h,m)$ of Section~\ref{sec:Qsfsym}. For any $A,B\in\bT_q^{\bQ}$ we write $[A,B]:=AB-BA$, and put
\Eq{\label{qbracket}[A,B]_q:=\frac{q^{\half}AB-q^{-\half}BA}{q-q\inv}.}
The main result of this section is the following.
\begin{Thm}\label{Thm:main:alg} There is an ordering $i_1,\dots,i_{2N+n-1}$ of the non-symmetric vertices of $\bQ$, with $X_{i_1}=\iota(\bf_n)$, and noncommutative polynomials $P_k$ with coefficients in $\Z[q^{\pm\half},(q-q\inv)\inv]$ such that for any $k=2,\dots,2N+n-1$,
\Eq{X_{i_k}=P_k\big(\{\iota(\be_i)\}_{i=1}^{n-1},\{\iota(\bf_i),\iota(\bK_i),\iota(\bK_i')\}_{i=1}^n,X_{i_1}^{\pm1},\dots,X_{i_{k-1}}^{\pm1}\big).}
Each $P_k$ is obtained by finitely many subtractions of known monomials, at most one bracket $[\,\cdot\,,\cdot\,]$ or $[\,\cdot\,,\cdot\,]_q$, and one multiplication by an inverse monomial, where the bracket and the inverse monomial only involve $X_{i_1},\dots,X_{i_{k-1}}$.
\end{Thm}
The cluster variables of the symmetric vertices $X_{c_i}$ cannot be recovered individually, since the Weyl group permutes them by Theorem~\ref{thm:Weyl}. Instead, as explained above, their elementary symmetric polynomials are expressed through the generalized Casimirs, appropriately normalized, in Proposition~\ref{prop:twins}.

The strategy is as follows. Every generator $\be_i$ with $i\neq n$ and every $\bf_i$ is a telescopic sum along a path of $\bQ$. Once the variables at the beginning and at the end of such a path are recovered, the corresponding terms can be removed, and the first remaining term is isolated by a bracket with a recovered cluster variable. Dividing by a monomial in the recovered variables then gives the next variable along the path. We first recover the cluster variables of the lower triangle $h\leq0$ row by row from the paths $\bv^{sym}(\bf_i)$, and then those of the upper triangle $h\geq1$ from the paths $\bv^{sym}(\be_i)$.

\subsection{Elementary operations}
We describe the elementary operations on monomials of the quantum torus used in the algebraic recovery, which extract a single monomial from a sum of monomials and divide it by a monomial in the recovered variables.

Let $R:=\Z[q^{\pm\half},(q-q\inv)\inv]$. Throughout, $\cA\subset\bT_q^\bQ$ denotes an $R$-subalgebra, and $\cA^\times$ denotes its group of units. Since $\bT_q^\bQ$ is a skew field, for any nonzero $X\in\bT_q^\bQ$ we have $X\in\cA^\times$ if and only if $X\in\cA$ and $X\inv\in\cA$. For any invertible $X\in\bT_q^\bQ$, we write $\cA[X\inv]$ for the $R$-subalgebra generated by $\cA$ and $X\inv$.

\begin{Lem}[Isolation]\label{lem:isol}
Let $z\in Q$ and $Y=X_{\mu_0}+\sum_s c_s X_{\mu_s}$ with $\mu_s\neq \mu_0$ and $c_s\in\C[q^{\pm\half}]$.
\begin{enumerate}
\item If $(\vec{e}_z,\mu_0)=1$ and $(\vec{e}_z,\mu_s)=0$ for any $s$, then $\dfrac{[Y,X_z]}{q-q\inv}=X_{\mu_0+\vec{e}_z}$.
\item If $(\vec{e}_z,\mu_0)=\half$ and $(\vec{e}_z,\mu_s)=-\half$ for any $s$, then $[Y,X_z]_q=X_{\mu_0+\vec{e}_z}$.
\end{enumerate}
\end{Lem}
\begin{proof}
This follows from \eqref{XlXm}: for any $\mu\in\L_\bQ$ we have $X_\mu X_z=q^{(\vec{e}_z,\mu)}X_{\mu+\vec{e}_z}$ and $X_z X_\mu=q^{-(\vec{e}_z,\mu)}X_{\mu+\vec{e}_z}$.
\end{proof}

Recall from Notation~\ref{path} that for a path $\bv=(v_1,\dots,v_S)$ we have $\vec{v}_k=\vec{e}_{v_1}+\cdots+\vec{e}_{v_k}$, the telescopic sum $X(\bv)=X_{\vec{v}_1}+\cdots+X_{\vec{v}_{S-1}}$, and the full monomial $X_{\bv}=X_{\vec{v}_S}$.

\begin{Lem}[Prefix and suffix rules]\label{lem:prefsuf}
Let $\bv=(v_1,\dots,v_S)$ be a path such that $X(\bv),X_\bv\in\cA$, and let $a,b\geq0$ be integers.
\begin{enumerate}
\item (Prefix rule) If $X_{v_1},\dots,X_{v_a}\in\cA$, then $X_{\vec{v}_k}\in\cA$ for any $1\leq k\leq a$.
\item (Suffix rule) If $X_{v_{S-b+1}},\dots,X_{v_S}\in\cA^\times$, then $X_{\vec{v}_k}\in\cA$ for any $S-b\leq k\leq S$, namely
\Eq{X_{\vec{v}_k}=q^{-(\vec{v}_k,\vec{v}_S-\vec{v}_k)}X_\bv X_{-(\vec{v}_S-\vec{v}_k)}.}
\end{enumerate}
In particular, if both hypotheses hold, we can truncate $X(\bv)$ and conclude that
\Eq{\label{prefsuf}Y:=\sum_{k=a+1}^{S-b-1}X_{\vec{v}_k}\in\cA.}
\end{Lem}
\begin{proof}
By \eqref{XlXm}, for any $1\leq k\leq a$, $X_{\vec{v}_k}$ is a power of $q^{\half}$ times the product $X_{v_1}\cdots X_{v_k}$. Since $X_{v_1},\dots,X_{v_k}\in\cA$, we have $X_{\vec{v}_k}\in\cA$.

Similarly, for any $S-b\leq k\leq S$, $X_{-(\vec{v}_S-\vec{v}_k)}$ is a power of $q^{\half}$ times the product of $X_{v_j}^{-1}$ for $j=S,S-1,\dots,k+1$. Since $X_{v_{k+1}},\dots,X_{v_S}\in\cA^\times$, we have $X_{-(\vec{v}_S-\vec{v}_k)}\in\cA$. By \eqref{XlXm} applied to $\vec{v}_S=\vec{v}_k+(\vec{v}_S-\vec{v}_k)$, we obtain the formula in (2), and since $X_\bv\in\cA$, we have $X_{\vec{v}_k}\in\cA$.

Subtracting the terms $X_{\vec{v}_k}$ with $k\leq a$ or $k\geq S-b$ from $X(\bv)\in\cA$, we obtain $Y\in\cA$ in \eqref{prefsuf}.
\end{proof}

\begin{Cor}\label{cor:step}
Let $\bv=(v_1,\dots,v_S)$ be a path such that $X(\bv),X_\bv\in\cA$.
\begin{enumerate}
\item Let $a\geq 0$ with $X_{v_1},\dots,X_{v_a}\in\cA^\x$. If $X_{\vec{v}_{a+1}}\in\cA$, then $X_{v_{a+1}}\in\cA$.
\item Let $a,b\geq0$ with $X_{v_1},\dots,X_{v_a},X_{v_{S-b+1}},\dots,X_{v_S}\in\cA^\times$, and let $Y$ be as in \eqref{prefsuf}. If Lemma~\ref{lem:isol} applies to $Y$ with $\mu_0=\vec{v}_{a+1}$ and some $z\in Q$ with $X_z\in\cA^\times$, then $X_{v_{a+1}}\in\cA$.
\item If the vertex $v_j$ occurs only once in $\bv$, and $X_v\in\cA^\times$ for any other vertex $v$ of $\bv$, then $X_{v_j}\in\cA$.
\end{enumerate}
\end{Cor}
\begin{proof} In the proof below, we set $\vec{v}_0:=0$, so that $X_{\vec{v}_0}=1$. Applying \eqref{XlXm}, we obtain, up to powers of $q^{\half}$:
\begin{enumerate}
\item $X_{v_{a+1}}$ equals $X_{-\vec{v}_a}X_{\vec{v}_{a+1}}$, and the first factor is a product of $X_{v_1}^{-1},\dots,X_{v_a}^{-1}\in\cA^\x$, hence $X_{v_{a+1}}$ lies in $\cA$.
\item $X_{v_{a+1}}$ equals $X_{-\vec{v}_a-\vec{e}_z}X_{\vec{v}_{a+1}+\vec{e}_z}$. The second factor lies in $\cA$ by Lemma~\ref{lem:isol} since both $Y, X_z\in\cA$. The first factor is a product of $X_{v_1}^{-1},\dots,X_{v_a}^{-1}$ and $X_z\inv$, hence lies in $\cA$.
\item $X_{v_j}$ equals $X_{-\vec{v}_{j-1}}X_\bv X_{-(\vec{v}_S-\vec{v}_j)}$. Since $v_j$ occurs only once, $\vec{v}_{j-1}$ and $\vec{v}_S-\vec{v}_j$ do not involve $\vec{e}_{v_j}$, so the first and last factors are products of $X_v^{-1}$ with $X_v\in\cA^\times$, and hence lie in $\cA$. Since $X_\bv\in\cA$, we have $X_{v_j}\in\cA$.
\end{enumerate}
\end{proof}

Let $i_1,\dots,i_{2N+n-1}$ be the order in which the non-symmetric cluster variables are recovered in Propositions~\ref{prop:stage1} and \ref{prop:stage2} below. We put, for any $k\geq 1$,
\Eq{\label{Ak}\cA_1:=R\big\langle\{\iota(\be_i)\}_{i=1}^{n-1},\{\iota(\bf_i),\iota(\bK_i),\iota(\bK_i')\}_{i=1}^n\big\rangle,\tab \cA_{k+1}:=\cA_k[X_{i_k}\inv].}
Then $\cA_k$ consists of the noncommutative polynomials with coefficients in $R$ in the generators of \eqref{Ak} and $X_{i_1}^{\pm1},\dots,X_{i_{k-1}}^{\pm1}$. We say that $X_{i_k}$ is \emph{recovered} if $X_{i_k}\in\cA_k$, so that Theorem~\ref{Thm:main:alg} can be rephrased as saying that
\Eq{
X_{i_k}\in\cA_k\tab\mbox{ for any $k$}.}
If $X_{i_1},\dots,X_{i_{k-1}}$ are recovered, then $X_{i_1},\dots,X_{i_{k-1}}\in\cA_k^\times$, which is the hypothesis needed to apply Lemma~\ref{lem:prefsuf} and Corollary~\ref{cor:step} with $\cA=\cA_k$ at the step of $i_k$.

For every path $\bv$ below, $X(\bv)$ is $\iota(\bf_i)$ or $\iota(\be_i)$, and $X_\bv$ is $\iota(\bK_i')$ or $\iota(\bK_i)$, so that $X(\bv),X_\bv\in\cA_1\subset\cA_k$.

\subsection{The lower triangle}\label{sec:lower} Recall the index convention for the quiver $\bQ=\bQ_{sym}$ in Section~\ref{sec:Qsfsym}, and the quantum group embedding from Proposition~\ref{prop:esym}. We first recover the cluster variables on the bottom half $h\leq 0$ of the quiver $\bQ$, where the $h$-th row is indexed by $(h,m)$ with $m=0,\dots,n+h$.

\begin{Prop}\label{prop:stage1} The variables $X_{(h,m)}$, $h\leq0$, can be recovered row by row, from $h=1-n$ to $h=0$, and within each row from left to right.
\end{Prop}
\begin{proof}
To begin, let $i_1:=(1-n,0)$ and $i_2:=(1-n,1)$ be the two vertices of the lowest row $h=1-n$. By definition $X_{(1-n,0)}=\iota(\bf_n)\in\cA_1$, hence $X_{(1-n,0)}$ is recovered, and $X_{(1-n,0)}\in\cA_2^\x$. Since $X_{(1-n,0),(1-n,1)}=\iota(\bK_n')\in\cA_2$, Corollary~\ref{cor:step}(1) applied to the path $\bv^{sym}(\bf_n)=\big((1-n,0),(1-n,1)\big)$ with $\cA=\cA_2$ and $a=1$ shows that $X_{(1-n,1)}\in\cA_2$, hence $X_{(1-n,1)}$ is recovered.

Now let $i=n-1,\dots,1$ in this order, let $h=1-i$, and suppose that all the variables in the rows below $h$ are recovered. In particular, for any vertex $z$ in the row $h-1$, we have $X_z\in\cA^\x$. Write $\bv=\bv^{sym}(\bf_i)$. By \eqref{fsym}, $\bv$ has length $S=n+h+1$ with $v_k=(h,k-1)$ for any $1\leq k\leq S$, and
$$X(\bv)=\iota(\bf_i)\in\cA_1,\tab X_\bv=\iota(\bK_i')\in\cA_1.$$
In particular $X_{(h,m)}=X_{v_{m+1}}$ for any $0\leq m\leq n+h$.
\begin{itemize}
\item The leftmost variable $X_{(h,0)}$. Let $z=(h-1,0)$. In $\bQ_{sym}$, there is a half arrow $z\to(h,0)$ and an arrow $(h,1)\to z$, and these are the only arrows between $z$ and the row $h$ (see Figure~\ref{fig-sym}). Hence $(\vec{e}_z,\vec{e}_{(h,0)})=\half$ and $(\vec{e}_z,\vec{e}_{(h,1)})=-1$, so that
$$(\vec{e}_z,\vec{v}_1)=\half,\tab (\vec{e}_z,\vec{v}_k)=-\half\quad\mbox{for any $k\geq2$}.$$
With $a=b=0$, the element $Y$ in \eqref{prefsuf} is $X(\bv)=\iota(\bf_i)$, and $Y$ and $z$ satisfy the hypotheses of Lemma~\ref{lem:isol}(2) with $\mu_0=\vec{v}_1$. By Corollary~\ref{cor:step}(2), $X_{(h,0)}$ is recovered.
\item The variables $X_{(h,m)}$ for any $1\leq m\leq n+h-2$, in increasing order of $m$. Suppose that $X_{(h,0)},\dots,X_{(h,m-1)}$ are recovered, that is, $X_{v_1},\dots,X_{v_m}\in\cA^\x$. Let $z=(h-1,m)$. In $\bQ_{sym}$, there are arrows $(h,m+1)\to z\to(h,m)$, and these are the only arrows between $z$ and the row $h$ (see Figure~\ref{fig-sym}). Hence $(\vec{e}_z,\vec{e}_{(h,m)})=1$ and $(\vec{e}_z,\vec{e}_{(h,m+1)})=-1$, so that
$$(\vec{e}_z,\vec{v}_{m+1})=1,\tab (\vec{e}_z,\vec{v}_k)=0\quad\mbox{for any $k\geq m+2$}.$$
With $a=m$ and $b=0$, the element $Y$ in \eqref{prefsuf} is $\sum_{k=m+1}^{S-1}X_{\vec{v}_k}$, and $Y$ and $z$ satisfy the hypotheses of Lemma~\ref{lem:isol}(1) with $\mu_0=\vec{v}_{m+1}$. By Corollary~\ref{cor:step}(2), $X_{(h,m)}$ is recovered.
\item The variable $X_{(h,n+h-1)}=X_{v_{S-1}}$. Now $X_{v_1},\dots,X_{v_{S-2}}\in\cA^\x$. With $a=S-2=n+h-1$ and $b=0$, the element $Y$ in \eqref{prefsuf} is the single term $X_{\vec{v}_{S-1}}$, which lies in $\cA$ by Lemma~\ref{lem:prefsuf}. By Corollary~\ref{cor:step}(1) with $a=n+h-1$, $X_{(h,n+h-1)}$ is recovered.
\item The rightmost variable $X_{(h,n+h)}=X_{v_S}$. Now $X_{v_1},\dots,X_{v_{S-1}}\in\cA^\x$, and $X_{\vec{v}_S}=\iota(\bK_i')\in\cA$. By Corollary~\ref{cor:step}(1) with $a=S-1=n+h$, $X_{(h,n+h)}$ is recovered.
\end{itemize}
\end{proof}
\subsection{The upper triangle}\label{sec:upper}
\begin{Prop}\label{prop:stage2} The non-symmetric variables $X_{(h,m)}$, $h\geq1$, are recovered row by row, from $h=1$ to $h=n-1$. Within the row $h$, we first recover the rightmost variable $X_{(h,n-h)}$, then the leftmost variable $X_{(h,0)}$, and finally the variables $X_{(h,m)}$ for $m=n-h-1,\dots,2,1$ in this order (i.e.\ from right to left), if any.
\end{Prop}
\begin{proof}
By Proposition~\ref{prop:stage1}, all the variables in the rows $h\leq0$ are recovered. Let $1\leq h\leq n-1$, and suppose that all the variables in the rows below $h$ are recovered. For any $1\leq i\leq n-1$, we write $\bv^{sym}(\be_i)=(v_1,\dots,v_S)$ with $S=4i$ as in \eqref{esym}, so that $X(\bv^{sym}(\be_i))=\iota(\be_i)\in\cA_1$ and $X_{\bv^{sym}(\be_i)}=\iota(\bK_i)\in\cA_1$.
\begin{itemize}
\item The rightmost variable $X_{(h,n-h)}$. Let $i=h$. By \eqref{esym}, $$v_{2h}=(h,n-h),\tab v_{2h+1}=(h,0),$$ and all the other entries of $\bv^{sym}(\be_h)$ lie in rows below $h$. Hence $$X_{v_1},\dots,X_{v_{2h-1}},X_{v_{2h+2}},\dots,X_{v_{4h}}\in\cA^\x,$$ and Lemma~\ref{lem:prefsuf} with $a=b=2h-1$ gives $Y=X_{\vec{v}_{2h}}\in\cA$ in \eqref{prefsuf}. By Corollary~\ref{cor:step}(1) with $a=2h-1$, $X_{(h,n-h)}=X_{v_{2h}}$ is recovered.
\item The leftmost variable $X_{(h,0)}$. Now $(h,0)=v_{2h+1}$ is the only vertex of $\bv^{sym}(\be_h)$ whose variable is not yet recovered, and it occurs only once. By Corollary~\ref{cor:step}(3), $X_{(h,0)}$ is recovered.
\item The variables $X_{(h,m)}$ for $m=n-h-1,\dots,1$, if $h\leq n-2$. Suppose that $X_{(h,0)}$ and $X_{(h,m+1)},\dots,X_{(h,n-h)}$ are recovered, and let $i=n-m$, so that $h+1\leq i\leq n-1$. By \eqref{esym}, the entries of $\bv^{sym}(\be_i)$ in the rows $h$ and $h+1$ are
\Eqn{
v_{i+h}&=(h,m), & v_{3i-h+1}&=(h,i-h),\\
v_{i+h+1}&=(h+1,m), & v_{3i-h}&=(h+1,i-h-1),
}
and all the other entries lie in rows below $h$ or above $h+1$. Let $a=i+h-1$, so that $X_{v_1},\dots,X_{v_a}\in\cA^\x$ and $v_{a+1}=(h,m)$, and let
\Eqn{b:=\case{i+h-1,& 2m\geq n-h,\\ i+h,& 2m<n-h.}}
Note that $(h,i-h)$ is the mirror image of $(h,m)$ in the row $h$, since $m+(i-h)=n-h$.
\begin{itemize}
\item If $2m\geq n-h$, i.e.\ $(h,m)$ lies in the right half of the row, then $i-h\leq m$, so $v_{S-b}=v_{3i-h+1}=(h,i-h)$ is not yet recovered, while $v_{S-b+1},\dots,v_S$ lie in rows below $h$.
\item If $2m<n-h$, i.e.\ $(h,m)$ lies in the left half of the row, then $i-h\geq m+1$, so $v_{S-b+1}=(h,i-h)$ is already recovered, $v_{S-b+2},\dots,v_S$ lie in rows below $h$, and $v_{S-b}=v_{3i-h}=(h+1,i-h-1)$.
\end{itemize}
In both cases $X_{v_{S-b+1}},\dots,X_{v_S}\in\cA^\x$, and any entry $v_k$ with $a+3\leq k\leq S-b-1$ either lies in a row above $h+1$, or equals $(h+1,i-h-1)$ with $i-h-1\leq m-1$. Therefore we can consider the truncation $Y=\sum_{k=a+1}^{S-b-1}X_{\vec{v}_k}$ as in \eqref{prefsuf}.

Let $z=(h,m+1)$, so that $X_z\in\cA^\x$. In $\bQ_{sym}$, the arrows between $z$ and the entries $v_1,\dots,v_{a+2}$ are
\begin{itemize}
\item $z\to(0,m+1)=v_a$ and $(2,m)=v_{a+2}\to z$, if $h=1$;
\item $z\to(h,m)=v_{a+1}$ and $(h+1,m)=v_{a+2}\to z$, if $h\geq2$,
\end{itemize}
and $z$ is not adjacent to any $v_k$ with $a+3\leq k\leq S-b-1$, since the only neighbors of $z$ in the row $h+1$ are $(h+1,m)$ and $(h+1,m+1)$ (see Figure~\ref{fig-sym}). Hence
$$(\vec{e}_z,\vec{v}_{a+1})=1,\tab (\vec{e}_z,\vec{v}_k)=0\quad\mbox{for any $a+2\leq k\leq S-b-1$},$$
so $Y$ and $z$ satisfy the hypotheses of Lemma~\ref{lem:isol}(1) with $\mu_0=\vec{v}_{a+1}$. By Corollary~\ref{cor:step}(2), $X_{(h,m)}=X_{v_{i+h}}$ is recovered.
\end{itemize}
\end{proof}

Propositions~\ref{prop:stage1} and \ref{prop:stage2} together prove Theorem~\ref{Thm:main:alg}, with $X_{i_k}\in\cA_k$ for $\cA_k$ as in \eqref{Ak}.

\subsection{The symmetric vertices}
Finally, we turn to the symmetric vertices $c_0,\dots,c_n$ of $\bQ_{sym}$. The Weyl group $W\simeq S_{n+1}$ acts on $\cX_q^{\bQ_{sym}}$ by permuting these vertices (Theorem~\ref{thm:Weyl} below), so the individual variables $X_{c_j}$ are not $W$-invariant, and we cannot expect an expression of $X_{c_j}$ in terms of the generators of $\fD_q(\g)$. Instead, the $W$-invariant combinations of the $X_{c_j}$ are generated by their elementary symmetric polynomials, and we show that these are given by the generalized Casimir elements of Definition~\ref{def:CasD}, up to a monomial in the non-symmetric variables.

For any $J\sub\{0,\dots,n\}$ put $\vec{c}_J:=\sum_{j\in J}\vec{e}_{c_j}$ and $\vec{c}:=\vec{c}_{\{0,\dots,n\}}$, and define
\Eq{E_k:=\sum_{|J|=k}X_{\vec{c}_J},\tab k=0,\dots,n+1.}
For any $k\in I$, put $k^\vee:=n+1-k$, so that $V_{k^\vee}\simeq V_k^*$ and the weights of $V_{k^\vee}$ are the negatives of the weights of $V_k$.

By Lemma~\ref{lem:CasCartan} applied to $V_{k^\vee}$, every term of $\bC_{k^\vee}$ has Cartan factor $\bK_{-\nu}\bK'_{\nu'}$ with $\nu,\nu'$ weights of $V_k$, hence
\Eq{\label{Psik}\Psi_k:=\bK_{\omega_k}\bK'_{-\omega_k}\,\bC_{k^\vee}\in\fD_q(\g),}
and in $\Psi_k$ all exponents of the $\bK_i$ are non-negative and all exponents of the $\bK_i'$ are non-positive.

\begin{Lem}\label{lem:sym}
\begin{enumerate}
\item The variables $X_{c_0},\dots,X_{c_n}$ pairwise commute, and $X_{c_j}X_{c_0}\inv$ is central for any $j$.
\item There is $\beta\in\L_{\bQ}$ supported on the non-symmetric vertices such that $\iota(\bK_n)=X_{\beta+\vec{c}}$ and $(\beta,\vec{c})=0$. In particular $E_{n+1}=X_{-\beta}\,\iota(\bK_n)$.
\end{enumerate}
\end{Lem}
\begin{proof}
(1) All symmetric vertices have the same arrows to the non-symmetric vertices, and there are no arrows between them (see Figure~\ref{fig-sym}). Hence $\vec{e}_{c_j}-\vec{e}_{c_0}$ lies in the radical of the form for any $j$.

(2) By the explicit description of $\iota(\bK_n)$, it is a monomial containing each $X_{c_j}$ exactly once, together with the powers $X_{(n-1,0)}^{n-1}$ and $X_{(n-1,1)}^{n-1}$ of the row $h=n-1$ and other non-symmetric monomials. Hence the non-symmetric vertices together give $\beta$, and $(\beta,\vec{c})=0$ follows from (1) and the arrows of the row $h=n-1$. Since $E_{n+1}=X_{\vec{c}}$, we obtain $E_{n+1}=X_{-\beta}\,\iota(\bK_n)$.
\end{proof}

We write $\iota(\bK_j)=X_{\bv_j}$ and $\iota(\bK_j')=X_{\bv_j'}$ with exponents $\bv_j,\bv_j'\in\L_\bQ$. By Proposition~\ref{prop:esym}, $\bv_j'$ is the exponent of the full monomial of the path $\bv^{sym}(\bf_j)$ for any $j\in I$, and likewise $\bv_j$ for the path $\bv^{sym}(\be_j)$ when $j\leq n-1$. To handle the fractional powers in $\bC_m$, we extend $\iota$ to $\what{\fD}_q(\g)$ by $\iota(\bK_j^s):=X_{s\bv_j}$ and $\iota(\bK_j'^s):=X_{s\bv_j'}$ for any $s\in\frac{1}{n+1}\Z$, with values in the quantum torus of the lattice $\frac{1}{n+1}\L_\bQ$. This is an algebra homomorphism, since the commutation relations of $\bK_j^s$ and $\bK_j'^s$ are linear in $s$.

For $j=0,\dots,n$, put 
\Eq{t_j:=X_{c_j}X_{c_0}\inv,\tab\mbox{ and }\tab u_j:=t_j(t_0\cdots t_n)^{-\frac{1}{n+1}}.} These are central by Lemma~\ref{lem:sym}(1), $u_0\cdots u_n=1$, and $u_j=X_{\vec{e}_{c_j}-\frac{1}{n+1}\vec{c}}$. Since the $X_{c_j}$ commute,
\Eq{\label{Eku}E_k=X_{c_0}^k\,\s_k(t_0,\dots,t_n)=X_{\frac{k}{n+1}\vec{c}}\;\s_k(u_0,\dots,u_n),}
where $\s_k$ is the $k$-th elementary symmetric polynomial in $n+1$ variables.

By \cite[Sec.~5.7]{SS2}, the monodromy monomials of the standard seed (denoted $\Omega_j$ there) are identified with the central monomials $X_{c_j}X_{c_{j-1}}\inv$ of the symmetric seed, and $\be_n$ (denoted $F_1$ there) is expressed through the elementary symmetric polynomials of their partial products. The following lemma gives the corresponding description of the generalized Casimirs of Definition~\ref{def:CasD}.

\begin{Lem}\label{lem:casratio} For any $k=1,\dots,n$, we have
\Eq{\label{eq:casimir-ratios}\iota(\bC_{k^\vee})=\s_k(u_0,\dots,u_n).}
\end{Lem}
\begin{proof}
Write $Z_m:=\iota(\bC_m)$ for $m=1,\dots,n$. Since $\bC_m$ is central, $Z_m$ commutes with $\iota(\fD_q(\g))$, hence with every non-symmetric variable $X_v$, which lies in some $\cA_k$ of \eqref{Ak} by Theorem~\ref{Thm:main:alg}. By Lemma~\ref{lem:sym}(2), $Z_m$ also commutes with $X_{\vec{c}}=X_{-\beta}\,\iota(\bK_n)$. By \eqref{XlXm}, every exponent $\mu$ of $Z_m$ thus satisfies $(\mu,\vec{e}_v)=0$ for any non-symmetric $v$, and $(\mu,\vec{c})=0$. As in the proof of Lemma~\ref{lem:sym}(1), the pairings $(\mu,\vec{e}_{c_j})$ are all equal, hence zero. So $\mu$ lies in the radical $V^0$ of the form on $\L_\bQ\ox\Q$.

Unlike \cite{Ip5}, our Casimirs are defined for $\fD_q(\g)$ in this paper, hence we also need to single out the powers of the central monomials $\iota(\bK_i\bK_i')$. We use the scaling automorphism $\gamma_d$ of $\what{\fD}_q(\g)$, $d\in\R_{>0}^n$, which multiplies $\be_i$ by $d_i$ and $\bK_i^s,\bK_i'^s$ by $d_i^s$, and fixes $\bf_i$. It fixes each term $\bK_\nu x\bK'_{-\nu-\xi}$ of $\bC_m$ in Lemma~\ref{lem:CasCartan}, since for $\xi=\sum_ia_i\a_i$ it multiplies $x$ by $\prod_id_i^{a_i}$ and the Cartan factor by the inverse. Hence $\gamma_d(\bC_m)=\bC_m$.

Let $z_i$ be the frozen vertex at which the path of $\bf_i$ ends and the path of $\be_i$ starts. By construction, $z_i$ appears in no other path of $\bQ_{sym}$. Let $\phi_d(X_\mu):=\prod_id_i^{\mu_{z_i}}X_\mu$, where $\mu_{z_i}$ is the coefficient of $\mu$ at $z_i$. Every term of $\iota(\be_i)$ then contains $X_{z_i}$ exactly once, and no term of $\iota(\bf_i)$ contains it, so $\phi_d\circ\iota=\iota\circ\gamma_d$. Therefore $\phi_d(Z_m)=Z_m$, and every exponent $\mu$ of $Z_m$ satisfies $\mu_{z_i}=0$ for any $i$.

The forms $\mu\mapsto\mu_{z_i}$ vanish on $\rho_j:=\vec{e}_{c_j}-\vec{e}_{c_{j-1}}\in V^0$, and take the value $2\delta_{ij}$ on the exponent $\kappa_j\in V^0$ of $\iota(\bK_j\bK_j')$. Since $\bQ_{sym}$ has $2N+2n$ vertices and rank $2N$ (Proposition~\ref{prop:pilambda} and Lemma~\ref{polaru}), the $\rho_i,\kappa_i$ form a basis of $V^0$. Hence every exponent of $Z_m$ lies in the span $H$ of the $\rho_i$, which is also spanned by the exponents $\vec{e}_{c_j}-\frac{1}{n+1}\vec{c}$ of the $u_j$. In other words, $Z_m$ is a Laurent polynomial in fractional powers of the $u_j$.

Under $\pi_\l^{\bQ_{sym}}$, any $X_\mu$ with $\mu\in H$ acts by the scalar $e(\eta_\l(\mu))$, where $\eta_\l$ is the linear form on $H$ with $\eta_\l(\rho_i)=4\l_i$. In particular $u_j$ acts by some $a_j>0$ with $a_0\cdots a_n=1$ and $a_j/a_{j-1}=e(4\l_j)$. Since $\cP_\l$ is realized by $\pi_\l^{\bQ_{sym}}$ (Definition~\ref{def:posrepQ}), which is group-like, $Z_m$ acts by the scalar of the Casimir $\bC_m$ of $\cU_q(\g_\R)$. By \cite[Sec.~7]{Ip5}, this scalar is $\s_m(a_0\inv,\dots,a_n\inv)=\s_{m^\vee}(a_0,\dots,a_n)$.

Thus $Z_{k^\vee}$ and $\s_k(u_0,\dots,u_n)$ act by the same scalar for any $\l\in\R_{>0}^n$. Distinct $\mu\in H$ give distinct linear forms $\l\mapsto\eta_\l(\mu)$, so by linear independence of distinct exponentials, the coefficients of the two Laurent polynomials agree at $q=e^{\pi\bi b^2}$. Since this holds for any $0<b<1$ with $b^2$ irrational, \eqref{eq:casimir-ratios} follows.
\end{proof}

\begin{Prop}\label{prop:twins}
For any $k=1,\dots,n$, there is $\gamma_k\in\L_{\bQ}$ supported on the non-symmetric vertices such that
\Eq{\label{EkCk}E_k=X_{\gamma_k}\,\iota(\Psi_k).}
\end{Prop}

By Theorem~\ref{Thm:main:alg} and Remark~\ref{rem:deltak}, $X_{\gamma_k}$ in \eqref{EkCk} is the inverse of a monomial in the recovered non-symmetric variables. Hence each $E_k$ is given explicitly as the inverse of a monomial in the non-symmetric variables times the image of $\Psi_k\in\fD_q(\g)$. This expression is rational in the generators of $\fD_q(\g)$. For $n\geq2$ this cannot be improved, since $E_k$ is not universally Laurent, as can be seen by mutating at the vertex $(n-1,1)$.
\begin{proof}
By \eqref{Eku}, Lemma~\ref{lem:casratio} and \eqref{Psik},
$$E_k=X_{\frac{k}{n+1}\vec{c}}\;\iota(\bK_{-\omega_k}\bK'_{\omega_k})\,\iota(\Psi_k).$$
Since the $\bK_j,\bK_j'$ pairwise commute, $\iota(\bK_{-\omega_k}\bK'_{\omega_k})=X_{\eta_k}$, where
$$\eta_k:=-\sum_{j\in I}(A\inv)_{kj}(\bv_j-\bv_j').$$

We claim that $(\vec{c},\bv_j)=(\vec{c},\bv_j')=0$ for any $j\in I$. Indeed, the symmetric vertices are only adjacent to $(n-1,0)$ and $(n-1,1)$, with arrows of opposite orientation (see Figure~\ref{fig-sym}). The paths $\bv^{sym}(\bf_j)$ lie in the rows $h\leq0$, and for $j\leq n-1$ the path $\bv^{sym}(\be_j)$ meets the row $h=n-1$ only for $j=n-1$, where it visits $(n-1,1)$ and $(n-1,0)$ once each. For $j=n$, we have $(\vec{c},\bv_n)=(\vec{c},\beta+\vec{c})=0$ by Lemma~\ref{lem:sym}(2). Hence $X_{\frac{k}{n+1}\vec{c}}$ and $X_{\eta_k}$ commute, and by \eqref{XlXm},
$$E_k=X_{\gamma_k}\,\iota(\Psi_k),\tab \gamma_k:=\frac{k}{n+1}\vec{c}+\eta_k$$
with no normalizing powers of $q$.

Only $\bv_n$ involves the symmetric vertices, through $\vec{c}$ by Lemma~\ref{lem:sym}(2), and $(A\inv)_{kn}=\frac{k}{n+1}$, so $\gamma_k$ is supported on the non-symmetric vertices. Finally, since $E_k$ and $\iota(\Psi_k)$ lie in $\cX_q^\bQ$ and multiplication by $X_{\gamma_k}$ shifts exponents by $\gamma_k$, every exponent of $E_k$ is $\gamma_k$ plus an exponent of $\iota(\Psi_k)$, hence $\gamma_k\in\L_\bQ$.
\end{proof}

\begin{Rem}\label{rem:deltak} In fact, the vector $\delta_k:=-\gamma_k\geq0$ in \eqref{EkCk} is given, for any vertex $(h,m)$ of $\bQ_{sym}$, by
\Eq{
\delta_k(h,m)=\begin{cases}\min(m+h,\ n-m,\ k,\ n-k+h), & h\geq1,\\ \max\big(0,\min(m,\ n+h-m,\ k-1+h,\ n+1-k)\big), & h\leq0,\end{cases}
}
which can be shown by computing the monomial $\iota(\bK_n)$ directly for any rank $n$. The proof is omitted. In particular $X_{\delta_1}$ is the product of all the variables of the upper triangle $h\geq1$. For example, for $n=2$ we have
\Eq{
E_1=X_{c_0}+X_{c_1}+X_{c_2}&=X_{(1,0),(1,1)}\inv\,\iota(\Psi_1),\nonumber\\
E_2=X_{c_0,c_1}+X_{c_0,c_2}+X_{c_1,c_2}&=X_{(0,1),(1,0),(1,1)}\inv\,\iota(\Psi_2).}
\end{Rem}
\begin{Rem}\label{rem:Casnotneeded} The generalized Casimirs, and hence Lemma~\ref{lem:casratio} and Proposition~\ref{prop:twins}, are not needed in the proof of strong irreducibility in Section~\ref{sec:analytic}. Indeed, the $\bC_k$ act on $\cP_\l$ by positive scalars \cite{Ip5}, so they do not contribute any new operator to the von Neumann algebra $\fM_\l$. Moreover, the symmetric variables are not needed either: the ratios $X_{c_j}X_{c_0}\inv$ are central monomials, acting by scalars determined by $\l$, and the Weyl parts of the non-symmetric variables already span the space of all linear forms, so Proposition~\ref{prop:fullrank} applies to the non-symmetric variables recovered in Theorem~\ref{Thm:main:alg} alone. Proposition~\ref{prop:twins} is only needed to describe $\cO_q(\cX)^W$, and hence the inverse of Shen's isomorphism explicitly.
\end{Rem}

\subsection{Application: the Weyl group action}\label{sec:Weylapp}
As an application of Theorem~\ref{Thm:main:alg}, we identify Shen's Weyl group action on $\cO_q(\cX)$ with the permutations of the symmetric vertices of $\bQ_{sym}$. Throughout, $\bQ=\bQ_{sym}$, and $W$ acts on $\bT_q^{\bQ}$ by transporting the action of Theorem~\ref{thm:ShenW} through $\mu_{\bQ_{sym}}^q$. For any $\sigma\in S_{n+1}$, let $\tau_\sigma$ be the automorphism of $\bT_q^{\bQ}$ permuting $X_{c_0},\dots,X_{c_n}$ by $X_{c_j}\mapsto X_{c_{\sigma(j)}}$ and fixing the non-symmetric cluster variables.

We first need the centralizers of monomials in $\bT_q^\bQ$.
\begin{Lem}\label{lem:centralizer} Let $L\sub\L_\bQ$ be a sublattice and
\Eq{L^\perp:=\{\mu\in\L_\bQ:(\mu,\l)=0\mbox{ for any }\l\in L\}.}
If $z\in\bT_q^\bQ$ commutes with $X_\l$ for any $\l\in L$, then $z=ab\inv$ for some $a,b$ in the span $(\cX_q^\bQ)_0$ of the $X_\mu$, $\mu\in L^\perp$.
\end{Lem}
\begin{proof}
For any $\mu\in\L_\bQ$, let $(\cX_q^\bQ)_{[\mu]}$ be the span of the $X_\nu$ with $\nu-\mu\in L^\perp$, so that $\cX_q^\bQ=\bigoplus_{[\mu]}(\cX_q^\bQ)_{[\mu]}$ over the classes $[\mu]\in\L_\bQ/L^\perp$. By \eqref{XlXm}, for any $\l\in L$, conjugation by $X_\l$ acts on $(\cX_q^\bQ)_{[\mu]}$ by the scalar $q^{-2(\l,\mu)}$, which depends only on $[\mu]$. If $[\mu]\neq[\mu']$, then $(\l,\mu-\mu')\neq0$ for some $\l\in L$, and since $q$ is a formal parameter, the two scalars differ for this $\l$. Hence any $a\in\cX_q^\bQ$ with $X_\l aX_\l\inv=q^{-2(\l,\mu)}a$ for any $\l\in L$ lies in $(\cX_q^\bQ)_{[\mu]}$.

Let $b\in\cX_q^\bQ$ be nonzero, and write $b=\sum_{k=1}^r b_k$ with nonzero components $b_k\in(\cX_q^\bQ)_{[\mu_k]}$ in distinct classes $[\mu_1],\dots,[\mu_r]$. For $k\neq k'$, the functional $(\cdot,\mu_k-\mu_{k'})$ is nonzero on $L$, and its kernel has infinite index in $L$. A group is not a finite union of subgroups of infinite index, so there is $\l\in L$ with $(\l,\mu_k)$ pairwise distinct. Then the Vandermonde determinant $$D:=\prod_{k<k'}\big(q^{-2(\l,\mu_{k'})}-q^{-2(\l,\mu_k)}\big)$$ is nonzero, and by the adjugate matrix, each $D b_k$ is a $\C[q^{\pm\half}]$-linear combination of the conjugates $X_\l^m\,b\,X_\l^{-m}$, $m=0,\dots,r-1$.

Now let $z\in\bT_q^\bQ$ commute with $X_\l$ for any $\l\in L$, and define $$J:=\{b\in\cX_q^\bQ: zb\in\cX_q^\bQ\},$$ a nonzero right ideal of $\cX_q^\bQ$ since $z=ab\inv$ for some $a,b\in\cX_q^\bQ$. For any $\l\in L$ and $b\in J$, we have $zX_\l bX_\l\inv=X_\l(zb)X_\l\inv\in\cX_q^\bQ$, so $J$ is stable under conjugation by $X_\l$. By the previous paragraph, $J$ contains a nonzero $b_0\in(\cX_q^\bQ)_{[\mu]}$ for some $\mu\in\L_\bQ$. Then $a_0:=zb_0\in\cX_q^\bQ$ satisfies $X_\l a_0X_\l\inv=q^{-2(\l,\mu)}a_0$ for any $\l\in L$, hence $a_0\in(\cX_q^\bQ)_{[\mu]}$ by the first paragraph. Finally $a:=a_0X_\mu\inv$ and $b:=b_0X_\mu\inv$ lie in $(\cX_q^\bQ)_0$, and $z=a_0b_0\inv=ab\inv$.
\end{proof}

\begin{Thm}\label{thm:Weyl} There is an isomorphism $W\to S_{n+1}$, $w\mapsto\sigma_w$, such that $w=\tau_{\sigma_w}$ as automorphisms of $\bT_q^{\bQ}$ for any $w\in W$. In particular, the action of $W$ in Theorem~\ref{thm:ShenW} and the action of $S_{n+1}$ by permutations of $c_0,\dots,c_n$ give the same group of automorphisms of $\bT_q^{\bQ}$, and $\sigma_{s_i}=(c_{i-1}\,c_i)$ for any $i\in I$.
\end{Thm}
\begin{proof}
We first outline the proof. We show that every $w\in W$ fixes the non-symmetric variables and permutes the symmetric ones, so that $w=\tau_\sigma$ for some $\sigma\in S_{n+1}$. We then show that this assignment $w\mapsto\sigma$ is an isomorphism, and finally we identify $\sigma_{s_i}$ by comparing central characters of the quantum torus algebra.

Since $\iota(\fD_q(\g))\sub\cO_q(\cX)^W$ by Theorem~\ref{thm:Shen}, $w$ fixes $\iota(\fD_q(\g))$ pointwise. By Theorem~\ref{Thm:main:alg}, every non-symmetric variable lies in some $\cA_k$, which is obtained from $\iota(\fD_q(\g))$ by $q$-brackets and division by units, hence is fixed by $w$. By Lemma~\ref{lem:sym}(2) and Proposition~\ref{prop:twins}, $E_{n+1}=X_{-\b}\,\iota(\bK_n)$ and $E_k=X_{\gamma_k}\,\iota(\Psi_k)$, where $\b$ and $\gamma_k$ are supported on the non-symmetric vertices, so $w$ also fixes $E_1,\dots,E_{n+1}$.

Next we consider the symmetric variables $X_{c_i}$. Let $y:=w(X_{c_0})$ and $z:=yX_{c_0}\inv$. Note that $y$ has the same commutation relations as $X_{c_0}$ with the non-symmetric variables and with $E_{n+1}=X_{\vec{c}}$ since they are $W$-invariant. Hence $z$ commutes with $X_\l$ for any $\l$ in the lattice $L$ spanned by $\vec{c}$ and the $\vec{e}_v$ with $v$ non-symmetric.

We claim that $L^\perp$ is contained in the radical of the form. Let $\mu\in L^\perp$, so that $(\mu,\vec{e}_v)=0$ for any non-symmetric $v$. Since the symmetric vertices have the same arrows to the non-symmetric vertices and no arrows among themselves, $(\mu,\vec{e}_{c_j})$ does not depend on $j$, and summing over $j$ gives $(\mu,\vec{e}_{c_j})=\frac{1}{n+1}(\mu,\vec{c})=0$. By Lemma~\ref{lem:centralizer}, $z$ is a quotient of elements in the span of central monomials, hence $z$ is central.

With $t_j=X_{c_j}X_{c_0}\inv$ as in \eqref{Eku}, we have $E_k=X_{c_0}^k\s_k(t_0,\dots,t_n)$. Applying $w$ to
$$\sum_{k=0}^{n+1}(-1)^kE_k\,X_{c_0}^{n+1-k}=\prod_{j=0}^n\big(X_{c_0}-X_{c_j}\big)=0$$
and substituting $y=zX_{c_0}$, we obtain $X_{c_0}^{n+1}\prod_j(z-t_j)=0$. Since $\bT_q^\bQ$ is a skew field, $z=t_j$ for some $j$, that is, $w(X_{c_0})=X_{c_j}$. The same argument applies to every $c_i$, so $w(X_{c_i})=X_{c_{\sigma_w(i)}}$ for a permutation $\sigma_w\in S_{n+1}$, as $w$ is injective. Since the cluster variables of $\bQ$ generate $\bT_q^{\bQ}$, we get $w=\tau_{\sigma_w}$, and the assignment $w\mapsto\sigma_w$ is a homomorphism. It is injective since $W$ acts faithfully on $\bT_q^{\bD(\bi_0)}$ \cite[Thm.~3.13]{IIO} (see also \cite{Shen}), and hence bijective since both groups have order $(n+1)!$.

Finally we identify the action of $W$. Let $i\in I$, $\sigma:=\sigma_{s_i}$ and $\tau:=(c_{i-1}\,c_i)$, viewed as permutations of $\{0,\dots,n\}$. For any $\l\in\R^n$, put $\l_{\leq j}:=\l_1+\dots+\l_j$ for $j=0,\dots,n$. By the ordering of the symmetric vertices in Section~\ref{sec:Qsfsym}, $X_{c_k}X_{c_l}\inv$ has central parameter $4(\l_{\leq k}-\l_{\leq l})$ under $\pi_\l^{\bQ}$ for any $k,l$. On the other hand, $s_i$ acts on the puncture by changing the flat section $B_p$ \cite[Sec.~4.1]{Shen}, \cite{GS}, hence on the Cartan part of its monodromy by the simple reflection. Since $\pi_\l^\bQ$ is unitarily equivalent to $\pi_\l$, for any central monomial $C$ of $\cX_q^\bQ$,
$$\pi_\l^\bQ\big(s_i(C)\big)=\pi_{s_i\l}^\bQ(C),\tab (s_i\l)_j:=\l_j-a_{ij}\l_i.$$
For any $j\in I$ we have $(s_i\l)_j=\l_{\leq\tau(j)}-\l_{\leq\tau(j-1)}$. Applying this to $C=X_{c_j}X_{c_{j-1}}\inv$, so that $s_i(C)=X_{c_{\sigma(j)}}X_{c_{\sigma(j-1)}}\inv$ by the above, we obtain
$$\l_{\leq\sigma(j)}-\l_{\leq\sigma(j-1)}=\l_{\leq\tau(j)}-\l_{\leq\tau(j-1)}$$
as linear forms in $\l$. Since $\l_{\leq1},\dots,\l_{\leq n}$ are linearly independent and $\l_{\leq0}=0$, a nonzero difference $\l_{\leq a}-\l_{\leq b}$ determines $a$ and $b$. Hence $\sigma(j)=\tau(j)$ for any $j=0,\dots,n$, that is, $\sigma=\tau$. For $i=n$, this agrees with Example~\ref{ex:sn}.
\end{proof}

Finally, we conclude that every $W$-invariant element of the skew field $\bT_q^{\bQ}$ is a rational expression in $\fD_q(\g)$, made explicit by Theorem~\ref{Thm:main:alg} and Proposition~\ref{prop:twins}. We begin with Faith's lemma.
\begin{Lem}[{\cite{Faith}}]\label{lem:Faith} Let $G$ be a finite group of automorphisms of $\cX_q^\bQ$. Then $(\cX_q^\bQ)^G$ is an Ore domain, and the action of $G$ extends to $\bT_q^\bQ$ with $(\bT_q^\bQ)^G=\mathrm{Frac}\big((\cX_q^\bQ)^G\big)$.
\end{Lem}
This holds in \cite{Faith} for any Ore domain in place of $\cX_q^\bQ$, which is a Noetherian domain, hence Ore.

\begin{Cor}\label{cor:frac} The subalgebra $(\cX_q^{\bQ})^W$ of $W$-invariants of the quantum torus algebra of $\bQ$ is generated by the non-symmetric cluster variables and their inverses together with $E_1,\dots,E_n,E_{n+1}^{\pm1}$, and $(\bT_q^{\bQ})^W=\mathrm{Frac}\big((\cX_q^{\bQ})^W\big)$ is the skew subfield of $\bT_q^{\bQ}$ generated by $\iota(\fD_q(\g))$.
\end{Cor}
\begin{proof}
By Theorem~\ref{thm:Weyl}, $W$ acts on $\cX_q^{\bQ}$ by the $\tau_\sigma$, $\sigma\in S_{n+1}$. We let $\sigma$ act on $\L_\bQ$ by $\vec{e}_{c_j}\mapsto\vec{e}_{c_{\sigma(j)}}$, fixing $\vec{e}_v$ for any non-symmetric $v$. Write any $\l\in\L_\bQ$ as $\l=\l'+\l''$ with $\l'$ supported on the non-symmetric vertices and $\l''$ on the symmetric ones, so that $\sigma(\l)=\l'+\sigma(\l'')$. Since $\sigma$ preserves the form, $\tau_\sigma(X_\l)=X_{\sigma(\l)}$. Moreover $(\l',\sigma(\l''))=(\l',\l'')$, since $(\l',\vec{e}_{c_j})$ does not depend on $j$. Hence by \eqref{XlXm}, $X_\l=q^{(\l',\l'')}X_{\l'}X_{\l''}$ and $X_{\sigma(\l)}=q^{(\l',\l'')}X_{\l'}X_{\sigma(\l'')}$.

It follows that an element of $\cX_q^{\bQ}$ is $W$-invariant if and only if it is of the form $\sum_{\l'}X_{\l'}\,g_{\l'}$, where each $g_{\l'}$ is a symmetric Laurent polynomial in the commuting variables $X_{c_0},\dots,X_{c_n}$, that is, a polynomial in $E_1,\dots,E_n,E_{n+1}^{\pm1}$. This proves the first statement.

Let $\mathbb{D}$ be the skew subfield of $\bT_q^{\bQ}$ generated by $\iota(\fD_q(\g))$. By Lemma~\ref{lem:Faith}, $(\bT_q^{\bQ})^W=\mathrm{Frac}\big((\cX_q^{\bQ})^W\big)$, so every element of $(\bT_q^{\bQ})^W$ is of the form $ab\inv$ with $a,b\in(\cX_q^{\bQ})^W$. By Theorem~\ref{Thm:main:alg} and Proposition~\ref{prop:twins}, all generators of $(\cX_q^{\bQ})^W$ lie in $\mathbb{D}$, hence $(\bT_q^{\bQ})^W\sub\mathbb{D}$. Conversely, $\iota(\fD_q(\g))\sub\cO_q(\cX)^W\sub(\bT_q^{\bQ})^W$, which is a skew field, hence $\mathbb{D}\sub(\bT_q^{\bQ})^W$.
\end{proof}
\begin{Rem}\label{rem:Noeth} The algebra $\fD_q(\g)$ is a Noetherian domain, so that $\mathbb{D}$ is the classical skew field of fractions $\mathrm{Frac}(\iota(\fD_q(\g)))$, and Corollary~\ref{cor:frac} reads
\Eq{\big(\bT_q^{\bQ}\big)^W=\mathrm{Frac}\big((\cX_q^{\bQ})^W\big)=\mathrm{Frac}\big(\iota(\fD_q(\g))\big).}
Indeed, the argument of \cite[Cor.~I.6.11]{BrGo} for $\cU_q(\g)$ carries over. By \cite[Prop.~I.6.10]{BrGo} (due to De Concini--Kac), the associated graded algebra of $\cU_q(\g)$ with respect to the PBW filtration is a quantum affine space of dimension $2N+n$ with the $n$ generators $\bK_i$ inverted. For $\fD_q(\g)$, which has the PBW basis $\{\be^{\mathbf{a}}\bK^{\mathbf{b}}\bK'^{\mathbf{d}}\bf^{\mathbf{c}}\}$ with $\mathbf{b},\mathbf{d}\in\Z^n$ \cite[Sec.~2.2]{Shen}, the same filtration gives a quantum affine space of dimension $2N+2n$ with the $2n$ generators $\bK_i,\bK_i'$ inverted. Indeed, the $\bK_i'$ commute with the $\bK_j$ and $q$-commute with the root vectors, while $[\be_i,\bf_i]\propto\bK_i-\bK_i'$ lies in lower filtration degree, as $\bK_i-\bK_i\inv$ does for $\cU_q(\g)$. This associated graded algebra is a Noetherian domain, hence so is $\fD_q(\g)$ by \cite[Lem.~I.12.12, Thm.~I.12.13]{BrGo}.
\end{Rem}

\begin{Cor}[Inverse of Shen's isomorphism]\label{cor:Sheninv}
Any $f\in\cO_q(\cX)^W$ can be written as a finite sum
\Eq{f=\sum_\mu P_\mu(E_1,\dots,E_n,E_{n+1}^{\pm1})\,X_\mu,}
where $\mu$ runs over $\L_\bQ$ supported on the non-symmetric vertices and $P_\mu$ are polynomials with coefficients in $\C(q^{\half})$. Substituting Theorem~\ref{Thm:main:alg} for the non-symmetric cluster variables and Lemma~\ref{lem:sym}(2) and Proposition~\ref{prop:twins} for $E_1,\dots,E_{n+1}$ expresses $\iota\inv(f)$ explicitly as a rational expression in the generators of $\fD_q(\g)$, which is an element of $\fD_q(\g)$ by Theorem~\ref{thm:Shen}.
\end{Cor}
\begin{proof}
Since $f\in\cO_q(\cX)\sub\cX_q^\bQ$ is $W$-invariant, $f\in(\cX_q^\bQ)^W$. By Theorem~\ref{thm:Weyl}, $W$ acts on $\cX_q^\bQ$ only by permuting $c_0,\dots,c_n$, and the $X_{c_j}$ commute with each other and have the same commutation relations with all other cluster variables. Hence, writing $f$ as a Laurent polynomial in the non-symmetric variables with coefficients Laurent polynomials in $X_{c_0},\dots,X_{c_n}$, each coefficient is a symmetric Laurent polynomial in $X_{c_0},\dots,X_{c_n}$, i.e.\ a polynomial in $E_1,\dots,E_n,E_{n+1}^{\pm1}$. By Theorem~\ref{Thm:main:alg} the non-symmetric variables are rational expressions in $\fD_q(\g)$, and by Proposition~\ref{prop:twins}, $E_k=X_{\gamma_k}\iota(\Psi_k)$ for $k\leq n$, where $X_{\gamma_k}$ is the inverse of a monomial in the non-symmetric variables, while $E_{n+1}=X_{-\beta}\iota(\bK_n)$ by Lemma~\ref{lem:sym}(2). Substituting gives $\iota\inv(f)$, which lies in $\fD_q(\g)$ by Theorem~\ref{thm:Shen}.
\end{proof}
\subsection{Examples in low ranks}\label{sec:algrec:ex}
We list the resulting expressions of the non-symmetric cluster variables of $\bQ=\bQ_{sym}$ for $n=1,2,3$ in terms of $\fD_q(\g)$, which give Shen's inverse map explicitly on these vertices. We suppress $\iota$ from the notation, and use the root vectors
\Eq{\bf_{ij}:=[\bf_j,\bf_i]_q,}
with $[\cdot,\cdot]_q$ as in \eqref{qbracket}, where $\bf_i,\bf_j$ may themselves be root vectors. All expressions are verified directly in the quantum torus $\cX_q^{\bQ}$, and none of them involves the generator $\be_n$. Setting $\bK_i'=\bK_i\inv$ gives the corresponding expressions in $\cU_q(\g)$.

For $n=1$, the quiver $\bQ$ has the two frozen vertices $(0,0),(0,1)$, and
\Eq{X_{(0,0)}=\bf,\tab X_{(0,1)}=q\inv\bf\inv\bK'.}
Note that the quiver (mutated from the standard quiver at $2$) does not follow the general pattern of higher rank.
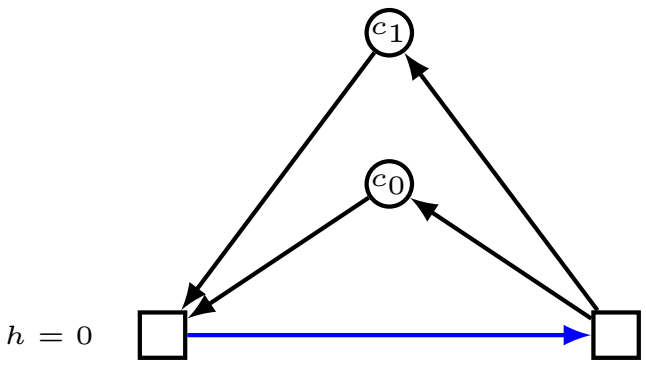
\begin{figure}[H]
\centering
\begin{tikzpicture}[every node/.style={inner sep=0, minimum size=0.3cm, thick}, x=1.5cm, y=1cm]
\node (1) at (0,0)[draw]{};
\node (3) at (2,0)[draw]{};
\node (2) at (1,1)[draw,circle]{\tiny$c_0$};
\node (4) at (1,2)[draw,circle]{\tiny$c_1$};
\drawpath{1,3}{thick, blue}
\drawpath{3,4,1}{thick}
\drawpath{3,2,1}{thick}
\node at (-0.5,0) {\tiny $h=0$};
\end{tikzpicture}
\caption{$\bQ_{sym}$ for $n=1$.}
\end{figure}
For $n=2$, note that $\bf_{21}=q^{-\half}\bf_1\bf_2-q\inv\bf_{12}$ in the PBW basis $\be_1^{a}\bK^{b}\bK'^{d}\bf_1^{c_1}\bf_{12}^{c_2}\bf_2^{c_3}$. The elements $\bf_2$, $\bf_{21}$ and $\bf_{12}$ are mapped to the single cluster monomials $X_{(-1,0)}$, $X_{(-1,0),(0,0)}$ and $X_{(-1,0),(0,0),(0,1)}$ respectively, which makes them natural denominators. The seven non-symmetric cluster variables are the left fractions
{\small\Eq{
X_{(-1,0)}&=\bf_2,\nonumber\\
X_{(-1,1)}&=q\inv\bf_2\inv\bK_2',\nonumber\\
X_{(0,0)}&=\bf_2\inv\big(q\inv\bf_1\bf_2-q^{-\frac32}\bf_{12}\big)=q^{-\half}\bf_2\inv\bf_{21},\nonumber\\
X_{(0,1)}&=\bf_{21}\inv\bf_{12},\\
X_{(0,2)}&=q^{-\half}\bf_{12}\inv\bK_1'\bf_2,\nonumber\\
X_{(1,1)}&=(\bf_2\bf_{21})\inv\big(q\inv\bf_{12}\bf_2-q^{-\half}\bf_1\bf_2^2-q\inv\bK_1\bK_1'^{-1}\bf_{12}\bf_2\nonumber\\
&\qquad-q^{\half}\be_1\bK_1'^{-1}\bf_{12}^2+q^2\be_1\bK_1'^{-1}\bf_1\bf_{12}\bf_2\big),\nonumber\\
X_{(1,0)}&=B\inv\,\bf_2\bf_{12}\bK_1,\nonumber
}}
where
\Eq{B:=\bK_1'\bf_{12}\bf_2-q^{\half}\bK_1'\bf_1\bf_2^2-\bK_1\bf_{12}\bf_2-q^{-\half}\be_1\bf_{12}^2+q\,\be_1\bf_1\bf_{12}\bf_2}
satisfies $X_{(0,0),(0,2),(1,1)}=(\bf_2\bf_{12})\inv B$, and $X_{(1,0)}=X_{(0,0),(0,2),(1,1)}\inv\bK_1$.

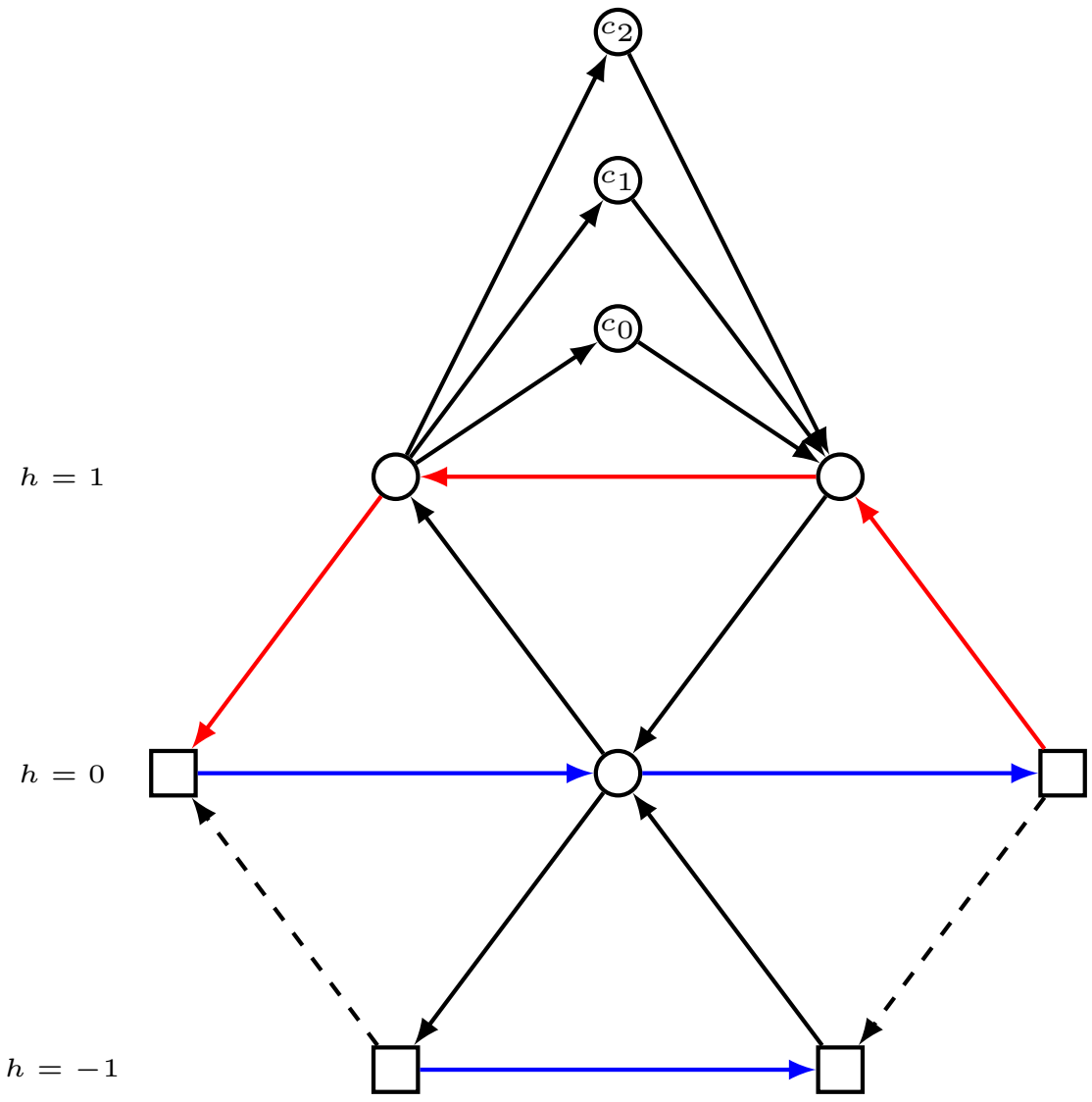
\begin{figure}[H]
\centering
\begin{tikzpicture}[every node/.style={inner sep=0, minimum size=0.3cm, thick}, x=1.5cm, y=1cm]
\node (1) at (-2,3)[draw]{};
\node (2) at (-1,5)[draw,circle]{};
\node (3) at (0,6)[draw,circle]{\tiny$c_0$};
\node (4) at (1,5)[draw,circle]{};
\node (5) at (2,3)[draw]{};
\node (6) at (-1,1)[draw]{};
\node (7) at (0,3)[draw,circle]{};
\node (8) at (1,1)[draw]{};
\node (9) at (0,8)[draw,circle]{\tiny$c_2$};
\node (10) at (0,7)[draw,circle]{\tiny$c_1$};
\drawpath{1,7,5}{thick, blue}
\drawpath{6,8}{thick, blue}
\drawpath{5,4,2,1}{thick, eone}
\drawpath{4,7,2}{thick}
\drawpath{8,7,6}{thick}
\drawpath{2,3,4}{thick}
\drawpath{2,10,4}{thick}
\drawpath{2,9,4}{thick}
 \path(6) edge[->, dashed, thick] (1);
 \path(5) edge[->, dashed, thick] (8);
\node at (-2.5,5) {\tiny $h=1$};
\node at (-2.5,3) {\tiny $h=0$};
\node at (-2.5,1) {\tiny $h=-1$};
\end{tikzpicture}
\caption{$\bQ_{sym}$ for $n=2$.}
\end{figure}
For $n=3$, the elements
\Eq{\bf_3,\ \bf_{32},\ \bf_{23},\ \bf_{(32)1},\ \bf_{1(23)},\tab \Delta:=\frac{q\,\bf_{12}\bf_{23}-q\inv\bf_{23}\bf_{12}}{q-q\inv}}
are mapped to the single cluster monomials $X_{(-2,0)}$, $X_{(-2,0),(-1,0)}$, $X_{(-2,0),(-1,0),(-1,1)}$, $X_{(-2,0),(-1,0),(0,0)}$, $X_{(-2,0),(-1,0),(-1,1),(0,0),(0,1),(0,2)}$ and $X_{(-2,0),(-1,0)^2,(-1,1),(0,0),(0,1)}$ respectively. The nine variables of the lower triangle are
\Eq{
X_{(-2,0)}&=\bf_3, & X_{(-2,1)}&=q\inv\,\bf_3\inv\bK_3',\nonumber\\
X_{(-1,0)}&=q^{-\half}\,\bf_3\inv\bf_{32}, & X_{(-1,1)}&=\bf_{32}\inv\bf_{23}, \nonumber\\
X_{(-1,2)}&=q^{-\frac32}\,\bf_{23}\inv\bf_3\bK_2', & X_{(0,0)}&=q^{-\half}\,\bf_{32}\inv\bf_{(32)1},\nonumber\\
X_{(0,1)}&=q^{-\half}\,(\bf_{23}\bf_{(32)1})\inv\bf_3\Delta, & X_{(0,2)}&=q^{-\half}\,(\bf_3\Delta)\inv\bf_{32}\bf_{1(23)},\nonumber\\
X_{(0,3)}&=q^{-\frac32}\,\bf_{1(23)}\inv\bf_{23}\bK_1'.
}
For the upper triangle, put
\Eq{
D_{1,2}&:=\bf_{23}\bf_{(32)1}\bK_1',\nonumber\\
N_{1,2}&:=q^{-\half}\bf_{(32)1}\bf_{1(23)}\be_1-q\inv\bf_{23}\bf_{(32)1}\bK_1'-\bf_{32}\bf_{1(23)}\bK_1,\nonumber\\
D_Y&:=\bf_{32}\bf_{23}\Delta,\\
N_Y&:=\bf_{32}\bf_{23}\Delta\be_2-q^{-\half}\bf_3\bf_{32}\Delta\bK_2'-q\inv\bf_{32}^2\bf_{1(23)}\bK_2'-q^{\half}\bf_3\bf_{23}\Delta\bK_2-q\,\bf_{23}^2\bf_{(32)1}\bK_2,\nonumber\\
Z&:=(\bf_{32}\bf_{1(23)}\bK_2')\inv\bf_{23}\Delta,\tab \Phi:=(\bf_{32}^2\bf_{1(23)}\bK_2')\inv\bf_{23}^2\bf_{(32)1}\bK_2,\nonumber
}
and $Y:=D_Y\inv N_Y$. Then the five variables of the upper triangle are
\Eq{
X_{(1,2)}&=D_{1,2}\inv N_{1,2},\nonumber\\
X_{(1,0)}&=q\inv N_{1,2}\inv\,\bf_{32}\bf_{1(23)}\bK_1,\nonumber\\
X_{(1,1)}&=(\bf_{32}\bf_{1(23)}\bK_2' N_{1,2})\inv\,\bf_{23}^2\bf_{(32)1}\Delta\bK_1'\,(q-q\inv)\inv[Y,X_{(1,2)}],\\
X_{(2,1)}&=q\inv X_{(1,1)}\inv Z\,Y-q\inv-q\inv X_{(1,1)}\inv\Phi X_{(1,1)}\inv,\nonumber\\
X_{(2,0)}&=q^{-2}X_{(2,1)}\inv X_{(1,1)}^{-2}\,\Phi.\nonumber
}
These follow the procedure of Proposition~\ref{prop:stage2}: $Y$ is the element obtained from $\be_2$ by the prefix and suffix rules, $X_{(1,2)}$ and $X_{(2,1)}$ come from $\be_1$ and $\be_2$, and $X_{(1,0)}$ and $X_{(2,0)}$ from $\bK_1$ and $\bK_2$. Together with Proposition~\ref{prop:twins} for the symmetric vertices, this describes the inverse of Shen's isomorphism on the symmetric seed.

\begin{figure}[H]
\centering
\begin{tikzpicture}[scale=0.7,every node/.style={inner sep=0, minimum size=0.2cm, thick}, x=1.5cm, y=1cm]
\node (1) at (0,0)[draw]{};
\node (2) at (2,0)[draw,circle]{};
\node (3) at (4,0)[draw,circle]{};
\node (4) at (6,0)[draw]{};
\node (5) at (1,-2)[draw]{};
\node (6) at (3,-2)[draw, circle]{};
\node (7) at (5,-2)[draw]{};
\node (8) at (2,-4)[draw]{};
\node (9) at (4,-4)[draw]{};
\node (10) at (1,2)[draw,circle]{};
\node (11) at (3,2)[draw,circle]{};
\node (12) at (5,2)[draw,circle]{};
\node (13) at (2,4)[draw,circle]{};
\node (14) at (4,4)[draw,circle]{};
\node (15) at (3,5)[draw,circle]{\tiny$c_0$};
\node (16) at (3,6)[draw,circle]{\tiny$c_1$};
\node (17) at (3,7)[draw,circle]{\tiny$c_2$};
\node (18) at (3,8)[draw,circle]{\tiny$c_3$};
\node at (-0.5,4) {\tiny $h=2$};
\node at (-0.5,2) {\tiny $h=1$};
\node at (-0.5,0) {\tiny $h=0$};
\node at (-0.5,-2) {\tiny $h=-1$};
\node at (-0.5,-4) {\tiny $h=-2$};
\drawpath{1,2,3,4}{thick,blue}
\drawpath{5,6,7}{thick,blue}
\drawpath{8,9}{thick,blue}
\drawpath{9,6,2,10,14}{thick}
\drawpath{14,12,3,6,8}{thick}
\drawpath{4,12}{thick,eone}
\drawpath{12,10}{thick,bend right=12,eone}
\drawpath{10,1}{thick,eone}
\drawpath{7,3,11,14}{thick, etwo}
\drawpath{14,13}{thick, bend right = 8, etwo}
\drawpath{14,13}{thick, bend left = 8, etwo}
\drawpath{13,11,2,5}{thick, etwo}
\drawpath{8,5,1}{thick, dashed}
\drawpath{4,7,9}{thick, dashed}
\drawpath{13,15,14}{thick}
\drawpath{13,16,14}{thick}
\drawpath{13,17,14}{thick}
\drawpath{13,18,14}{thick}
\end{tikzpicture}
\caption{$\bQ_{sym}$ for $n=3$.}
\end{figure}
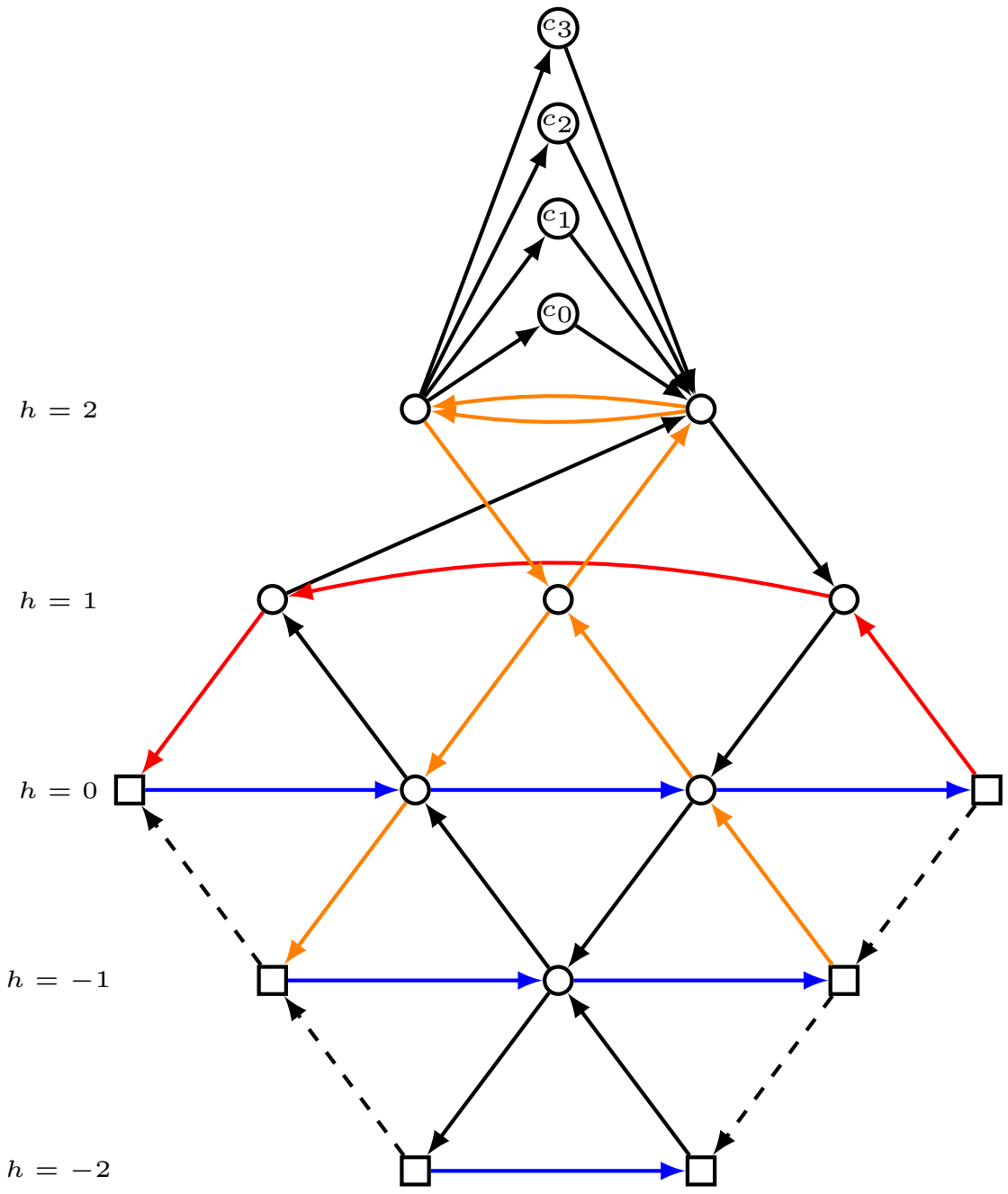

\subsection{Computability}\label{sec:compute}
By Corollary~\ref{cor:Sheninv}, the inverse of Shen's isomorphism is explicit in the symmetric seed. This should be compared with the standard seed, where the triangular reduction in the proof of injectivity of $\iota$ in \cite{SS1} also recovers the PBW form of an element of $\iota(\fD_q(\g))$ from its image, provided that it is a Laurent polynomial lying in $\cO_q(\cX)^W$. However, this condition is not clear a priori, and the triangular reduction has to be done case by case, depending on the image. In the symmetric seed, the form of the elements of $\cO_q(\cX)^W$ is given by the description above. In practice, the PBW form of $\iota\inv(f)$ is obtained from its Laurent expansion by solving a finite linear system over $\Q(q^{\half})$: after multiplying by a power of the central element $\prod_i \bK_i\bK_i'$, it lies in the image of the finite span of PBW monomials of the corresponding weight without inverse Cartan generators \cite[Lem.~5.9, Thms.~5.12, 5.13]{Shen}. In the examples of Section~\ref{sec:algrec:ex} the numerators have at most five PBW terms in rank two, while in rank three the elements $X_{(1,1)},X_{(2,1)},X_{(2,0)}$ are already nested fractions. Example~\ref{ex:A6sink} below shows the PBW form of a cluster monomial in type $A_6$.

\begin{Ex}\label{ex:A6sink}
Let $n=6$ and consider the cluster monomial $X_u$ of $\bQ$ with
\Eq{u=\vec{e}_{(0,0)}+\sum_{m=1}^{5}\vec{e}_{(1,m)}+2\sum_{h=1}^{4}\vec{e}_{(-h,0)}-2\,\vec{e}_{(-5,1)},}
which consists of the vertices $(1,1),\dots,(1,5)$ of the first row of the upper triangle together with frozen vertices of the lower triangle. One checks that $(u,\vec{e}_k)\leq0$ for any mutable $k$, so that $X_u$ is a standard monomial by Lemma~\ref{stdmon}. Since it involves no symmetric vertex, $X_u\in\cO_q(\cX)^W$. For $1\leq i\leq j\leq 6$, consider the root vectors
\Eq{
\bf_{[i,j]}&:=[\bf_i,[\bf_{i+1},\dots,[\bf_{j-1},\bf_j]_q\dots]_q]_q,\nonumber\\
\be_{[i,j]}&:=[\be_i,[\be_{i+1},\dots,[\be_{j-1},\be_j]_{q\inv}\dots]_{q\inv}]_{q\inv},\tab [A,B]_{q\inv}:=\frac{q^{-\half}AB-q^{\half}BA}{q-q\inv},
}
with $\bf_{[i,i]}=\bf_i$ and $\be_{[i,i]}=\be_i$, so that $\bf_{[i,i+1]}=\bf_{i+1,i}$ in the notation of Section~\ref{sec:algrec:ex}. We also set $\bf_{[i,i-1]}=\be_{[i,i-1]}:=1$ and $\bf_{[i,j]}:=0$ for $j<i-1$, and
\Eq{\bK_{<a}:=\bK_1\cdots\bK_{a-1},\tab \bK'_{\leq b}:=\bK_1'\cdots\bK_b'.}
Then the preimage of $X_u$ under Shen's isomorphism is
\Eq{\iota\inv(X_u)=\sum_{b=0}^{5}\sum_{a=1}^{b+1}&(-1)^{\delta_{a,b+1}}q^{s_{a,b}}\big(\bf_{[1,b]}\bf_{[2,6]}-q^{d_b}\bf_{[1,6]}\bf_{[2,b]}\big)\nonumber\\
&\times\bf_{[a,6]}\,\bK_{<a}\,(\bK'_{\leq b})\inv\bK_6'^{-2}\,\be_{[a,b]},}
where $d_1=\frac12$ and $d_b=1$ for $b\geq2$, and the exponents $s_{a,b}$ are given by
\begin{center}
\renewcommand{\arraystretch}{1.2}
\begin{tabular}{c|cccccc}
$s_{a,b}$ & $a=1$ & $2$ & $3$ & $4$ & $5$ & $6$\\\hline
$b=0$ & $-\frac{13}{2}$ &&&&&\\
$1$ & $-\frac{15}{2}$ & $-4$ &&&&\\
$2$ & $-\frac{15}{2}$ & $-\frac92$ & $-3$ &&&\\
$3$ & $-\frac{13}{2}$ & $-\frac72$ & $-\frac52$ & $-1$ &&\\
$4$ & $-\frac{11}{2}$ & $-\frac52$ & $-\frac32$ & $-\frac12$ & $1$ &\\
$5$ & $-\frac52$ & $\frac12$ & $\frac32$ & $\frac52$ & $\frac72$ & $3$
\end{tabular}
\end{center}
For $b=0$ the bracket reduces to $\bf_{[2,6]}$, so the expression consists of $41$ terms, regrouped from $125$ PBW monomials, and every coefficient is of the form $\pm q^{\frac{k}{2}}$. The term $(a,b)=(1,5)$, the unique one whose $\be$-part $\be_{[1,5]}$ has the maximal weight $\alpha_1+\dots+\alpha_5$, corresponds to the recovery of the first row of the upper triangle in Proposition~\ref{prop:stage2}.
\end{Ex}
\section{Affiliation of Weyl operators}\label{sec:analytic}
Throughout this section we fix the generating set
\Eq{\label{cE}\cE:=\{\be_i\}_{i=1}^{n-1}\cup\{\bf_i,\bK_i\}_{i=1}^n\sub\cU_q(\g),}
which omits $\be_n$ and the $\bK_i'$. By Section~\ref{sec:algrec}, every non-symmetric cluster variable of the symmetric seed $\bQ_{sym}$ is recovered from the images $\iota(\bg)$, $\bg\in\cE$, and the inverses $K_i\inv$ by \emph{polynomial} expressions in the previously recovered cluster variables and their inverses. Here the generators $\iota(\bK_i')$ used in Theorem~\ref{Thm:main:alg} are replaced by $(K_iK_i')K_i\inv$, and the central monomial $K_iK_i'$ acts by $\pi_\l(K_iK_i')=1$.

We now prove the strong irreducibility of $\cP_\l$, working with its realization $\pi_\l^{\bQ_{sym}}$ in the symmetric seed given by Definition~\ref{def:posrepQ}. We show that the Weyl unitaries $e^{\bi tu_j},e^{\bi tp_j}$ lie in the von Neumann algebra $\fM_\l$ of Definition~\ref{def:strongirr}, and conclude by Proposition~\ref{prop:criterion}.

We first record three general results. In Propositions~\ref{prop:utran}--\ref{prop:polyaff}, $\fM\sub\cB(\cH)$ is an arbitrary von Neumann algebra and $\pi$ is an irreducible polarization of $\cX_q^\bQ$ on $\cH=L^2(\R^M)$, where $\rank(\bQ)=2M$.
\begin{Prop}\label{prop:utran} If $U\in\cB(\cH)$ is unitary, then $U\fM U^*$ is a von Neumann algebra and
\Eq{U\fM'U^* = (U\fM U^*)'.}
\end{Prop}
\begin{proof} For any $\Psi\in\cB(\cH)$, $\Psi X=X\Psi$ for all $X\in\fM$ if and only if
$$(U\Psi U^*)(U X U^*) = (U X U^*)(U \Psi U^*)\tab\mbox{for all $X\in\fM$}.$$
\end{proof}
Let $\cL$ be the $2M$-dimensional real vector space of linear forms in $u_1,\dots,u_M$ and $p_1,\dots,p_M$. By Lemma~\ref{polaru}, the Weyl part $\mu\mapsto\ell_\mu$ extends to a linear surjection $\L_\bQ\ox\R\to\cL$ with kernel $\L_\bQ^0\ox\R$.
\begin{Prop}\label{prop:fullrank} Define
\Eq{\cL_\fM&:=\{\ell\in \cL\;:\; e^{\bi t\ell}\in \fM\mbox{ for all $t\in\R$}\},\nonumber\\
\G_\fM&:=\{\mu\in \L_\bQ\;:\; \pi(X_\mu)\mbox{ is affiliated with $\fM$}\}.}
Then $\cL_\fM$ is a real subspace of $\cL$. If $\G_\fM$ spans $(\L_\bQ\ox\R)/(\L_\bQ^0\ox\R)$ over $\R$, then $\cL_\fM=\cL$ and $\G_\fM=\L_\bQ$. In particular the Weyl unitaries $e^{\bi tu_j}, e^{\bi t p_j}$, $t\in\R$, $j=1,\dots,M$, lie in $\fM$.
\end{Prop}
\begin{proof}
The set $\cL_\fM$ is closed under real scalars. If $\ell,\ell'\in\cL_\fM$, then by the Weyl relations \eqref{weylrel}, $e^{\bi t(\ell+\ell')}$ equals $e^{\bi t\ell}e^{\bi t\ell'}$ up to a scalar phase, so $\ell+\ell'\in\cL_\fM$.

By Lemma~\ref{lem:affil}(2), $\pi(X_\mu)$ is affiliated with $\fM$ if and only if
$$\pi(X_\mu)^{\bi t} = e^{2\pi\bi bt\h_\mu}e^{2\pi\bi bt\ell_\mu}\in \fM\tab\mbox{for all $t\in\R$},$$
i.e.\ if and only if $\ell_\mu\in\cL_\fM$, since $\h_\mu\in\R$ is a scalar. If $\G_\fM$ spans $(\L_\bQ\ox\R)/(\L_\bQ^0\ox\R)$, its image under $\mu\mapsto\ell_\mu$ spans $\cL$, so $\cL_\fM=\cL$ and hence $\G_\fM=\L_\bQ$. The coordinate forms $u_j,p_j$ lie in $\cL=\cL_\fM$.
\end{proof}
\begin{Prop}\label{prop:polyaff} Let $Y_1, \dots, Y_m$ be self-adjoint operators on $\cH$ affiliated with $\fM$, and let $\cW\sub\cH$ be a dense subspace contained in every $\Dom Y_j$ and invariant under every $Y_j$. Let $P$ be a noncommutative polynomial in $m$ variables with complex coefficients, and let $P(\bY):=P(Y_1,\dots,Y_m)$ be the sum of its monomials on the natural domain \eqref{STdom}.

If $P(\bY)|_\cW$ is essentially self-adjoint, then its closure $\over{P(\bY)|_\cW}$ is affiliated with $\fM$.
\end{Prop}
\begin{proof} Let $P^\dagger$ denote the polynomial with complex-conjugated coefficients and each monomial reversed. Let $\cD$ be the intersection of the natural domains of all monomials occurring in $P(\bY)$ and $P^\dagger(\bY)$. Then $\cW\sub \cD$, so $\cD$ is dense, and by moving the factors one at a time, $\<P(\bY)\xi,\eta\>=\<\xi,P^\dagger(\bY)\eta\>$ for any $\xi,\eta\in\cD$. Hence
$$S:=\half\big(P(\bY)+P^\dagger(\bY)\big),\tab\Dom S=\cD,$$
is symmetric. For any $\xi,\eta\in \cW$, symmetry of $P(\bY)|_\cW$ gives
$$\<\xi,P^\dagger(\bY)\eta\>=\<P(\bY)\xi,\eta\>=\<\xi,P(\bY)\eta\>,$$
and density of $\cW$ gives $P^\dagger(\bY)\eta=P(\bY)\eta$. Thus $P(\bY)|_\cW\sub S$, and $\over{S}=\over{P(\bY)|_\cW}$ by Lemma~\ref{lem:sandwich}.

Let $U\in \fM'$ be unitary. By Lemma~\ref{lem:affil}(1), $UY_j U^*=Y_j$ and $U\Dom Y_j = \Dom Y_j$ for each $j$. Induction on word length gives $U\cD=\cD$ and $USU^*=S$. Since unitary conjugation commutes with closure,
$$U\,\over{P(\bY)|_\cW}\,U^*=U\over{S}U^*=\over{USU^*}=\over{S}=\over{P(\bY)|_\cW},$$
so $\over{P(\bY)|_\cW}$ is affiliated with $\fM$ by Lemma~\ref{lem:affil}(1).
\end{proof}

We now state and prove the main theorem.
\begin{Thm}\label{thm:main} For every $\l$, the positive representation $\cP_\l$ of $\cU_q(\sl(n+1,\R))$ is strongly irreducible.
\end{Thm}
\begin{proof} Let $\fM_\l^\circ\sub\fM_\l$ be the von Neumann algebra generated by the unitaries
$$\pi_\l(\bg)^{\bi t},\tab \bg\in\cE,\ t\in\R.$$
Then $\fM_\l'\sub (\fM_\l^\circ)'$, so it suffices to show $(\fM_\l^\circ)'=\C\cdot 1$.

The symmetric seed $\bQ_{sym}$ is obtained from $\bD(\bi_0)$ by a sequence of mutations as in Section~\ref{sec:symseed}, and every $\bg\in\cE$ is adapted to this sequence by Proposition~\ref{prop:symadapted}. By Definition~\ref{def:posrepQ} and Theorem~\ref{thm:stone}, $$U_{\bQ_{sym}}\pi_\l(\bg)^{\bi t}U_{\bQ_{sym}}^*=\pi_\l^{\bQ_{sym}}(\bg)^{\bi t},$$ so $U_{\bQ_{sym}}\fM_\l^\circ U_{\bQ_{sym}}^*$ is the von Neumann algebra generated by the unitaries $\pi_\l^{\bQ_{sym}}(\bg)^{\bi t}$, $\bg\in\cE$. By Proposition~\ref{prop:utran} we may therefore work in the seed $\bQ_{sym}$. For the rest of the proof we write $\pi_\l$ for both the polarization $\pi_\l^{\bQ_{sym}}$ of $\cX_q^{\bQ_{sym}}$ and the representation $\pi_\l^{\bQ_{sym}}$, and $\fM_\l^\circ$ for the von Neumann algebra generated by the unitaries $\pi_\l(\bg)^{\bi t}$ with $\bg\in\cE$.

The quiver $\bQ_{sym}$ has $2N+2n$ vertices and rank $2N$. As in the proof of Lemma~\ref{lem:casratio}, the exponents of the central monomials $X_{c_i}X_{c_{i-1}}\inv$ and $K_iK_i'$, $i=1,\dots,n$, span its rational radical. Let $\L^{ns}\sub\L_{\bQ_{sym}}$ be the sublattice spanned by $\vec{e}_i$ for the $2N+n-1$ non-symmetric vertices $i\neq c_0,\dots,c_n$. Modulo $\L^{ns}$, the ratios $X_{c_i}X_{c_{i-1}}\inv$ give $\vec{e}_{c_i}-\vec{e}_{c_{i-1}}$, which span the hyperplane of $\bigoplus_{j=0}^n\R\vec{e}_{c_j}$ of vectors with coefficient sum $0$. The monomials $K_iK_i'$ for any $i\neq n$ do not involve the symmetric vertices, while $K_nK_n'$ gives $\vec{e}_{c_0}+\cdots+\vec{e}_{c_n}$ by Lemma~\ref{lem:sym}(2), which lies outside this hyperplane.
Hence $\L^{ns}$ spans $(\L_{\bQ_{sym}}\ox\R)/(\L^0_{\bQ_{sym}}\ox\R)$, and by Proposition~\ref{prop:fullrank} applied to $\fM=\fM_\l^\circ$, it remains to show that $\pi_\l(X_i)$ is affiliated with $\fM_\l^\circ$ for every non-symmetric vertex $i$.

By Theorem~\ref{Thm:main:alg}, there is an ordering $i_1,\dots,i_{2N+n-1}$ of the non-symmetric vertices and noncommutative polynomials $P_2,\dots,P_{2N+n-1}$ with coefficients in $\Z[q^{\pm\half},(q-q\inv)\inv]$, which can be evaluated at $q=e^{\pi\bi b^2}$ since $q-q\inv=2\bi\sin\pi b^2\neq0$, such that in $\bT_q^{\bQ_{sym}}$, for any $k=2,\dots,2N+n-1$,
\Eq{\label{Pk}X_{i_k}=P_k\big(\{\iota^{\bQ_{sym}}(\bg)\}_{\bg\in\cE},\{\iota^{\bQ_{sym}}(\bK_i')\}_{i=1}^n,X_{i_1}^{\pm1}, \dots, X_{i_{k-1}}^{\pm1}\big).}
We show by induction on $k$ that $\pi_\l(X_{i_k})$ is affiliated with $\fM_\l^\circ$. By construction $X_{i_1}=\iota^{\bQ_{sym}}(\bf_n)$ is a single cluster variable of $\bQ_{sym}$, hence $\pi_\l(X_{i_1})=\pi_\l(\bf_n)$ by Corollary~\ref{cor:posrepQ}, and it is affiliated with $\fM_\l^\circ$ by definition. Assume that $\pi_\l(X_{i_j})$ is affiliated with $\fM_\l^\circ$ for all $j<k$, and consider the family
$$\cY_k:=\{\pi_\l(\bg)\}_{\bg\in\cE}\cup \{\pi_\l(K_i)\inv\}_{i=1}^n\cup \{\pi_\l(X_{i_j})^{\pm1}\}_{j<k}.$$
Each member of $\cY_k$ is strictly positive and self-adjoint by Definitions~\ref{def:posrepQ} and \ref{posrepX}, and is affiliated with $\fM_\l^\circ$ by the definition of $\fM_\l^\circ$, the induction hypothesis and Lemma~\ref{lem:affil}(2). By Corollary~\ref{cor:posrepQ} and Lemma~\ref{lem:gauss}, $\cW$ lies in the domain of every member of $\cY_k$ and is invariant under it, and on $\cW$ each $\pi_\l(\bg)$, $\bg\in\cE$, acts by $\iota^{\bQ_{sym}}(\bg)$ in the representation of $\cX_q^{\bQ_{sym}}$ on $\cW$. Since $\pi_\l$ is group-like, $\pi_\l(\bK_i')=\pi_\l(\bK_i)\inv$, which acts on $\cW$ by $\iota^{\bQ_{sym}}(\bK_i')$. Therefore \eqref{Pk} gives
$$P_k(\cY_k)|_{\cW}=\pi_\l(X_{i_k})|_{\cW}.$$
Since $\cW$ is a core for $\pi_\l(X_{i_k})$ by Lemma~\ref{lem:gauss}, this operator is essentially self-adjoint with closure $\pi_\l(X_{i_k})$, and Proposition~\ref{prop:polyaff} shows that $\pi_\l(X_{i_k})$ is affiliated with $\fM_\l^\circ$. This completes the induction.

Consequently the Weyl unitaries $e^{\bi tu_j},e^{\bi tp_j}$ lie in $\fM_\l^\circ$. Conjugating back by $U_{\bQ_{sym}}$, the Weyl unitaries of the original realization also lie in $\fM_\l$, and hence $\cP_\l$ is strongly irreducible by Proposition~\ref{prop:criterion}.
\end{proof}

\begin{Rem}\label{rem:moddouble}
Let $\til{\fM}_\l\supset\fM_\l$ be the von Neumann algebra generated by the unitary groups of the generators of the modular double $\cU_{q\til{q}}(\g_\R)$ in $\cP_\l$, namely $\pi_\l(\bg)^{\bi t}$ and $\pi_\l(\til{\bg})^{\bi t}$ for $\bg\in\{\be_i,\bf_i,\bK_i\}_{i\in I}$, where $\pi_\l(\til{\bg}):=\pi_\l(\bg)^{\frac{1}{b^2}}$ \cite{FI, Ip2}. Then $\til{\fM}_\l'\sub\fM_\l'=\C\cdot 1$ by Theorem~\ref{thm:main}. Hence $\cP_\l$ is also strongly irreducible as a representation of the modular double. In fact $\pi_\l(\til{\bg})^{\bi t}=\pi_\l(\bg)^{\bi t/b^2}$, so that $\til{\fM}_\l=\fM_\l$.
\end{Rem}

The proof of Theorem~\ref{thm:main} never uses the symmetric vertices $c_0,\dots,c_n$ individually, nor the generator $\be_n$. It therefore also applies to the degenerate positive representations of \cite{IM}, in which all generalized Casimirs act by zero. Let $\bQ_{sym}^0$ be the skew-symmetrizable seed obtained from $\bQ_{sym}$ by folding the symmetric vertices $c_0,\dots,c_n$ into a single vertex $c$, so that the non-symmetric vertices and the arrows between them are unchanged, and the arrows at $c$ are those of $c_0$ with multiplier $n+1$ \cite{IM}. The degenerate positive representation $\cP^0$ of $\cU_q(\sl(n+1,\R))$ is obtained from an irreducible polarization $\pi^0$ of $\cX_q^{\bQ_{sym}^0}$ \cite[Main Theorem]{IM}, where the generators $\bg\in\cE$, except $\bK_n$, are given by the same expressions as $\iota^{\bQ_{sym}}(\bg)$. Its modular double counterpart $\til{\cP}^0$, obtained by reversing the multiplier of the folding \cite{IM}, also differs from $\cP^0$ only in the generator $\be_n$.

\begin{Cor}\label{cor:zeroCas}
The degenerate positive representation $\cP^0$ of $\cU_q(\sl(n+1,\R))$ with zero generalized Casimirs and its modular double counterpart $\til{\cP}^0$ \cite{IM} are strongly irreducible.
\end{Cor}
\begin{proof}
The folding preserves the non-symmetric vertices and the arrows between them, and every generator in $\cE$ is given by the same expression as in $\bQ_{sym}$, except $\bK_n$, which combines the symmetric variables $X_{c_0},\dots,X_{c_n}$ into $X_c$. In particular the non-symmetric variables still span the lattice modulo the central sublattice, so $\pi^0$ acts on $L^2(\R^N)$, and the proof of Theorem~\ref{thm:main} applies verbatim. This holds for either choice of the multiplier, hence for both $\cP^0$ and $\til{\cP}^0$.
\end{proof}

\appendix
%==============================================================
\section{Auxiliary results on unbounded operators}\label{App:unbdd}
%==============================================================
\begin{Lem}\label{lem:sandwich} Let $T$ be essentially self-adjoint on a dense subspace $\cW$ with closure $Z$. If $S$ is symmetric and $T\subset S$, then $\over{S}=Z$.
\end{Lem}
\begin{proof} We have $S^*\subset T^*=(\over{T})^*=Z^*=Z$. Since $S$ is symmetric, $S\subset S^*$ and $S^*$ is closed, so $\over{S}\subset S^*\subset Z$.

Conversely, $T\subset S$ gives $Z=\over{T}\subset \over{S}$, hence $\over{S}=Z$.
\end{proof}
\begin{Lem}\label{lem:App:spec}
Let $T$ be a self-adjoint operator on $\cH$ and $\Phi\in\cB(\cH)$. Then $\Phi$ commutes with $e^{\bi tT}$ for all $t\in\R$ if and only if $\Phi$ commutes with $f(T)$ for every bounded Borel function $f$, in particular with every spectral projection $\mathbf 1_\Omega(T)$.
\end{Lem}
\begin{proof}
If $\Phi$ commutes with all $\mathbf 1_\Omega(T)$, it commutes with $f(T)$ for every bounded Borel $f$, since $f$ is a uniform limit of simple functions and $\|f(T)-f_n(T)\|\leq\sup|f-f_n|$. Conversely, the set of bounded Borel $f$ with $\Phi f(T)=f(T)\Phi$ contains the trigonometric polynomials and is closed under bounded pointwise limits by dominated convergence, hence contains $C_c(\R)$ and then, by the monotone class theorem, every bounded Borel function.
\end{proof}

\begin{proof}[Proof of Lemma~\ref{lem:affil}]
(1) Every element of a von Neumann algebra $\fN$ is a linear combination of unitaries in $\fN$: a self-adjoint $A\in\fN$ with $\|A\|\leq1$ equals $\half(V+V^*)$ with $V=A+\bi\sqrt{1-A^2}\in\fN$ unitary. Applying this to $\fN=\fM'$, by Definition~\ref{def:vN} a bounded operator lies in $\fM=(\fM')'$ if and only if it commutes with every unitary $U\in\fM'$. Hence $e^{\bi tZ}\in\fM$ for all $t$ if and only if $U e^{\bi tZ}U^*=e^{\bi tZ}$ for all $t$ and all such $U$. By Theorem~\ref{thm:stone}, $U e^{\bi tZ}U^*=e^{\bi tU ZU^*}$, and by the uniqueness part of Theorem~\ref{thm:stone}, equality of the two unitary groups for all $t$ is equivalent to $U ZU^*=Z$, domains included.

(2) By Theorem~\ref{thm:stone}, $Z^{\bi t}=e^{\bi t\log Z}$, $(Z\inv)^{\bi t}=Z^{-\bi t}$ and $(Z^s)^{\bi t}=Z^{\bi st}$, so the unitary groups of $\log Z$, $\log Z\inv=-\log Z$ and $\log Z^s=s\log Z$ coincide up to reparametrization of $t$. Hence $\log Z$, $Z\inv$ and $Z^s$ $(s\neq0)$ are affiliated with $\fM$ if and only if $Z^{\bi t}\in\fM$ for all $t$. Finally, $Z$ and $\log Z$ are Borel functions of each other, so the von Neumann algebras generated by $\{e^{\bi tZ}\}_t$ and by $\{e^{\bi t\log Z}\}_t$ coincide by Lemma~\ref{lem:App:spec}, and $Z$ is affiliated with $\fM$ if and only if $\log Z$ is.
\end{proof}

\begin{proof}[Proof of Lemma~\ref{lem:schr}] See also \cite[Prop.~14.7]{Hall}.
Let $\Phi$ commute with all Weyl unitaries. The unitaries $e^{2\pi\bi s u_j}$ generate the von Neumann algebra $L^\oo(\R^M)$ acting by multiplication, which is maximal abelian \cite[Ex.~5.1.6]{KR}, hence $\Phi$ is multiplication by some $\phi\in L^\oo(\R^M)$. Commutation with the translations $e^{2\pi\bi tp_j}$ gives $\phi(\bu+\bw)=\phi(\bu)$ a.e.\ for each $\bw\in\R^M$, so $\phi$ is a.e. constant. Hence the commutant is $\C\cdot1$, and the generated von Neumann algebra is $\cB(\cH)$.
\end{proof}

\begin{Ex}\label{ex:App:modular}
On $L^2(\R)$, let $U=e^{2\pi bu}$ and $\til V=e^{2\pi b\inv p}$. Both operators preserve $\cW$, and on $\cW$ we have $U\til V=e^{2\pi\bi}\til VU=\til VU$, while $U^{\bi t}=e^{2\pi\bi btu}$ and $\til V^{\bi s}=e^{2\pi\bi b\inv sp}$ do not commute. This is the relation between $\cU_q(\g_\R)$ and its modular double counterpart $\cU_{\til q}(\g_\R)$ for $\til{q}=e^{\pi\bi b^{-2}}$, and explains why strong irreducibility is formulated in terms of the one-parameter unitary subgroups.
\end{Ex}

We finally give the proof of Lemma~\ref{lem:onestep}, which is a rephrasing of \cite[Prop.~1.14]{DSSV} through Theorem~\ref{thm:DSSV}.
\begin{proof}[Proof of Lemma~\ref{lem:onestep}]
Since $G$ is unitary, $G\Dom T=\Dom(GTG^*)$ for every operator $T$, and the natural domain of a sum does not depend on how its terms are grouped. Hence the left-hand side of \eqref{onestep} is $\sum_s G\,\pi(F_s)\,G^*$ on its natural domain, and it suffices to show $G\,\pi(F_s)\,G^*=\pi'(Z_s)$ for each $s$.

In case (1), comparing $\mu_k^q(Z_s)=F_s=X_{\mu_s}$ with \eqref{eq:qmut} shows $(\mu_s,\vec{e}_k)=0$ and $\pi'(Z_s)=\pi(X_{\mu_s})$ by Proposition~\ref{monopolar}. By Lemma~\ref{lem:hpolar} the unitary groups of $\pi(X_{\mu_s})$ and $\pi(X_k)$ commute, so $G$ commutes with $\pi(X_{\mu_s})$ by Lemma~\ref{lem:App:spec} and Lemma~\ref{lem:affil}(1).

In case (2), comparing $\mu_k^q(Z_s)=F_s=X_{\mu_s}$ with \eqref{eq:qmut} shows $(\vec{e}_k,\mu_s)=1$ and, by Proposition~\ref{monopolar}, $\pi'(Z_s)=A+B$ with
$$A:=\pi(X_{\mu_s+\vec{e}_k}),\tab B:=\pi(X_{\mu_s}).$$
By Lemma~\ref{lem:hpolar} the pair $(A,B)$ is $q$-commuting, and by Definition~\ref{def:quot} the Weyl normalized quotient of $A$ by $B$ is $\pi(X_k)$. Theorem~\ref{thm:DSSV} gives $$A+B=g_b(\pi(X_k))\,B\,g_b(\pi(X_k))^*=G\,\pi(X_{\mu_s})\,G^*,$$ where $A+B$ is taken on $\Dom A\cap\Dom B$.

In case (3), comparing $\mu_k^q(Z_s)=F_s$ with \eqref{eq:qmut} shows $F_s=X_{\mu_s}+X_{\mu_s+\vec{e}_k}$ with $(\vec{e}_k,\mu_s)=-1$. Let
$$A:=\pi(X_{\mu_s}),\tab B:=\pi(X_{\mu_s+\vec{e}_k}),\tab C:=\pi(X_k)=e(2\ell_{\vec{e}_k}+\h_{\vec{e}_k}).$$
By Lemma~\ref{lem:hpolar} the pair $(A,B)$ is $q$-commuting, and by Definition~\ref{def:quot} the Weyl normalized quotient of $A$ by $B$ is $C\inv$. Theorem~\ref{thm:DSSV} gives $A+B=g_b(C\inv)\,B\,g_b(C\inv)^*$, hence
$$G\,\pi(F_s)\,G^*=H\,B\,H^*,\tab H:=g_b(C)\,g_b(C\inv).$$
By the inversion relation \eqref{gbinv}, $H$ is a scalar multiple of $e^{\bi\a(2\ell_{\vec{e}_k}+\h_{\vec{e}_k})^2}$ for some $\a\in\R$. By \eqref{LL}, $[\ell_{\vec{e}_k},\,\ell_\nu]=\frac{(\vec{e}_k,\nu)}{2\pi\bi}$ is a scalar for every $\nu\in\L_\bQ$, so conjugation by $e^{\bi\a(2\ell_{\vec{e}_k}+\h_{\vec{e}_k})^2}$ acts by $$2\ell_{\mu_s+\vec{e}_k}+\h_{\mu_s+\vec{e}_k} \mapsto 2\ell_{\mu_s+\vec{e}_k}+\h_{\mu_s+\vec{e}_k}+\b\,(2\ell_{\vec{e}_k}+\h_{\vec{e}_k})$$ for some $\b\in\R$. Hence $HBH^*$ is a single monomial operator of the polarization $\pi$, which is $\pi'(Z_s)$ by \eqref{mutconj} and Proposition~\ref{monopolar}.
\end{proof}

\end{document}